\pdfoutput=1
\documentclass[11pt]{article}
\usepackage[margin=1.1in]{geometry}
\usepackage{amsmath,amssymb,amsthm}
\usepackage{booktabs}
\usepackage{graphicx}
\usepackage[round]{natbib}
\usepackage{hyperref}
\usepackage{setspace}
\newtheorem{theorem}{Theorem}
\newtheorem{proposition}{Proposition}
\newtheorem{lemma}{Lemma}
\newtheorem{corollary}{Corollary}

\theoremstyle{definition}
\newtheorem{remark}{Remark}

\title{The Cut Polytope Inside the Elliptope\\ \Large The Geometry of Kendall and Pearson Correlation Matrices}
\author{Peter Reinhard Hansen\\ \small University of North Carolina at Chapel Hill}
\date{December 2026}
\usepackage{tikz}
\usetikzlibrary{shapes.geometric,arrows.meta,positioning}
\hypersetup{pdftitle={The Cut Polytope Inside the Elliptope}, pdfauthor={Peter Reinhard Hansen}}

\begin{document}
\maketitle

\begin{abstract}
For $n=2$ variables, every value of Kendall's tau is attainable with a Gaussian copula. We study the restrictions that arise when the $d=n(n-1)/2$ pairwise Kendall correlations of $n$ variables are specified jointly. With unrestricted copulas, the set of attainable matrices is the cut polytope, which is also the set of quadrant correlation matrices. Let $R_n$ denote its volume relative to the elliptope, the set of all $n\times n$ (Pearson) correlation matrices. We show that $R_n$ tends to one, with $1-R_n=o(n^{-\alpha})$ for every $\alpha>0$. The volume ratio is nonmonotone in $n$. It is about $0.54$ for $n=3$, and our smallest Monte Carlo estimate is $0.000617$ at $n=15$. The estimates increase to $0.633$ at $n=40$ and $0.962$ at $n=52$. We also show that the fraction of the elliptope attainable as Kendall correlation matrices of Gaussian copulas is asymptotic to $(2/\pi)^d e^{n/4}$ and thus tends to zero.
\end{abstract}

\section{Introduction}

Every correlation matrix is the Pearson correlation matrix of some random vector. Can its entries also be the pairwise Kendall correlations of a single random vector with continuous margins? For two variables the answer is yes. For three or more variables there are additional restrictions.

To see how the restriction arises, let $X$ be a random vector with continuous marginal distributions, let $\widetilde X$ be an independent copy of $X$, and define $S_i=\operatorname{sign}(X_i-\widetilde X_i)$. The Kendall correlation between $X_i$ and $X_j$ is $\mathbb{E}[S_iS_j]$, so the matrix of Kendall correlations is a convex combination of the matrices $xx^\prime$ with $x\in\{-1,1\}^n$. \citet{McNeilNeslehovaSmith:2022} establish the converse. Thus the set of attainable Kendall correlation matrices is the cut polytope,
$$
\mathcal{K}_n=\operatorname{conv}\{xx^\prime:x\in\{-1,1\}^n\}.
$$
\citet{HofertKoike:2019} obtain the same set for the quadrant correlation of \citet{Blomqvist:1950}. This is the correlation between the signs of the deviations from the medians, and $\mathcal{K}_n$ is also the set of correlation matrices of symmetric binary variables \citep{HuberMaric:2019}.

In this paper we study how much of the set of all $n\times n$ correlation matrices, the elliptope $\mathcal{E}_n$, is occupied by $\mathcal{K}_n$. We measure volume in the $d=n(n-1)/2$ distinct off-diagonal entries and define
$$
R_n=\frac{\operatorname{Vol}(\mathcal{K}_n)}{\operatorname{Vol}(\mathcal{E}_n)}
    =\Pr(C\in\mathcal{K}_n),\qquad C\sim\operatorname{Unif}(\mathcal{E}_n).
$$
We show that $R_n\rightarrow1$, with $1-R_n=o(n^{-\alpha})$ for every $\alpha>0$. Thus nearly all correlation matrices, as measured by volume, are attainable as Kendall matrices in high dimensions.

For a complete sample without ties, the sample Kendall matrix is an average of $SS^\prime$ over pairs of observations and therefore belongs to $\mathcal{K}_n$ in every dimension. Our result has an implication for the usual sample Pearson correlation matrix. Suppose we have $n+2$ independent observations on $n$ independent standard normal variables. Then the sample Pearson correlation matrix is uniformly distributed on $\mathcal{E}_n$ \citep{Hansen:CorrelationMatrix}. With probability tending to one, it is therefore the population Kendall correlation matrix of some continuous distribution, which may depend on the sample. For joint attainability as Kendall correlations, the change occurs one observation earlier. With $n$ observations the probability is zero for $n\geq3$, whereas with $n+1$ observations it tends to one; see Corollary~\ref{cor:samplesize}.

\begin{figure}[t]
\centering
\includegraphics[width=\textwidth]{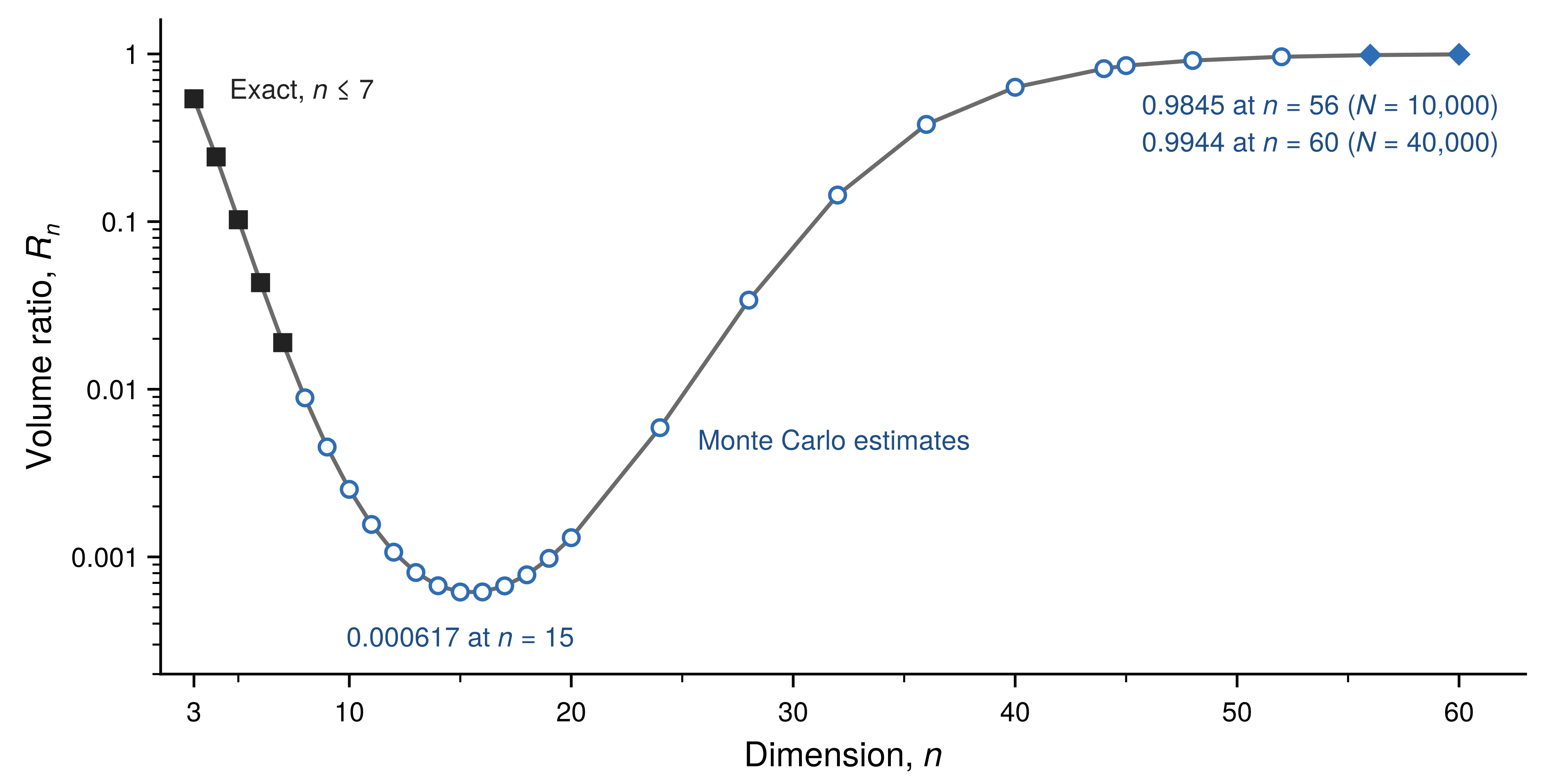}
\caption{The volume ratio $R_n$ on a logarithmic scale.
The squares give the exact values for $3\leq n\leq7$.
The circles give the estimates based on the gauge ratio
in Tables~\ref{tab:exact} and~\ref{tab:cg}. For $n=16$ and $n=20$,
which are in both tables, they are the estimates in Table~\ref{tab:exact}.
The diamonds give the proportions of uniform draws from
$\mathcal{E}_n$ that belong to $\mathcal{K}_n$, which are $0.9845$ for $n=56$
($N=10{,}000$) and $0.9944$ for $n=60$ ($N=40{,}000$). The line connects successive points.\label{fig:ratio}}
\end{figure}

The dependence on the dimension is illustrated in Figure~\ref{fig:ratio}. The exact values decrease from $R_3=16/(3\pi^2)\approx0.540$ to $R_7\approx0.019$. Our estimates are below $0.001$ for $13\leq n\leq19$. The two smallest estimates are $0.0006172$ and $0.0006181$ for $n=15$ and $n=16$, respectively. By $n=40$ the estimated volume ratio is $0.633$, which exceeds $R_3$, and for $n=52$ it is $0.962$.

How much of $\mathcal{E}_n$ is attainable with Gaussian copulas? The Kendall correlation of a bivariate Gaussian copula with correlation parameter $r$ is $(2/\pi)\arcsin r$. Applying this transformation to the entries of the matrices in $\mathcal{E}_n$ gives precisely the set of Kendall correlation matrices of Gaussian copulas. We show that its volume relative to $\mathcal{E}_n$ is $(2/\pi)^d e^{n/4}(1+o(1))$. For $n=15$, where our estimate of $R_n$ is smallest, Proposition~\ref{prop:arcsinebounds} bounds the fraction attainable with Gaussian copulas by $2^{14}(2/\pi)^{105}<4.2\times10^{-17}$.

\citet{AvisDevroyeDeza:2026} give the bounds
\begin{equation}
\left(\tfrac{2}{\pi}\right)^d\leq R_n\leq1
\label{eq:ADD}
\end{equation}
and ask whether $d^{-1}\log(1/R_n)$ has a limit. Our result implies that the limit is zero. A shorter proof of this last result constructs a weighted average of cut matrices whose Frobenius distance from $C$ is $O_p(n^{-1/2})$. To establish that $R_n\rightarrow1$, we show that, with probability tending to one, the weights can be chosen to reproduce the draw exactly. In fact, only cuts with $x^\prime C^{-1}x\leq n+1+2\sqrt{n+1}$ are needed, as we show in Theorem~\ref{thm:limit}.

The volume of $\mathcal{K}_n$ is known exactly for $n\leq7$ \citep{AvisDevroyeDeza:2026}. To estimate $R_n$ in higher dimensions we condition on the direction of $C-I_n$. If the cut polytope occupies a fraction $q$ of the distance from $I_n$ to the boundary of the elliptope in this direction, the conditional probability of membership is $q^d$. The average of these probabilities has a smaller variance than the sample proportion in $\mathcal{K}_n$. We compute certified bounds for $q$ in selected dimensions up to $n=52$.

The Max-Cut problem and its semidefinite relaxation involve optimization over $\mathcal{K}_n$ and $\mathcal{E}_n$, respectively \citep{GoemansWilliamson:1995}. For a uniform draw, $q$ tends to one in probability. In the direction of the solution to the relaxation for a Gaussian objective, $q$ is bounded away from one with probability tending to one. We also relate the solution to the generalized Fisher transformation of \citet{ArchakovHansen:Correlation}. Interestingly, if we generate correlation matrices by drawing the generalized Fisher coordinates independently from a normal distribution with mean zero and a fixed positive variance, the probability of obtaining a Kendall correlation matrix tends to zero exponentially fast, whereas this probability tends to one under the uniform distribution on the elliptope.

Sections~\ref{sec:arcsine} and~\ref{sec:metric} give lower and upper bounds for $R_n$ based on Gaussian copulas and hypermetric inequalities, respectively. We show that triangle inequalities account for asymptotically all violations within the latter family. Section~\ref{sec:gauge} gives the main result and the estimates of $R_n$. Sections~\ref{sec:gaussian} and~\ref{sec:gft} concern the relaxation. The Appendix outlines the proofs of Theorems~\ref{thm:open} and~\ref{thm:limit} and gives the remaining proofs. The complete proofs of these two theorems are in the Supplement.

\section{Preliminaries}\label{sec:prelim}

The elliptope and the cut polytope are given by
$$
\mathcal{E}_n=\{C\in\mathbb{R}^{n\times n}:C=C^\prime,C\succeq0,C_{ii}=1\}
\quad\text{and}\quad
\mathcal{K}_n=\operatorname{conv}\{xx^\prime:x\in\{-1,1\}^n\}.
$$
The $2^{n-1}$ distinct cut matrices $xx^\prime$ are extreme points of $\mathcal{E}_n$ \citep{DezaLaurent:1997}. Volumes are Lebesgue volumes in the $d=n(n-1)/2$ coordinates $(C_{ij})_{i<j}$. The change of coordinates from $C_{ij}$ to $(1-C_{ij})/2$, used by \citet{AvisDevroyeDeza:2026}, multiplies both volumes by $2^{-d}$ and leaves $R_n$ unchanged.

We use $\|\cdot\|_F$ and $\|\cdot\|$ for the Frobenius and operator norms, respectively. For symmetric matrices $X$ and $Y$ we write $\langle X,Y\rangle=\operatorname{tr}(XY)$, and $\operatorname{vecl}(X)$ denotes the vector of elements below the diagonal of $X$. A vector of ones is denoted by $\iota$.

\paragraph{An example.}
Consider five variables with a common correlation $\rho$, and let
$$
C(\rho)=(1-\rho)I_5+\rho\iota\iota^\prime.
$$
The eigenvalues of $C(\rho)$ are $1+4\rho$ and $1-\rho$, the latter with multiplicity four. Thus the range of $\rho$ for Pearson correlations is $[-1/4,1]$.

The sum of five signs is odd, so that $\iota^\prime xx^\prime\iota=(x_1+\cdots+x_5)^2\geq1$ for every $x\in\{-1,1\}^5$. The same inequality holds for any convex combination of the cut matrices. Thus, if $C(\rho)$ is a Kendall correlation matrix, we must have
$$
5+20\rho=\iota^\prime C(\rho)\iota\geq1,\qquad\text{or equivalently}\qquad \rho\geq-1/5.
$$
To see that the lower bound is attained, average $xx^\prime$ over the ten distinct permutations of $x=(1,1,1,-1,-1)^\prime$. By symmetry all off-diagonal elements of the average are equal, and since $\iota^\prime x=1$ for each permutation, the common correlation is $-1/5$. Taking convex combinations of $C(-1/5)$ and $\iota\iota^\prime$ gives the full range $[-1/5,1]$ for Kendall correlations and hence also for quadrant correlations.

For a Gaussian copula, a common Kendall correlation $\rho$ requires a common correlation parameter $r=\sin(\pi\rho/2)$. The range of $r$ is $[-1/4,1]$, so that the smallest attainable value of $\rho$ is $(2/\pi)\arcsin(-1/4)\approx-0.161$. Thus a common Kendall correlation of $-0.18$ is attainable and requires a copula outside the Gaussian family.

Now consider $C(-0.21)$. The matrix is positive definite and every $4\times4$ principal submatrix is attainable as a Kendall correlation matrix of a Gaussian copula. The required correlation parameter is $\sin(-0.21\pi/2)\approx-0.324$, which exceeds the lower bound of $-1/3$ for four variables. Yet no copula can generate all ten Kendall correlations jointly, since $-0.21<-1/5$.

\paragraph{Inequalities for the cut polytope.}
The argument that gives the lower bound $-1/5$ extends to any vector $b\in\mathbb{Z}^n$ whose elements have an odd sum. For every $x\in\{-1,1\}^n$, $b^\prime x$ is odd, so that $(b^\prime x)^2\geq1$. It follows that
$$
b^\prime Cb\geq1\qquad\text{for all }C\in\mathcal{K}_n.
$$
This family contains the hypermetric inequalities and their switchings \citep{DezaLaurent:1997}, and we refer to all its members as hypermetric inequalities.

If $b$ has three nonzero elements, each equal to $1$ or $-1$, we obtain the triangle inequalities
\begin{equation}
C_{ij}+C_{ik}+C_{jk}\geq-1\qquad\text{and}\qquad C_{ij}-C_{ik}-C_{jk}\geq-1,\label{eq:triangle}
\end{equation}
where $i,j,k$ are distinct and there are three choices for the pair with the positive sign in the second inequality. The metric polytope, $\mathcal{M}_n$, is the set of symmetric matrices with unit diagonal that satisfy all the triangle inequalities. The cut and metric polytopes are often denoted by $\operatorname{CUT}_n$ and $\operatorname{MET}_n$, respectively. We have $\mathcal{K}_n\subseteq\mathcal{E}_n\cap\mathcal{M}_n$, and for $n=3$ we have $\mathcal{K}_3=\mathcal{M}_3\subsetneq\mathcal{E}_3$.

More generally, if $S$ is a set of indices with $|S|$ odd and $b_i=\pm1$ for $i\in S$ and zero otherwise, we obtain
\begin{equation}
\sum_{i,j\in S:i<j}b_ib_jC_{ij}\geq-\tfrac{1}{2}(|S|-1).\label{eq:clique}
\end{equation}
We refer to (\ref{eq:clique}) as a signed-subset inequality. The triangle inequalities correspond to $|S|=3$. For the matrix $C(\rho)$ in the example, the triangle inequalities require $\rho\geq-1/3$, whereas (\ref{eq:clique}) with $S=\{1,\ldots,5\}$ and all signs positive requires $10\rho\geq-2$. Thus $C(-0.21)\in\mathcal{E}_5\cap\mathcal{M}_5$ and $C(-0.21)\notin\mathcal{K}_5$.

\paragraph{The uniform distribution on the elliptope.}
Throughout, $C$ denotes a uniformly distributed element of $\mathcal{E}_n$. This is the distribution of the usual sample correlation matrix of $n$ independent standard normal variables with $T=n+2$ independent observations. The same distribution is obtained with $T=n+1$ observations if the means are known to be zero and the observations are not centered. The following lemma collects the results from \citet{Hansen:CorrelationMatrix} that we use below. We derive the bound on the normalizing constant in part (b) in the Appendix.

\begin{lemma}\label{lem:uniform}
Let $n\geq2$ and let $u_1,\ldots,u_n$ be independent and uniformly distributed on the unit sphere in $\mathbb{R}^{n+1}$. Then the matrix with elements $C_{ij}=u_i^\prime u_j$ is uniformly distributed on $\mathcal{E}_n$ and has the following properties.\\
(a) The distribution of $C$ is invariant under permutations of the indices and under $C\mapsto DCD$ for diagonal $D$ with $D_{ii}=\pm1$.\\
(b) For $2\leq k\leq n$, each $k\times k$ principal submatrix $H$ has density $\det(H)^{(n-k)/2}/Z_{k,n}$ on $\mathcal{E}_k$, where $1/Z_{k,n}\leq2^k(kn/2)^{k(k-1)/2}$.\\
(c) The density of $C_{12}$ is $f_n(x)=a_n(1-x^2)^{n/2-1}$ for $-1<x<1$, where $a_n=1/B(\tfrac12,\tfrac n2)$ and $B(\cdot,\cdot)$ is the Beta function. Thus $C_{12}^2\sim\operatorname{Beta}(\tfrac12,\tfrac n2)$,
$$
\mathbb{E}C_{12}^2=\frac{1}{n+1},\qquad
\mathbb{E}C_{12}^4=\frac{3}{(n+1)(n+3)},\qquad
\mathbb{E}C_{12}^6=\frac{15}{(n+1)(n+3)(n+5)},
$$
and $\mathbb{E}C_{12}^8=O(n^{-4})$.\\
(d) Any two distinct elements above the diagonal are independent. More generally, the elements $\{C_{ij}:i<j,\ \{i,j\}\in F\}$ are mutually independent if $F$ is the edge set of a forest on $\{1,\ldots,n\}$.\\
(e) For $r\in(0,1)$, $\Pr(\max_{i<j}|C_{ij}|>r)\leq n^{5/2}(1-r^2)^{n/2-1}$, and $\max_{i<j}|C_{ij}|=O_p(\sqrt{\log n/n})$.\\
(f) For $x\in[0,1]$, $\Pr(\lambda_{\min}(C)\geq x)=(1-x)^d$.
\end{lemma}

Part (f) is the spectral floor theorem of \citet{Hansen:CorrelationMatrix}. For $x\in[0,1]$ it follows from the identity
$$
\{C\in\mathcal{E}_n:\lambda_{\min}(C)\geq x\}=xI_n+(1-x)\mathcal{E}_n,
$$
because the set on the right has volume $(1-x)^d\operatorname{Vol}(\mathcal{E}_n)$.

\section{The Arcsine Image}\label{sec:arcsine}

For a Gaussian copula with correlation matrix $X\in\mathcal{E}_n$, the matrix of Kendall correlations is $\Phi(X)$, where
$$
\Phi(X)_{ij}=\frac{2}{\pi}\arcsin(X_{ij}),\qquad i,j=1,\ldots,n.
$$
Thus the set of Kendall correlation matrices of Gaussian copulas is the arcsine image of the elliptope, $\Phi(\mathcal{E}_n)$. As in the example in Section~\ref{sec:prelim}, a given correlation matrix $C$ is in this set if and only if the matrix with elements $\sin(\tfrac{\pi}{2}C_{ij})$ is positive semidefinite.

For Gaussian copulas the Kendall and quadrant correlations coincide. To see this, let $Y$ and $\widetilde Y$ be independent $N(0,X)$ random vectors. Since $(Y-\widetilde Y)/\sqrt{2}$ has the same distribution as $Y$, we have
$$
\Phi(X)=\mathbb{E}[\operatorname{sign}(Y-\widetilde Y)\operatorname{sign}(Y-\widetilde Y)^\prime]
=\mathbb{E}[\operatorname{sign}(Y)\operatorname{sign}(Y)^\prime].
$$
For $X=V^\prime V$ we can write $Y=V^\prime g$ with $g$ standard normal, which gives the identity behind the hyperplane rounding of \citet{GoemansWilliamson:1995}. The representation also shows that $\Phi(\mathcal{E}_n)\subseteq\mathcal{K}_n$. Since every cut matrix is a fixed point of $\Phi$, we have
$$
\operatorname{conv}(\Phi(\mathcal{E}_n))=\mathcal{K}_n.
$$
For $n=3$ the image itself is the cut polytope, $\Phi(\mathcal{E}_3)=\mathcal{K}_3$. To see this, let $\theta_{ij}=\arccos(X_{ij})$, so that $\Phi(X)_{ij}=1-2\theta_{ij}/\pi$. Three angles in $[0,\pi]$ are the pairwise angles of three unit vectors if and only if each is at most the sum of the other two and the sum of all three is at most $2\pi$. These four restrictions are precisely the triangle inequalities in (\ref{eq:triangle}) for $\Phi(X)$. For $n\geq4$ we have $\Phi(\mathcal{E}_n)\subsetneq\mathcal{K}_n$. For $n=4$, averaging the cut matrices with two positive and two negative signs gives a common correlation of $-1/3$. A Gaussian copula would require a common parameter of $\sin(-\pi/6)=-1/2$, which is below $-1/3$. For $n>4$ we can append independent variables.

\paragraph{The relative volume.}
What fraction of all attainable Kendall correlation matrices can we obtain with a Gaussian copula? We first compute the volume of the arcsine image relative to that of the elliptope.

The transformation $\Phi$ is one-to-one. At an interior point $X$ of $\mathcal{E}_n$, its Jacobian matrix in the $d$ off-diagonal coordinates is diagonal with elements $(2/\pi)(1-X_{ij}^2)^{-1/2}$. For $C$ uniformly distributed on $\mathcal{E}_n$, a change of variables gives
$$
\frac{\operatorname{Vol}(\Phi(\mathcal{E}_n))}{\operatorname{Vol}(\mathcal{E}_n)}
=\Bigl(\frac{2}{\pi}\Bigr)^d\mathbb{E}[e^{J_n}],
\qquad
J_n=-\frac{1}{2}\sum_{i<j}\log(1-C_{ij}^2).
$$
Since $J_n\geq0$, the relative volume is at least $(2/\pi)^d$, which gives the lower bound in (\ref{eq:ADD}). For $n=3$ we have $\mathbb{E}[e^{J_3}]=(\pi/2)^3R_3=2\pi/3$. The next result gives an asymptotic equivalent for the relative volume.

\begin{theorem}\label{thm:arcsine}
As $n\rightarrow\infty$,
$$
J_n-\frac{n}{4}\overset{d}{\rightarrow}N(-\tfrac18,\tfrac14)\qquad\text{and}\qquad
\frac{\operatorname{Vol}(\Phi(\mathcal{E}_n))}{\operatorname{Vol}(\mathcal{E}_n)}
=\Bigl(\frac{2}{\pi}\Bigr)^d e^{n/4}(1+o(1)).
$$
\end{theorem}

The first statement follows from the expansion
$$
J_n=\frac{1}{2}\sum_{i<j}C_{ij}^2+\frac{3}{8}+o_p(1)
$$
and the central limit theorem of \citet{Schott:2005} for the sum of squared sample correlations. The constant $3/8$ is the contribution of the fourth powers of the correlations. If $W\sim N(-\tfrac18,\tfrac14)$, then $\mathbb{E}[e^W]=1$. To conclude that $\mathbb{E}[e^{J_n-n/4}]\rightarrow1$, we establish uniform integrability of $e^{J_n-n/4}$. This step requires some care because the Jacobian determinant is unbounded. The proof uses the independence of the correlations along a forest in Lemma~\ref{lem:uniform}(d) and a Gaussian concentration inequality. The independence property also gives the upper bound in the following proposition.

\begin{proposition}\label{prop:arcsinebounds}
For all $n\geq2$,
$$
\exp\Bigl\{\frac{n(n-1)}{4(n+1)}\Bigr\}\leq\mathbb{E}[e^{J_n}]\leq2^{n-1}.
$$
\end{proposition}

To compare the result in Theorem~\ref{thm:arcsine} with the lower bound in (\ref{eq:ADD}), consider the $d$-th root of the relative volume. Since $d=n(n-1)/2$, we have
$$
\left\{\frac{\operatorname{Vol}(\Phi(\mathcal{E}_n))}{\operatorname{Vol}(\mathcal{E}_n)}\right\}^{1/d}
=\frac{2}{\pi}\exp\Bigl\{\frac{1}{2(n-1)}+o(n^{-2})\Bigr\}.
$$
The approximation obtained by omitting the $o(n^{-2})$ term gives $0.7214$, $0.6730$, $0.6536$, and $0.6448$ for $n=5$, $10$, $20$, and $40$, respectively. Thus the factor $e^{n/4}$ has no effect on the limiting value of the $d$-th root.

To obtain the fraction of attainable Kendall correlation matrices accounted for by Gaussian copulas, we divide by $R_n$. Since $R_n\rightarrow1$ by Theorem~\ref{thm:limit}, we have
$$
\frac{\operatorname{Vol}(\Phi(\mathcal{E}_n))}{\operatorname{Vol}(\mathcal{K}_n)}
=\frac{1}{R_n}\frac{\operatorname{Vol}(\Phi(\mathcal{E}_n))}{\operatorname{Vol}(\mathcal{E}_n)}
=\Bigl(\frac{2}{\pi}\Bigr)^d e^{n/4}(1+o(1)).
$$
Thus the arcsine image accounts for a vanishing fraction of the volume of its convex hull.

\paragraph{The arcsine image along a ray.}
We next consider the ray from $I_n$ through a uniformly distributed correlation matrix $C$. For $C\neq I_n$, the ray meets the boundary of $\mathcal{E}_n$ at
$$
C^\partial=I_n+\frac{C-I_n}{1-\lambda_{\min}(C)}.
$$
We parametrize the segment from $I_n$ to $C^\partial$ by $I_n+s(C^\partial-I_n)$, $0\leq s\leq1$, so that $s$ is the fraction of the distance to the boundary of the elliptope.

\begin{proposition}\label{prop:ray}
There is a sequence of nonnegative random variables $\varepsilon_n=O_p(n^{-1/2})$ such that $I_n+s(C^\partial-I_n)\in\Phi(\mathcal{E}_n)$ for all $0\leq s\leq\tfrac{2}{\pi}(1-\varepsilon_n)$ and $I_n+s(C^\partial-I_n)\notin\Phi(\mathcal{E}_n)$ for all $\tfrac{2}{\pi}(1+\varepsilon_n)<s\leq1$.
\end{proposition}

To see why the fraction $2/\pi$ appears, let $Z_s$ be the matrix with unit diagonal and off-diagonal elements $\sin(\tfrac{\pi}{2}sC_{ij}^\partial)$. The point on the ray is in the arcsine image if and only if $Z_s$ is positive semidefinite. Replacing $\sin x$ by $x$ gives the matrix $I_n+\tfrac{\pi}{2}s(C^\partial-I_n)$, whose smallest eigenvalue is $1-\tfrac{\pi}{2}s$ because $C^\partial$ is singular. The proof of Proposition~\ref{prop:ray} shows that
$$
\sup_{0\leq s\leq1}\left|\lambda_{\min}(Z_s)-\Bigl(1-\frac{\pi}{2}s\Bigr)\right|=O_p(n^{-1/2}).
$$
In particular, the draw $C$ corresponds to $s=1-\lambda_{\min}(C)$, which tends to one in probability by Lemma~\ref{lem:uniform}(f). If we interpret the entries of $C$ as Kendall correlations, the matrix of implied Gaussian correlation parameters therefore satisfies
$$
\lambda_{\min}\left(\left[\sin\Bigl(\frac{\pi}{2}C_{ij}\Bigr)\right]_{i,j=1}^n\right)
\overset{p}{\rightarrow}1-\frac{\pi}{2}\approx-0.571.
$$

Proposition~\ref{prop:ray} leaves open whether a ray can leave the arcsine image and reenter it. The next result shows that the image is star-shaped about $I_n$.

\begin{proposition}\label{prop:star}
(i) If $X\in\mathcal{E}_n$ and $t\in[0,1]$, then $I_n+t(\Phi(X)-I_n)\in\Phi(\mathcal{E}_n)$. Thus each ray from $I_n$ meets $\Phi(\mathcal{E}_n)$ in a closed interval.\\
(ii) Let $q_\Phi(C)$ be the largest $s\in[0,1]$ such that $I_n+s(C^\partial-I_n)\in\Phi(\mathcal{E}_n)$. Then
$$
\mathbb{E}[q_\Phi(C)^d]=\frac{\operatorname{Vol}(\Phi(\mathcal{E}_n))}{\operatorname{Vol}(\mathcal{E}_n)},
$$
and for any fixed $c>1/\pi$,
$$
\Pr\bigl\{q_\Phi(C)\geq\tfrac{2}{\pi}+\tfrac{c}{n}\bigr\}\leq\exp\bigl\{-(\pi c-1)\tfrac{n}{4}+O(1)\bigr\}.
$$
Moreover, $\limsup_{n\rightarrow\infty}n(\mathbb{E}[q_\Phi(C)]-\tfrac{2}{\pi})\leq1/\pi$.
\end{proposition}

By part (i), $q_\Phi(C)$ is the fraction of the segment from $I_n$ to $C^\partial$ that is in the arcsine image. Proposition~\ref{prop:ray} gives $q_\Phi(C)=2/\pi+O_p(n^{-1/2})$. The sharper bound in part (ii) is one-sided. For any $c>1/\pi$, the probability that $q_\Phi(C)$ exceeds $2/\pi+c/n$ vanishes at an exponential rate.

In a simulation, the averages of $q_\Phi(C)$ were $0.6480$, $0.6423$, $0.6395$, $0.6380$, and $0.6373$ for $n=25$, $50$, $100$, $200$, and $400$, respectively. The approximation $2/\pi+0.28/n$ describes these averages well, and the simulated standard deviations suggest a rate of $n^{-3/2}$. The coefficient $0.28$ is below the asymptotic upper bound $1/\pi\approx0.318$ in Proposition~\ref{prop:star}(ii).

The arcsine image covers about $2/\pi$ of a typical ray from $I_n$ to the boundary of the elliptope. Since $\Phi(\mathcal{E}_n)\subseteq\mathcal{K}_n$, the fraction $q_\Phi(C)$ is also a lower bound for the part of the segment that is in the cut polytope. To obtain the relative volume we must average the $d$-th power of this fraction. Replacing $q_\Phi(C)$ by its probability limit in $\mathbb{E}[q_\Phi(C)^d]$ gives the lower bound $(2/\pi)^d$ in (\ref{eq:ADD}) and misses the factor $e^{n/4}$ in Theorem~\ref{thm:arcsine}. In Section~\ref{sec:gauge} we use the same representation for the volume of the cut polytope relative to the elliptope.

% Section 4
\section{Triangle and Hypermetric Inequalities}\label{sec:metric}

The matrix $C(-0.21)$ in Section~\ref{sec:prelim} satisfies all the triangle inequalities but violates a signed-subset inequality involving all five variables. How much more of the elliptope do we exclude by imposing the full set of hypermetric inequalities?

Let $\mathcal{H}_n$ denote the set of $X\in\mathcal{E}_n$ that satisfy $b^\prime Xb\geq1$ for every $b\in\mathbb{Z}^n$ whose elements have an odd sum. Since $\mathcal{K}_n\subseteq\mathcal{H}_n\subseteq\mathcal{E}_n\cap\mathcal{M}_n$, we have
$$
\Pr(C\notin\mathcal{M}_n)\leq\Pr(C\notin\mathcal{H}_n)\leq1-R_n.
$$
We show that the first two probabilities are asymptotically equivalent. Thus, among the matrices that violate a hypermetric inequality, the share that violate a triangle inequality tends to one.

\paragraph{Triangle inequalities.}
Since $\mathcal{K}_3=\mathcal{M}_3$, a correlation matrix $C$ satisfies all the triangle inequalities if and only if every $3\times3$ principal submatrix of $C$ is attainable as a Kendall correlation matrix. By symmetry each of the $4\binom{n}{3}$ inequalities in (\ref{eq:triangle}) is violated with the same probability,
$$
p_n=\Pr(C_{12}+C_{13}+C_{23}<-1)=\Pr(\|u_1+u_2+u_3\|<1),
$$
where the last equality follows from $\|u_1+u_2+u_3\|^2=3+2(C_{12}+C_{13}+C_{23})$ in the representation of Lemma~\ref{lem:uniform}. Thus $p_n$ is the probability that a random walk in $\mathbb{R}^{n+1}$ ends within unit distance of its starting point after three steps of unit length in independent and uniformly distributed directions. For the density of such walks, see \citet{BorweinStraubVignat:2016}.

\begin{theorem}\label{thm:metric}
(i) Let $U\sim\operatorname{Beta}(\tfrac n2,\tfrac n2)$ and $V\sim\operatorname{Beta}(\tfrac12,\tfrac n2)$ be independent. Then $p_n=\tfrac12\Pr(V>U)$, and
$$
p_n\sim\frac{3}{2\sqrt{2\pi n}}\Bigl(\frac{16}{27}\Bigr)^{n/2}\qquad\text{as }n\rightarrow\infty.
$$
(ii) For all $n\geq3$,
$$
\Pr(C\notin\mathcal{M}_n)\leq4\binom{n}{3}p_n
\qquad\text{and}\qquad
p_n\leq\frac14\Bigl(\frac{\pi^2}{2}-\frac83\Bigr)\Bigl(\frac{n}{2\pi}\Bigr)^{3/2}\Bigl(\frac{16}{27}\Bigr)^{(n-3)/2}.
$$
(iii) As $n\rightarrow\infty$,
$$
\Pr(C\notin\mathcal{M}_n)\sim4\binom{n}{3}p_n\sim\frac{n^{5/2}}{\sqrt{2\pi}}\Bigl(\frac{16}{27}\Bigr)^{n/2}.
$$
\end{theorem}

At most one of the four triangle inequalities for a given triple can be violated. Thus $4\binom{n}{3}p_n$ is the expected number of triples for which the three Kendall correlations are jointly unattainable. Conditional on $C\notin\mathcal{M}_n$, the expected number is $4\binom{n}{3}p_n/\Pr(C\notin\mathcal{M}_n)$, which tends to one by part (iii). Since there is at least one such triple, the conditional probability that there is exactly one tends to one.

The base $16/27$ has a simple interpretation. By Lemma~\ref{lem:uniform}(b), the density of a $3\times3$ principal submatrix $H$ is proportional to $\det(H)^{(n-3)/2}$. Subject to $H_{12}+H_{13}+H_{23}\leq-1$, the determinant is maximized when all three correlations equal $-1/3$, in which case $\det(H)=16/27$. For two distinct triples, a simultaneous violation forces the determinant of the submatrix involving both triples below a constant strictly smaller than $16/27$. This explains why the union bound is asymptotically exact.

\begin{table}[htb]
\centering
\begin{tabular*}{\textwidth}{@{\extracolsep{\fill}}rccc@{}}
\toprule
$n$ & Simulated & $4\binom{n}{3}p_n$ & $n^{5/2}(16/27)^{n/2}/\sqrt{2\pi}$\\
\midrule
6 & 0.94933 (0.00002) & 3.343 & 7.321\\
10 & 0.98891 (0.00001) & 5.810 & 9.219\\
16 & 0.97464 (0.00002) & 4.653 & 6.212\\
25 & 0.73802 (0.00004) & 1.494 & 1.800\\
40 & 0.09590 (0.00003) & 0.1024 & 0.1151\\
60 & 0.001562 (0.000004) & 0.001566 & 0.001694\\
80 & $1.756\times10^{-5}$ $(1.3\times10^{-7})$ & $1.750\times10^{-5}$ & $1.857\times10^{-5}$\\
160 & & $8.294\times10^{-14}$ & $8.545\times10^{-14}$\\
\bottomrule
\end{tabular*}
\caption{The probability that a uniform draw from $\mathcal{E}_n$ violates at least one triangle inequality. The simulated frequencies are based on $10^8$ draws for $n\leq60$ and $10^9$ draws for $n=80$, with standard errors in parentheses. The third column gives the union bound, with $p_n$ computed by numerical integration using Theorem~\ref{thm:metric}(i). The last column gives the asymptotic equivalent in part (iii).\label{tab:triangle}}
\end{table}

For $n=3$ the probability of a violation is $1-R_3=1-16/(3\pi^2)\approx0.460$. Table~\ref{tab:triangle} shows that the probability increases to about $0.989$ for $n=10$, where the expected number of violations is $5.81$. For $n=40$ the probability is about $0.096$, and for $n=60$ the union bound and the simulated frequency differ by about one standard error.

For $n=16$ the estimated share of the elliptope that satisfies all the triangle inequalities is $1-0.97464=0.02536$. Dividing the estimate of $R_{16}$ in Table~\ref{tab:exact} by this share gives $0.0006181/0.02536\approx0.024$. Thus, among the matrices that satisfy all the triangle inequalities, we estimate that only $2.4$ percent are attainable as Kendall correlation matrices.

\citet{AvisDevroyeDeza:2026} show that the volume of the metric polytope is much larger than that of the elliptope for large $n$. Theorem~\ref{thm:metric} shows that the fraction of the elliptope contained in the metric polytope tends to one at an exponential rate.

\paragraph{Signed subsets.}
Let $\mathcal{A}_n$ denote the event that at least one of the signed-subset inequalities in (\ref{eq:clique}) is violated, so that $b^\prime Cb<1$ for some $b\in\{-1,0,1\}^n$ with an odd number of nonzero elements. Counting $b$ and $-b$ only once, the number of nontrivial inequalities is
$$
\sum_{\substack{3\leq k\leq n\\ k\text{ odd}}}2^{k-1}\binom{n}{k}
=\frac{3^n-(-1)^n}{4}-n.
$$
Only $4\binom{n}{3}$ of these are triangle inequalities.

\begin{theorem}\label{thm:signed}
As $n\rightarrow\infty$, $\Pr(\mathcal{A}_n)\sim\Pr(C\notin\mathcal{M}_n)$.
\end{theorem}

For a signed subset of size $k\geq5$, a violation implies that the corresponding principal submatrix $H$ satisfies
$$
\det(H)\leq D_k=\frac{1}{k}\Bigl(1+\frac{1}{k}\Bigr)^{k-1}\leq D_5=\frac{1296}{3125}<\frac{16}{27}.
$$
In the example in Section~\ref{sec:prelim}, $\det(C(-1/5))=D_5$. For fixed $k$, the determinant bound suffices because the number of signed subsets of size $k$ grows only at a polynomial rate in $n$. For $k\geq51$ we condition on all but 50 of the vectors $u_i$ in the subset. The resulting bound, summed over all such signed subsets, is at most a polynomial in $n$ times $(9D_{50})^{n/2}$, where $9D_{50}<16/27$.

\paragraph{Hypermetric inequalities.}
We now allow the nonzero elements of $b$ to be arbitrary integers, subject to the restriction that their sum is odd.

\begin{theorem}\label{thm:hyper}
As $n\rightarrow\infty$, $\Pr(C\notin\mathcal{H}_n)\sim\Pr(C\notin\mathcal{M}_n)$, so that
$$
1-\frac{\operatorname{Vol}(\mathcal{H}_n)}{\operatorname{Vol}(\mathcal{E}_n)}
\sim\frac{n^{5/2}}{\sqrt{2\pi}}\Bigl(\frac{16}{27}\Bigr)^{n/2}.
$$
\end{theorem}

Theorem~\ref{thm:signed} follows from Theorem~\ref{thm:hyper}. We give a separate proof because we use the argument for signed subsets in Proposition~\ref{prop:rays}(i).

The difficulty is that there are infinitely many choices of the coefficients, even for a given support. A violation of a hypermetric inequality other than a triangle inequality requires $\|b\|^2\geq5$. By Lemma~\ref{lem:det}, the determinant of the corresponding principal submatrix is then less than $e/5<16/27$. This bound covers all choices of the coefficients on a given support. For supports of size 50 or more, we use the determinant bound after conditioning on all but the 50 vectors $u_i$ with the largest $|b_i|$. The bound holds simultaneously for all choices of these 50 coefficients with a given lower bound on their absolute values. The distribution of $\lambda_{\min}(C)$ in Lemma~\ref{lem:uniform}(f) allows us to limit the size of the remaining coefficients.

The restriction that the elements of $b$ have an odd sum is important for the rate. If we omit this restriction, we obtain the following result.

\begin{proposition}\label{prop:hyper}
As $n\rightarrow\infty$,
$$
\Pr\bigl(b^\prime Cb<1\text{ for some }b\in\mathbb{Z}^n\setminus\{0\}\bigr)\sim d\Pr(|C_{12}|>\tfrac{1}{2})\sim\frac{2n^{3/2}}{\sqrt{2\pi}}\Bigl(\frac{3}{4}\Bigr)^{n/2}.
$$
\end{proposition}

In the representation of Lemma~\ref{lem:uniform}, the event in Proposition~\ref{prop:hyper} is that the lattice generated by $u_1,\ldots,u_n$ contains a nonzero vector of length less than one. The leading contribution is from the vectors $u_i\pm u_j$. Since
$$
\min\{\|u_i+u_j\|^2,\|u_i-u_j\|^2\}=2(1-|C_{ij}|),
$$
one of the two vectors has length less than one if and only if $|C_{ij}|>1/2$. The corresponding coefficients have an even sum, and every cut matrix violates the restriction $|C_{ij}|\leq1/2$. This explains why the base is $D_2=3/4$ in Proposition~\ref{prop:hyper} and $D_3=16/27$ in Theorem~\ref{thm:hyper}.

\begin{remark}\label{rem:local}
Consider any nontrivial inequality $\sum_{i<j}w_{ij}C_{ij}\leq w_0$ that is valid for $\mathcal{K}_n$. Since $I_n$ is an interior point, $w_0>0$. If $\sum_{i<j}|w_{ij}|\leq Kw_0$, the inequality holds whenever $\max_{i<j}|C_{ij}|\leq1/K$. By Lemma~\ref{lem:uniform}(e), all such inequalities with $K\leq K_n$ hold simultaneously with probability tending to one if $K_n=o(\sqrt{n/\log n})$. For a signed-subset inequality we can take $K=|S|$, so that this argument covers subsets of size $o(\sqrt{n/\log n})$. Theorem~\ref{thm:signed} covers subsets of all sizes.
\end{remark}

To relate these results to the volume ratio, write
$$
1-R_n=\Pr(C\notin\mathcal{H}_n)+\Pr(C\in\mathcal{H}_n\setminus\mathcal{K}_n).
$$
Theorem~\ref{thm:hyper} gives an asymptotic equivalent for the first term. The second is the probability that $C$ satisfies every hypermetric inequality and yet is unattainable as a Kendall correlation matrix. Whether the second term is of smaller order than the first remains an open question. In Section~\ref{sec:gauge} we establish that $R_n\rightarrow1$ by showing that, with probability tending to one, $C$ is a convex combination of cut matrices.

%Section 5
\section{The Volume Ratio and Its Estimation}\label{sec:gauge}

How far can we move from $I_n$ in the direction of a given correlation matrix before the correlations cease to be jointly attainable as Kendall correlations? As in Section~\ref{sec:arcsine}, the answer to this question gives a representation of the relative volume. We use this representation to study the limit of $R_n$ and to estimate $R_n$ in finite dimensions.

\subsection{The Gauge of the Cut Polytope}

For $C\in\mathcal{E}_n$ with $C\neq I_n$ we define
$$
s_{\mathcal{K}}(C)=\sup\{s\geq0:I_n+s(C-I_n)\in\mathcal{K}_n\}.
$$
Thus $C$ is attainable as a Kendall correlation matrix if and only if $s_{\mathcal{K}}(C)\geq1$. We refer to $s_{\mathcal{K}}(C)$ as the gauge of the cut polytope along the ray through $C$. It is the reciprocal of the Minkowski functional of $\mathcal{K}_n-I_n$ evaluated at $C-I_n$.

The ray reaches the boundary of the elliptope at $s=1/(1-\lambda_{\min}(C))$. Hence the fraction of the segment from $I_n$ to $C^\partial$ that is in the cut polytope is
$$
q(C)=(1-\lambda_{\min}(C))s_{\mathcal{K}}(C),
$$
where $C^\partial$ is defined in Section~\ref{sec:arcsine}. We refer to $q(C)$ as the gauge ratio. It depends on $C$ only through the direction of $C-I_n$.

\begin{figure}[t]
\centering
\includegraphics[width=\textwidth]{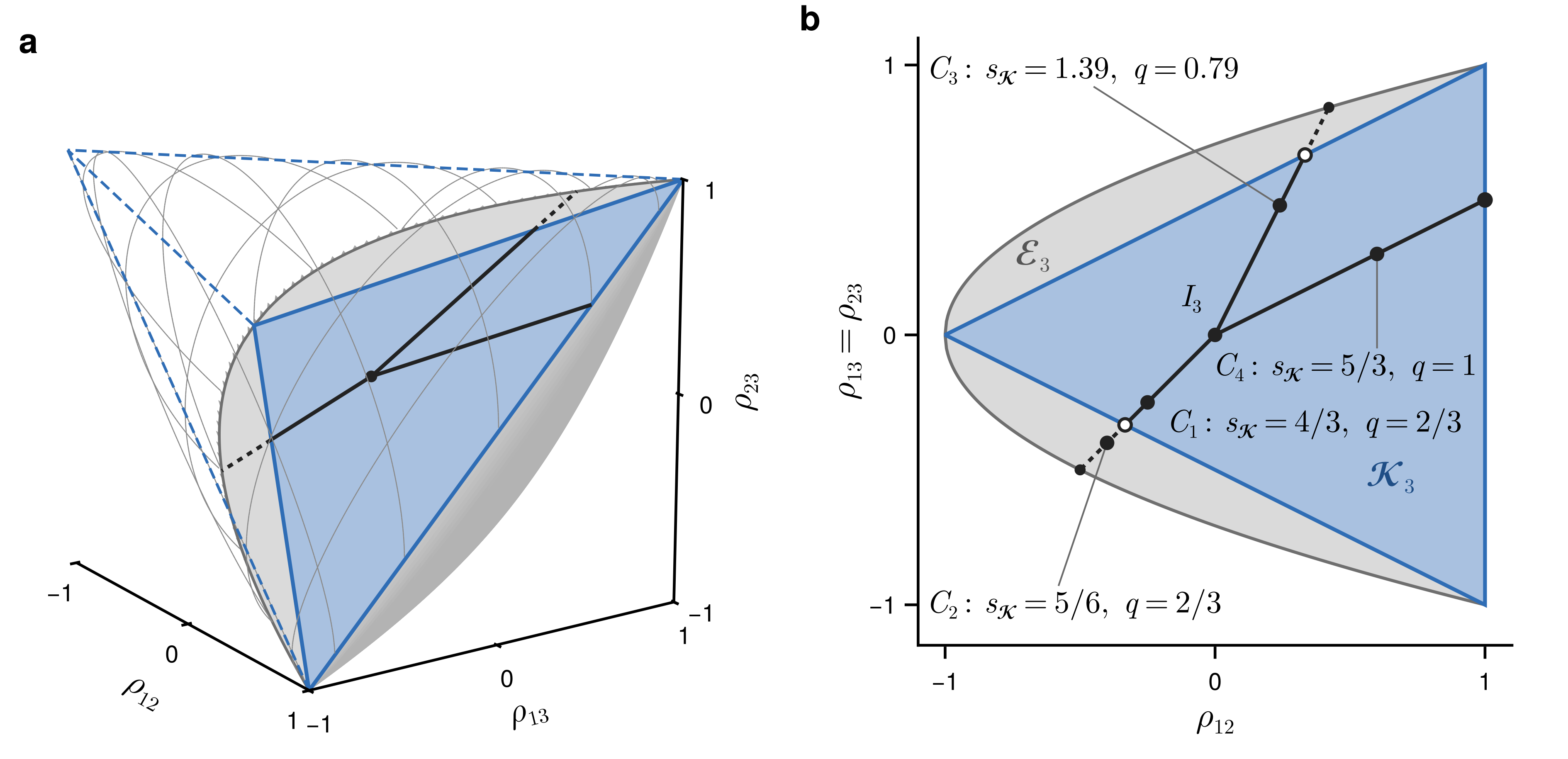}
\caption{The gauge and the gauge ratio for $n=3$. Panel (a) shows the elliptope and the cut polytope in the coordinates $(\rho_{12},\rho_{13},\rho_{23})$, cut along the plane $\rho_{13}=\rho_{23}$. Panel (b) shows the section in this plane. The section of $\mathcal{K}_3$ is the triangle, and that of $\mathcal{E}_3$ is bounded by the parabola $\rho_{13}^2=(1+\rho_{12})/2$ and the line $\rho_{12}=1$. The solid part of each ray from $I_3$ is in $\mathcal{K}_3$, and the dotted part extends to the boundary of $\mathcal{E}_3$. The fraction of the segment that is solid is $q(C)$.}\label{fig:gauge}
\end{figure}

Consider the matrices $C_1$ and $C_2$ in Figure~\ref{fig:gauge}(b), with common correlations $-1/4$ and $-2/5$, respectively. Along this ray the smallest attainable Kendall correlation is $-1/3$, and the smallest Pearson correlation is $-1/2$. Thus
$$
s_{\mathcal{K}}(C_1)=\frac{4}{3},\qquad
s_{\mathcal{K}}(C_2)=\frac{5}{6},\qquad\text{and}\qquad
q(C_1)=q(C_2)=\frac{2}{3}.
$$
So $C_1\in\mathcal{K}_3$ and $C_2\notin\mathcal{K}_3$. For a uniform draw from $\mathcal{E}_3$, the conditional probability of membership given this direction is $(2/3)^3=8/27$. The exponent is the dimension of the elliptope.

\begin{proposition}\label{prop:gauge}
Let $C$ be uniformly distributed on $\mathcal{E}_n$, let $\theta$ denote the direction of $C-I_n$, and let $\psi_n(\varepsilon)=\Pr(q(C)\geq1-\varepsilon)$.\\
(i) The variable $1-\lambda_{\min}(C)$ is distributed as $U^{1/d}$, where $U$ is uniform on $(0,1)$, and is independent of $\theta$ and hence of $q(C)$. Moreover, $C\in\mathcal{K}_n$ if and only if $1-\lambda_{\min}(C)\leq q(C)$.\\
(ii) $\Pr(C\in\mathcal{K}_n|\theta)=q(C)^d$ and $R_n=\mathbb{E}[q(C)^d]$.\\
(iii) For all $\varepsilon\in(0,1)$, $(1-\varepsilon)^d\psi_n(\varepsilon)\leq R_n\leq(1-\varepsilon)^d+\psi_n(\varepsilon)$.\\
(iv) $d^{-1}\log R_n\rightarrow0$ if and only if $d^{-1}\log\psi_n(\varepsilon)\rightarrow0$ for every fixed $\varepsilon\in(0,1)$.\\
(v) $R_n\rightarrow1$ if and only if $d(1-q(C))\overset{p}{\rightarrow}0$.\\
(vi) $d^{-1}\log R_n=\sup_{0<t\leq1}\{\log t+d^{-1}\log\Pr(q(C)\geq t)\}+O(d^{-1}\log d)$.
\end{proposition}

To see why the power $d$ appears in part (ii), consider all rays with directions in a given set. Shortening each segment from $I_n$ to the boundary of $\mathcal{E}_n$ by the same factor $t\in[0,1]$ multiplies their combined volume by $t^d$. Thus, conditional on the direction, the fraction of the distance to the boundary covered by a uniform draw has distribution function $t^d$.

Parts (iv) and (v) distinguish two questions about $R_n$. For the limit of $d^{-1}\log(1/R_n)$ to be zero, it suffices that $\Pr(q(C)\geq1-\varepsilon)=e^{-o(d)}$ for each fixed $\varepsilon\in(0,1)$. For $R_n$ to tend to one, we need $1-q(C)=o_p(1/d)$. For example, if the cut polytope were to occupy the same fraction $1-1/d$ of every ray, the volume ratio would tend to $e^{-1}$ even though the fraction tends to one.

\subsection{The Limit of the Volume Ratio}

We first show how an approximation of $C$ by a convex combination of cut matrices suffices to answer the question of \citet{AvisDevroyeDeza:2026}.

\begin{theorem}\label{thm:open}
Let $C$ be uniformly distributed on $\mathcal{E}_n$. The Frobenius distance from $C$ to $\mathcal{K}_n$ is $O_p(n^{-1/2})$, and there is a constant $c>0$ such that, for all sufficiently large $n$,
$$
R_n\geq\tfrac{3}{4}(1+cn^{-1/2})^{-d}.
$$
Hence $d^{-1}\log(1/R_n)=O(n^{-1/2})$, and the limit in the open problem of \citet{AvisDevroyeDeza:2026} is zero.
\end{theorem}

The main step in the proof is to construct a weighted average $S$ of cut matrices for which $\|C-S\|_F=O_p(n^{-1/2})$. To see how this gives a volume bound, recall from Section~\ref{sec:arcsine} that $\Phi(\mathcal{E}_n)\subseteq\mathcal{K}_n$. If $A$ is symmetric with zero diagonal and $\|A\|_F\leq2/\pi$, the matrix with unit diagonal and off-diagonal elements $\sin(\tfrac{\pi}{2}A_{ij})$ is within Frobenius distance one of $I_n$ and is therefore positive semidefinite. Thus $I_n+A\in\mathcal{K}_n$.

It follows that, whenever $\|C-S\|_F\leq2\varepsilon/\pi$ with $\varepsilon>0$,
$$
I_n+\tfrac{1}{1+\varepsilon}(C-I_n)
=\tfrac{1}{1+\varepsilon}S+\tfrac{\varepsilon}{1+\varepsilon}
\left(I_n+\tfrac{1}{\varepsilon}(C-S)\right)\in\mathcal{K}_n.
$$
For $\varepsilon=cn^{-1/2}$ with $c$ sufficiently large, this holds with probability at least $3/4$ for all large $n$. The transformation on the left multiplies volumes by $(1+\varepsilon)^{-d}$, which gives the lower bound in Theorem~\ref{thm:open}.

For any fixed $c>0$ this lower bound tends to zero. To establish that $R_n\rightarrow1$, we show that the weights can be chosen to reproduce $C$ exactly with probability tending to one. A useful observation is that in any representation $C=\sum_x\lambda_x xx^\prime$ of a nonsingular $C$ as a convex combination of cut matrices,
$$
\sum_x\lambda_x x^\prime C^{-1}x
=\operatorname{tr}\left(C^{-1}\sum_x\lambda_x xx^\prime\right)=n.
$$
Thus the weighted average of $x^\prime C^{-1}x$ is $n$. Our main result shows that we can also bound the largest value of $x^\prime C^{-1}x$ among the cuts needed to represent $C$.

\begin{theorem}\label{thm:limit}
Let $C$ be uniformly distributed on $\mathcal{E}_n$, let $m=n+1$, and let
$$
\mathcal{K}_n^\ast(C)=\operatorname{conv}\{xx^\prime:x\in\{-1,1\}^n,\ x^\prime C^{-1}x\leq m+2\sqrt{m}\}.
$$
For every $\alpha>0$,
$$
\Pr\{C\notin\operatorname{int}\mathcal{K}_n^\ast(C)\}=O(n^{-\alpha}),
$$
where the interior is relative to the $d$ off-diagonal coordinates. In particular, $1-R_n=O(n^{-\alpha})$ for every $\alpha>0$, and $R_n\rightarrow1$.
\end{theorem}

The proof of Theorem~\ref{thm:limit} considers all hyperplanes through $C$. For a nonzero symmetric matrix $A$ with zero diagonal, let
$$
Q_A(x)=x^\prime Ax-\operatorname{tr}(AC).
$$
If $C$ is outside $\mathcal{K}_n^\ast(C)$ or on its boundary, there is an $A$ for which $Q_A(x)\leq0$ for all the cuts in the definition of $\mathcal{K}_n^\ast(C)$. For any nonnegative weights $W_x$ on these cuts, H\"{o}lder's inequality then gives
$$
\left(\sum_xW_xQ_A(x)^2\right)^7
\leq\left|\sum_xW_xQ_A(x)\right|^6\sum_xW_xQ_A(x)^8.
$$
Here we have used that $\sum_xW_x|Q_A(x)|=|\sum_xW_xQ_A(x)|$ when all the terms have the same sign. We construct weights for which the left-hand side exceeds the right-hand side simultaneously for all such $A$, except on an event of probability $O(n^{-\alpha})$. Thus no hyperplane through $C$ can have all the cuts on one side.

The proofs of Theorems~\ref{thm:open} and \ref{thm:limit} are outlined in the Appendix and given in full in Sections~S.3 and~S.4 of the Supplement. All statements in Theorem~\ref{thm:limit} have been verified in Lean 4 with Mathlib. For Theorem~\ref{thm:open}, the limit of $d^{-1}\log(1/R_n)$ has been verified using the bound $R_n\geq\tfrac34(1+6\cdot10^5n^{-1/4})^{-d}$ for $n\geq10^8$. The verification of Theorem~\ref{thm:open} does not cover the bound on the Frobenius distance or the rate $n^{-1/2}$ in its statement.

\paragraph{Uniform distributions on the two sets.}
Theorem~\ref{thm:limit} has a useful implication for the distribution of statistics of a random correlation matrix.

\begin{corollary}\label{cor:tv}
Let $P_n$ and $Q_n$ denote the uniform distributions on $\mathcal{E}_n$ and $\mathcal{K}_n$, respectively. For every $\alpha>0$,
$$
\sup_A|P_n(A)-Q_n(A)|=1-R_n=O(n^{-\alpha}),
$$
where the supremum is over measurable sets $A$.
\end{corollary}

To see this, note that $Q_n$ is $P_n$ conditional on $\mathcal{K}_n$, so that
$$
P_n(A)-Q_n(A)=P_n(A\setminus\mathcal{K}_n)-(1-R_n)Q_n(A).
$$
Both terms on the right are between zero and $1-R_n$, and equality in the bound is attained for $A=\mathcal{K}_n$. Thus any distributional limit for a statistic of a uniform draw from $\mathcal{E}_n$ also holds for a uniform draw from $\mathcal{K}_n$. For example, by Lemma~\ref{lem:uniform}(f), for fixed $x\geq0$ and $d>x$,
$$
P_n\{d\lambda_{\min}(C)>x\}=(1-x/d)^d\rightarrow e^{-x}.
$$
It follows that $d\lambda_{\min}(C)\overset{d}{\rightarrow}\operatorname{Exp}(1)$ also when $C$ is uniformly distributed on the cut polytope.

\paragraph{Sample Pearson correlation matrices.}
In the Introduction we considered the sample correlation matrix of $n$ independent normal variables with $T=n+2$ observations. The choice of $T$ gives the uniform distribution on $\mathcal{E}_n$. For the question of attainability as a Kendall correlation matrix, the following result gives a sharp distinction between $T=n$ and $T=n+1$.

\begin{corollary}\label{cor:samplesize}
Let $\hat{C}_{n,T}$ be the usual sample Pearson correlation matrix computed from $T$ independent observations on $n$ independent standard normal variables. For $3\leq T\leq n$,
$$
\Pr(\hat{C}_{n,T}\in\mathcal{K}_n)=0.
$$
For every $\alpha>0$,
$$
\sup_{T\geq n+1}\Pr(\hat{C}_{n,T}\notin\operatorname{int}\mathcal{K}_n)=O(n^{-\alpha}).
$$
\end{corollary}

Thus, with $n$ observations the sample correlations are almost surely unattainable as the population Kendall correlations of any distribution with continuous margins. With one additional observation they are jointly attainable with probability tending to one. The case $T=2$ is exceptional, since the sample correlation matrix is then a cut matrix.

\paragraph{Inequalities that bind along a ray.}
An inequality can hold at $C$ and be violated farther out on the same ray, as illustrated by $C_1$ and $C_2$ in Figure~\ref{fig:gauge}. We now ask how far along the ray we can go before a signed-subset or a hypermetric inequality binds. Let $q_{\mathcal{H}}(C)$ be defined as $q(C)$ with $\mathcal{K}_n$ replaced by $\mathcal{H}_n$, so that $q(C)\leq q_{\mathcal{H}}(C)\leq1$.

\begin{proposition}\label{prop:rays}
There is a constant $c>0$ such that the following holds for all sufficiently large $n$.\\
(i) The probability that $b^\prime C^\partial b\leq1$ for some $b\in\{-1,0,1\}^n$ with an odd number of nonzero elements, at least three, is at most $e^{-cn}$.\\
(ii) We have
$$
\frac{\operatorname{Vol}(\mathcal{H}_n)}{\operatorname{Vol}(\mathcal{E}_n)}
=\mathbb{E}[q_{\mathcal{H}}(C)^d]\geq1-e^{-cn}
\quad\text{and}\quad
\Pr\{d(1-q_{\mathcal{H}}(C))\geq x\}\leq\frac{e^{-cn}}{1-e^{-x}},\qquad x>0.
$$
\end{proposition}

By part (i), with probability tending to one, all nontrivial signed-subset inequalities hold strictly even at $C^\partial$. For the larger family of hypermetric inequalities, part (ii) shows that, for any fixed $x>0$, the probability that the ray leaves $\mathcal{H}_n$ before covering the fraction $1-x/d$ of the segment tends to zero at an exponential rate. For the cut polytope itself, Theorem~\ref{thm:limit} and Proposition~\ref{prop:gauge}(v) give $d(1-q(C))\overset{p}{\rightarrow}0$.

\subsection{Estimates of the Volume Ratio}\label{sec:numerics}

The exact values $R_3=16/(3\pi^2)\approx0.540$ and $R_4\approx0.243$, together with Theorem~\ref{thm:limit}, imply that $R_n$ is nonmonotone in $n$. The theorem gives little guidance as to where the minimum occurs or how large $n$ has to be for $R_n$ to be close to one. We address these questions numerically.

Let $C_1,\ldots,C_N$ be independent uniform draws from $\mathcal{E}_n$, and let $q_i=q(C_i)$. We estimate $R_n$ by
$$
\hat{R}_n=\frac{1}{N}\sum_{i=1}^N q_i^d.
$$
For fixed $N$ the estimator is unbiased by Proposition~\ref{prop:gauge}(ii). We could also estimate $R_n$ by the share of draws for which $s_{\mathcal{K}}(C_i)\geq1$. Conditioning on the directions of the draws gives $\hat{R}_n$ and reduces the variance by
$$
\frac{R_n(1-R_n)}{N}-\operatorname{Var}(\hat{R}_n)
=\frac{1}{N}\mathbb{E}[q(C)^d\{1-q(C)^d\}].
$$
The two estimates are in close agreement (Table~S.3 of the Supplement). For the dimensions $n\geq36$ in Table~\ref{tab:cg}, the estimated variance of $\hat{R}_n$ is between one third and about one half of that of the sample proportion. We describe how we compute and bound the gauge in Section~\ref{sec:gaugecomputation}.

\paragraph{The minimum of the volume ratio.}
Table~\ref{tab:exact} reports the estimates for $4\leq n\leq20$. The estimates are below $0.001$ for $13\leq n\leq19$, and the two smallest are
$$
\hat{R}_{15}=0.0006172\qquad\text{and}\qquad\hat{R}_{16}=0.0006181.
$$
The estimates for $n=14$ and $n=17$ are about nine percent larger. The difference between the estimates for $n=15$ and $n=16$ is too small to discern in Figure~\ref{fig:ratio}.

\begin{table}[htb]
\centering
\begin{tabular*}{\textwidth}{@{\extracolsep{\fill}}rrrcccc@{}}
\toprule
$n$ & $d$ & $N$ & $10^3\hat{R}_n$ & $10^3R_n$ & $-d^{-1}\log\hat{R}_n$ & Median of $q$\\
\midrule
4 & 6 & $2\times10^9$ & 243.168 (0.0012) & 243.171 & 0.2357 & 0.767\\
5 & 10 & $2\times10^9$ & 102.597 (0.0018) & 102.593 & 0.2277 & 0.774\\
6 & 15 & $2\times10^9$ & 43.2540 (0.0025) & 43.2539 & 0.2094 & 0.784\\
7 & 21 & $2\times10^9$ & 18.9723 (0.0034) & 18.9718 & 0.1888 & 0.796\\
8 & 28 & $10^9$ & 8.8873 (0.0066) &  & 0.1687 & 0.807\\
9 & 36 & $10^9$ & 4.5235 (0.0089) &  & 0.1500 & 0.818\\
10 & 45 & $10^9$ & 2.5285 (0.012) &  & 0.1329 & 0.829\\
11 & 55 & $10^9$ & 1.5615 (0.015) &  & 0.1175 & 0.839\\
12 & 66 & $10^9$ & 1.0669 (0.018) &  & 0.1037 & 0.849\\
13 & 78 & $10^9$ & 0.8071 (0.022) &  & 0.0913 & 0.859\\
14 & 91 & $10^9$ & 0.6730 (0.025) &  & 0.0803 & 0.868\\
15 & 105 & $3\times10^9$ & 0.6172 (0.016) &  & 0.0704 & 0.877\\
16 & 120 & $3\times10^9$ & 0.6181 (0.018) &  & 0.0616 & 0.886\\
17 & 136 & $10^7$ & 0.672 (0.31) &  & 0.0537 & 0.894\\
18 & 153 & $10^7$ & 0.782 (0.32) &  & 0.0468 & 0.903\\
19 & 171 & $10^7$ & 0.980 (0.31) &  & 0.0405 & 0.911\\
20 & 190 & $10^7$ & 1.302 (0.29) &  & 0.0350 & 0.919\\
\bottomrule
\end{tabular*}
\caption{Estimates of the volume ratio based on $N$ uniform draws from $\mathcal{E}_n$. The fourth column gives $10^3\hat{R}_n$ with the relative standard error in percent in parentheses. The exact values in the fifth column use the volumes of $\mathcal{K}_n$ in Table~1 of \citet{AvisDevroyeDeza:2026} and the closed-form expression for the volume of $\mathcal{E}_n$. For $n\leq16$ the median of $q$ is based on the first $10^7$ draws.\label{tab:exact}}
\end{table}

For each of $n=15$ and $n=16$ we computed three batches of $10^9$ draws. Using all three batches and the unrounded estimates, we obtain
$$
\hat{R}_{16}-\hat{R}_{15}=8.96\times10^{-7}
\qquad\text{with standard error}\qquad 1.48\times10^{-7}.
$$
The second and third batches were added after inspecting the earlier results. For the third batch alone the difference is $1.18\times10^{-6}$ with a standard error of $2.56\times10^{-7}$. Thus we find strong evidence that $R_{15}<R_{16}$. Our smallest estimate among the dimensions in Tables~\ref{tab:exact} and \ref{tab:cg} occurs at $n=15$.

For $n=4,\ldots,7$ the estimates differ from the exact values by $-0.8$, $2.5$, $0.1$, and $0.8$ standard errors, respectively. In each of these dimensions we used two batches of $10^9$ draws with different seeds. The second batch was added because the estimate for $n=5$ in the first batch exceeded the exact value by $3.8$ standard errors. For the second batch alone the difference was $-0.3$ standard errors.

\paragraph{The increase in the volume ratio.}
Table~\ref{tab:cg} reports the results for selected dimensions from $n=16$ to $n=52$, including a second set of estimates for $n=16$ and $n=20$. The estimate increases to $0.034$ for $n=28$ and to $0.633$ for $n=40$, where it exceeds $R_3$. For $n=52$ the estimate is $0.962$. The normal approximation gives the 95 percent confidence intervals $[0.626,0.639]$ for $R_{40}$ and $[0.960,0.964]$ for $R_{52}$.

\begin{table}[htb]
\centering
\begin{tabular*}{\textwidth}{@{\extracolsep{\fill}}rrrccccccc@{}}
\toprule
 & & & Median & \multicolumn{3}{c}{Quantiles of $d(1-q)$} & & & Lower\\
\cmidrule(lr){5-7}
$n$ & $d$ & $N$ & of $q$ & 10\% & 50\% & 90\% & $\hat{R}_n$ & $N_{\mathrm{eff}}$ & bound\\
\midrule
16 & 120 & 100{,}000 & 0.8859 & 7.73 & 13.7 & 21.3 & $6.2\times10^{-4}$ (3.0) & 1{,}086 & 0.917\\
20 & 190 & 40{,}000 & 0.9190 & 7.41 & 15.4 & 27.0 & $1.4\times10^{-3}$ (4.9) & 412 & 0.951\\
24 & 276 & 10{,}000 & 0.9480 & 5.24 & 14.3 & 31.1 & $5.9\times10^{-3}$ (5.5) & 317 & 0.971\\
28 & 378 & 10{,}000 & 0.9732 & 2.45 & 10.1 & 30.5 & 0.034 (3.1) & 927 & 0.983\\
32 & 496 & 10{,}000 & 0.9905 & 0.587 & 4.73 & 26.8 & 0.144 (1.7) & 2{,}641 & 0.990\\
36 & 630 & 10{,}000 & 0.9982 & 0.103 & 1.15 & 18.0 & 0.380 (0.9) & 5{,}423 & 0.994\\
40 & 780 & 10{,}000 & 0.99965 & 0.0228 & 0.276 & 6.01 & 0.633 (0.5) & 7{,}731 & 0.996\\
44 & 946 & 10{,}000 & 0.99993 & 0.0056 & 0.0685 & 0.808 & 0.817 (0.3) & 9{,}093 & 0.997\\
45 & 990 & 10{,}000 & 0.99995 & 0.0041 & 0.0491 & 0.585 & 0.852 (0.3) & 9{,}294 & 0.997\\
48 & 1{,}128 & 10{,}000 & 0.99998 & 0.0016 & 0.0196 & 0.261 & 0.914 (0.2) & 9{,}640 & 0.997\\
52 & 1{,}326 & 10{,}000 & 1.00000 & 0.0004 & 0.0058 & 0.0888 & 0.962 (0.1) & 9{,}863 & 0.998\\
\bottomrule
\end{tabular*}
\caption{The gauge ratio and estimates of $R_n$ for selected dimensions. The quantiles are those of $d(1-q(C))$. The relative standard error of $\hat{R}_n$ in percent is given in parentheses. The last two columns give the effective number of draws and the one-sided 95 percent lower confidence bound $(0.05\hat{R}_n)^{1/d}$ for $R_n^{1/d}$.\label{tab:cg}}
\end{table}

The median of $q(C)$ increases throughout Table~\ref{tab:exact}, including the dimensions where $\hat{R}_n$ decreases. The reason the two can move in opposite directions is that the exponent $d$ also increases. For example, the median of $q(C)$ for $n=16$ in Table~\ref{tab:cg} is $0.8859$. Raising this number to the power $120$ gives $4.9\times10^{-7}$, whereas the average of $q_i^{120}$ is $6.2\times10^{-4}$. Thus a relatively small share of the draws accounts for most of the estimate.

To quantify this effect, let $w_i=q_i^d$ and define the effective number of draws by
$$
N_{\mathrm{eff}}=\frac{(\sum_{i=1}^N w_i)^2}{\sum_{i=1}^N w_i^2}.
$$
For $n=16$ the effective number is $1{,}086$ out of $100{,}000$ draws, and for $n=20$ it is $412$ out of $40{,}000$. For $n\geq40$ it exceeds three quarters of the number of draws. The relative standard error of $\hat{R}_n$ is below one percent for $n\geq36$.

By Proposition~\ref{prop:gauge}(v), the relevant scale for the limit of $R_n$ is $d(1-q(C))$. Its median decreases from $4.73$ for $n=32$ to $0.276$ for $n=40$ and $0.0058$ for $n=52$. The last number illustrates why it is useful to report this variable. The corresponding median of $q(C)$ rounds to one at five decimal places.

The last column of Table~\ref{tab:cg} gives a lower confidence bound for $R_n^{1/d}$. Since $\hat{R}_n$ is nonnegative and unbiased, Markov's inequality gives
$$
\Pr\{R_n^{1/d}\geq(\alpha\hat{R}_n)^{1/d}\}\geq1-\alpha,\qquad 0<\alpha<1.
$$
For $\alpha=0.05$ the lower bound increases from $0.917$ for $n=16$ to $0.998$ for $n=52$. For comparison, the lower bound in (\ref{eq:ADD}) gives $R_n^{1/d}\geq2/\pi\approx0.637$.

\paragraph{Which inequalities bind?}
The increase in $R_n$ is partly explained by the decrease in the probability of violating a triangle inequality. Among the draws that satisfy all the triangle inequalities, the share in $\mathcal{K}_n$ also increases, from $0.23$ for $n=32$ to $0.70$ for $n=40$ and $0.97$ for $n=52$ (Table~S.3 of the Supplement).

Table~S.4 of the Supplement classifies the inequality that supports $\mathcal{K}_n$ at the point where the ray through $C$ leaves the polytope. We distinguish triangle inequalities, other signed-subset inequalities, hypermetric inequalities with $\max_i|b_i|\geq2$, and a fourth group for which the supporting inequality was not identified as hypermetric. The classification is numerical. For $n\geq32$ we reexamined all $49{,}702$ draws initially assigned to the fourth group. We reclassified four draws, all for $n=40$, as hypermetric. Table~S.4 incorporates these changes. For eight draws the additional comparison of bounds was inconclusive.

The share of rays that leave through a triangle inequality decreases from $0.79$ for $n=16$ to $0.31$ for $n=32$ and $0.009$ for $n=52$. The share in the fourth group increases from $0.11$ for $n=32$ to $0.70$ for $n=40$ and $0.99$ for $n=52$. Yet the median of $d(1-q(C))$ in this group decreases from $0.77$ to $0.16$ and $0.0056$, respectively. Thus the inequalities in the fourth group bind more frequently, but they bind much closer to the boundary of the elliptope.

For $n=52$, for example, $9{,}874$ of the $10{,}000$ rays are in the fourth group. Only $280$ of the corresponding draws are outside $\mathcal{K}_n$. These $280$ draws account for $74$ percent of the $379$ draws outside the cut polytope.

\subsection{Computing the Gauge}\label{sec:gaugecomputation}

Let $a=\operatorname{vecl}(C)$ and $v(x)=\operatorname{vecl}(xx^\prime)$. Since $x$ and $-x$ define the same cut, we restrict attention to the $2^{n-1}$ sign vectors with $x_1=1$. The gauge is the value of the linear program
$$
s_{\mathcal{K}}(C)=\max_{s,\lambda}\left\{s:\sum_x\lambda_xv(x)=sa,\ \sum_x\lambda_x=1,\ \lambda_x\geq0\right\}.
$$
For $n=40$ there are about $5.5\times10^{11}$ distinct cuts. We solve the program for a subset of the cuts and use the dual solution to determine which cuts to add.

\paragraph{Bounds on the gauge.}
For any nonnegative weights $\lambda_x$ that sum to one and any $y\in\mathbb{R}^d$ with $y^\prime a=1$, we have, for $s\geq0$,
$$
\frac{s}{1+\varepsilon}\leq s_{\mathcal{K}}(C)\leq\max_x y^\prime v(x),
\qquad
\varepsilon=\left\|sa-\sum_x\lambda_xv(x)\right\|_1.
$$
The lower bound allows for an error in the solution of the linear program. To see this, let $z=\sum_x\lambda_xv(x)$. In the off-diagonal coordinates the cut polytope contains the unit ball of the $\ell_1$ norm, because each of the $2d$ signed unit vectors is the average of the cuts with $x_ix_j$ fixed at $1$ or $-1$ for one pair. For $\varepsilon>0$ we have
$$
\frac{sa}{1+\varepsilon}=\frac{1}{1+\varepsilon}z+
\frac{\varepsilon}{1+\varepsilon}\frac{sa-z}{\varepsilon},
$$
which is a convex combination of two points in the cut polytope. The upper bound follows by premultiplying the equality constraint by $y^\prime$.

An upper bound is particularly simple to compute when we recognize a hypermetric inequality. For any such $b$ with $b^\prime Cb<b^\prime b$, we have
$$
s_{\mathcal{K}}(C)\leq\frac{b^\prime b-1}{b^\prime b-b^\prime Cb},
$$
by applying the inequality to $I_n+s(C-I_n)$. This avoids the maximization over cuts.

\paragraph{The search over cuts.}
For Table~\ref{tab:exact} we start with about $4d$ cuts, solve the restricted program by an interior-point method, and evaluate $y^\prime v(x)$ for every cut. We add cuts that violate the current dual inequality and repeat. If necessary, we use a simplex method with complete enumeration.

For Table~\ref{tab:cg} we use two methods of column generation. The first uses a primal simplex method and searches for improving cuts by changing one or more signs of a cut. When this search fails, we enumerate all cuts. We use this method for $n\leq28$ and for $4{,}000$ draws in each of the dimensions $n=32$ and $n=36$.

For the remaining draws we use an interior-point method and select the initial cuts using $x^\prime X^{-1}x$, where $X$ is a positive definite matrix on the ray close to $C$. We can compute an upper bound without evaluating every cut. Let $Y$ be the symmetric matrix with zero diagonal and $\operatorname{vecl}(Y)=y$. For $z\in\mathbb{R}^n$ and $\gamma>0$ such that $Q=\operatorname{diag}(z)-\gamma Y$ is positive definite, we have
$$
y^\prime v(x)\geq\tau\qquad\Longleftrightarrow\qquad
x^\prime Qx\leq\sum_{i=1}^n z_i-2\gamma\tau.
$$
Thus we need only search for sign vectors in an ellipsoid. We choose $z$ and $\gamma$ so that $Q^{-1}$ is the correlation matrix with the largest determinant subject to $y^\prime\operatorname{vecl}(Q^{-1})=\tau$. With this choice, $\sum_i z_i-2\gamma\tau=\operatorname{tr}(QQ^{-1})=n$. Using a triangular factorization of $Q$, we assign the signs one at a time. We discard a partial assignment as soon as the sum of the squares already determined exceeds the bound, allowing for rounding errors. If the search finds no cut at or above $\tau$, then $\tau$ is an upper bound for the gauge. Related searches for short vectors in lattices are described by \citet{FinckePohst:1985} and \citet{SchnorrEuchner:1994}.

The computations are implemented in Julia \citep{Bezanson:2017}, and we use HiGHS \citep{HuangfuHall:2018} to obtain the initial basis for the simplex method. For Table~\ref{tab:cg} the seed for draw $r$ in dimension $n$ is $19611225\times10^9+10^5n+r$, starting at $r=0$. The second method takes about 20 seconds per draw for $n=40$ and four minutes for $n=52$ on a single processor.

\paragraph{Numerical accuracy.}
Let $s_L$ and $s_U$ denote the lower and upper bounds on the gauge, including the allowance for rounding errors. Our target is $s_U-s_L\leq10^{-7}$. These bounds also give bounds on $q(C)$ and hence on $\hat{R}_n$. A certificate for the gauge does not establish that the supporting inequality defines a facet.

To assess the effect of the numerical tolerance, let $q_{i,L}$ and $q_{i,U}$ denote the bounds on $q_i$ and let $\hat{R}_{n,L}$ and $\hat{R}_{n,U}$ be the corresponding averages of the $d$-th powers. By the triangle inequality for the $\ell_d$ norm,
$$
\hat{R}_{n,U}^{1/d}-\hat{R}_{n,L}^{1/d}
\leq\left\{\frac{1}{N}\sum_{i=1}^N(q_{i,U}-q_{i,L})^d\right\}^{1/d}
\leq\max_i(q_{i,U}-q_{i,L}).
$$
If the gauge intervals have width at most $\delta$, then $q_{i,U}-q_{i,L}\leq\delta$ and
$$
\hat{R}_{n,U}-\hat{R}_{n,L}\leq(\hat{R}_{n,L}^{1/d}+\delta)^d-\hat{R}_{n,L}.
$$
Evaluating the right-hand side at the estimates in Table~\ref{tab:exact} with $\delta=10^{-7}$ gives $7.0\times10^{-9}$ and $7.9\times10^{-9}$ for $n=15$ and $n=16$, respectively. Their sum is about one tenth of the Monte Carlo standard error of the difference. For a confidence bound that also allows for numerical error, we can replace $\hat{R}_n$ by $\hat{R}_{n,L}$ in the last column of Table~\ref{tab:cg}.

\paragraph{Checks on the computations.}
For 34 draws with $n=40$ and 699 draws with $n=16$ or $n=20$ that we solved with both methods, the computed gauges differed by less than $2\times10^{-7}$. For $16{,}000$ draws with $n=44$, $45$, $48$, or $52$, we also determined membership using the exact certificates in Section~S.2 of the Supplement. The two methods agreed for every draw.

A distributional check follows from Proposition~\ref{prop:gauge}(i). Let $U=(1-\lambda_{\min}(C))^d$. Then $U$ is uniform on $(0,1)$ and independent of $q(C)$. Since $s_{\mathcal{K}}(C)^{-d}=U/q(C)^d$, we have, for $t\geq1$,
$$
\Pr(s_{\mathcal{K}}(C)\geq t|\theta)=t^{-d}q(C)^d
\qquad\text{and}\qquad
\Pr(s_{\mathcal{K}}(C)\geq t)=t^{-d}R_n.
$$
Thus, conditional on $C\in\mathcal{K}_n$, the variable $d\log s_{\mathcal{K}}(C)$ has the standard exponential distribution and is independent of the direction of $C-I_n$.

For the $47{,}545$ draws in Table~\ref{tab:cg} that are in $\mathcal{K}_n$, the average of $d\log s_{\mathcal{K}}(C)$ is $0.994$ with standard error $0.005$. The Kolmogorov--Smirnov test of the standard exponential distribution gives a $p$-value of $0.21$. For $-d\log(1-\lambda_{\min}(C))$ and all $230{,}000$ draws the corresponding numbers are $0.997$, $0.002$, and $0.21$. These checks concern the position of the draw along the ray. An error in $q(C)$ that depends only on the direction can go undetected if the same computed gauge is used to determine membership.

The conditional distribution also gives
$$
\Pr\{1\leq s_{\mathcal{K}}(C)<1+\varepsilon\}
=R_n\{1-(1+\varepsilon)^{-d}\}.
$$
For $\varepsilon=10^{-6}$, substituting the estimates in Table~\ref{tab:cg} gives an expected count of $47.4$ draws. We observe 47 such draws and another 54 with $1-10^{-6}<s_{\mathcal{K}}(C)<1$. For draws this close to the boundary, an accurate estimate of the gauge can leave the question of membership unresolved.

% Section 6
\section{The Relaxation for a Gaussian Objective}\label{sec:gaussian}

If nearly all correlation matrices are attainable as Kendall correlation matrices, how much can we gain by maximizing a linear function over $\mathcal{E}_n$ in place of $\mathcal{K}_n$? We consider this question for a Gaussian objective.

For a symmetric matrix $G$ with zero diagonal we have
$$
\max_{x\in\{-1,1\}^n}x^\prime Gx
=\max_{X\in\mathcal{K}_n}\langle G,X\rangle
\leq\max_{X\in\mathcal{E}_n}\langle G,X\rangle=v(G).
$$
Let $X^\ast$ be a solution to the relaxation on the right. For $G\neq0$ we have $v(G)>0$ and $X^\ast$ is on the boundary of $\mathcal{E}_n$, since $I_n$ is an interior point. The ray from $I_n$ through $X^\ast$ leaves the cut polytope at $I_n+q(X^\ast)(X^\ast-I_n)$. At this point the objective is $q(X^\ast)v(G)$, since $\langle G,I_n\rangle=0$. Hence
$$
q(X^\ast)\leq\frac{\max_{x\in\{-1,1\}^n}x^\prime Gx}{v(G)}.
$$

Let $G_n$ be a symmetric $n\times n$ matrix with zero diagonal and independent standard normal elements above the diagonal, and let $X_n^\ast$ be a solution to the relaxation. In the off-diagonal coordinates, $\operatorname{vecl}(G_n)$ is normal to a supporting hyperplane of $\mathcal{E}_n$ at $X_n^\ast$. Its direction is uniform on the unit sphere in $\mathbb{R}^d$. We have
$$
n^{-3/2}v(G_n)\overset{p}{\rightarrow}2
\qquad\text{and}\qquad
n^{-3/2}\max_{x\in\{-1,1\}^n}x^\prime G_nx\overset{p}{\rightarrow}2P_\ast,
$$
where $P_\ast\approx0.763$ is given by the Parisi formula. The first result is due to \citet{MontanariSen:2016}. For the second, see \citet{Talagrand:2006} and \citet{DemboMontanariSen:2017}.

Thus the maximum over the elliptope is asymptotically $1/P_\ast\approx1.31$ times the maximum over the cut polytope, even though $R_n\rightarrow1$. The bound on $q(X^\ast)$ and the results in Theorem~\ref{thm:limit} and Proposition~\ref{prop:gauge}(v) give, respectively,
$$
q(X_n^\ast)\leq P_\ast+o_p(1)
\qquad\text{and}\qquad
d(1-q(C))\overset{p}{\rightarrow}0,
$$
where $C$ is uniformly distributed on $\mathcal{E}_n$. For example, consider the two boundary points $C^\partial$ and $X_n^\ast$ and multiply their off-diagonal elements by $0.8$. With probability tending to one,
$$
I_n+0.8(C^\partial-I_n)\in\mathcal{K}_n
\qquad\text{and}\qquad
I_n+0.8(X_n^\ast-I_n)\notin\mathcal{K}_n.
$$

\begin{remark}\label{rem:objective}
For the Max-Cut problem with nonnegative weights $w_{ij}$, \citet{GoemansWilliamson:1995} show that the expected weight of the cut obtained by hyperplane rounding is at least $0.87856$ times the maximum cut weight. The additive constant in $\tfrac{1}{2}\sum_{i<j}w_{ij}(1-x_ix_j)$ enters both quantities. The ratio that converges to $P_\ast$ compares two maxima for an objective with coefficients of both signs and involves no rounding.

The minimum of $2\arccos r/\{\pi(1-r)\}$ in the rounding argument occurs at $r\approx-0.689$. By Lemma~\ref{lem:uniform}(c), the expected number of pairs with $C_{ij}<-0.689$ in a uniform draw is $0.037$ for $n=20$ and $3.0\times10^{-12}$ for $n=100$. These frequencies place no restriction on the correlations at the solution to the relaxation. The examples of \citet{FeigeSchechtman:2002} and the optimality result of \citet{KhotKindlerMosselODonnell:2007} under the Unique Games Conjecture concern the worst case.
\end{remark}

\paragraph{The distance from the identity matrix.}
We next compare the Frobenius distances of $X_n^\ast$ and $C$ from $I_n$. We begin with the two extreme distances.

\begin{lemma}\label{lem:scales}
(i) If $X$ is symmetric with unit diagonal and $\|X-I_n\|_F<\sqrt{n/(n-1)}$, then $X$ is positive definite. The boundary points of $\mathcal{E}_n$ at distance $\sqrt{n/(n-1)}$ from $I_n$ are precisely the matrices $\tfrac{n}{n-1}(I_n-\tfrac{1}{n}xx^\prime)$, $x\in\{-1,1\}^n$.\\
(ii) For $X\in\mathcal{E}_n$ we have $\|X-I_n\|_F\leq\sqrt{n(n-1)}$, with equality if and only if $X=xx^\prime$ for some $x\in\{-1,1\}^n$.
\end{lemma}

The nearest boundary points are therefore at a distance of about one from $I_n$, and the cut matrices are at a distance of about $n$. For a uniform draw, $\|C-I_n\|_F=\sqrt{n}(1+o_p(1))$ by Proposition~3 in \citet{Hansen:CorrelationMatrix}. The solution to the relaxation is farther from $I_n$ than a uniform draw by at least a factor of order $n^{1/4}$.

\begin{theorem}\label{thm:gaussian}
For the Gaussian objective $G_n$ the solution $X_n^\ast$ to the relaxation is unique with probability one and satisfies
$$
\|X_n^\ast-I_n\|_F^2\geq\frac{n^{3/2}}{\sqrt{2}}-n.
$$
As $n\rightarrow\infty$,
$$
\frac{\lambda_{\max}(X_n^\ast)}{n}\overset{p}{\rightarrow}0
\qquad\text{and}\qquad
\frac{\|X_n^\ast-I_n\|_F}{n}\overset{p}{\rightarrow}0.
$$
Consequently, $\|X_n^\ast-xx^\prime\|_F/n\overset{p}{\rightarrow}1$ uniformly in $x\in\{-1,1\}^n$.
\end{theorem}

The lower bound follows from the rank inequality of \citet{GronePierceWatkins:1990}. A unique solution is an extreme point of $\mathcal{E}_n$, so its rank $r$ satisfies $r(r+1)/2\leq n$. Since the $r$ positive eigenvalues sum to $n$, the sum of their squares is at least $n^2/r$. Subtracting $n$ gives the bound on the squared distance.

To see the argument for the upper bound, write $n^{-3/2}v(G_n)$ as a weighted average of $u^\prime G_nu/\sqrt{n}$ over the unit eigenvectors of $X_n^\ast$, with weights given by the eigenvalues divided by $n$. Both the average and its upper bound, $\lambda_{\max}(G_n)/\sqrt{n}$, converge in probability to $2$. If an eigenvalue $\lambda$ exceeds $\varepsilon n$ for some fixed $\varepsilon>0$, then $\lambda u_i^2\leq1$ implies $\max_i|u_i|\leq1/\sqrt{\varepsilon n}$. A Gaussian comparison, given in the Appendix, shows that, with probability tending to one, $u^\prime Wu\leq2-c_\varepsilon$ for all such unit vectors, where $c_\varepsilon>0$ and $W$ is the matrix $G_n/\sqrt{n}$ with an independent Gaussian diagonal, which does not change the solution. Giving this term a weight of at least $\varepsilon$ would keep the average bounded away from $2$.

The root mean square of the off-diagonal elements of $X$ is $\|X-I_n\|_F/\sqrt{n(n-1)}$. For a uniform draw it is $n^{-1/2}(1+o_p(1))$. At the solution to the relaxation it also tends to zero in probability, but is at least $(2^{-1/4}+o(1))n^{-1/4}$.

\begin{remark}\label{rem:gaugesolution}
Theorem~\ref{thm:gaussian} gives the distance to the nearest cut matrix. How far is $X_n^\ast$ from the cut polytope itself? By the Cauchy--Schwarz inequality,
$$
\min_{Y\in\mathcal{K}_n}\|X_n^\ast-Y\|_F
\geq\frac{v(G_n)-\max_{x\in\{-1,1\}^n}x^\prime G_nx}{\|G_n\|_F}
=\{2(1-P_\ast)+o_p(1)\}\sqrt{n},
$$
where we have used $\|G_n\|_F/n\overset{p}{\rightarrow}1$. Since $I_n\in\mathcal{K}_n$, the distance is at most $\|X_n^\ast-I_n\|_F=o_p(n)$.
\end{remark}

\paragraph{Numerical results.}
The relaxation for a Gaussian objective is also the ground state problem for the infinite-range vector spin glass with an unlimited number of spin components. In this formulation $X_{ij}$ is the inner product of spins $i$ and $j$. For this model \citet{Hastings:2000} finds that the rank of the solution is of order $n^{2/5}$ and that the mean square of the off-diagonal elements is of order $n^{-2/5}$. Since
$$
\|X-I_n\|_F^2=\sum_{i\neq j}X_{ij}^2,
$$
the latter rate corresponds to a distance of order $n^{4/5}$ from $I_n$. Theorem~\ref{thm:gaussian} leaves the exact rate open.

We computed the solutions in Table~\ref{tab:sdp} by coordinate ascent using the factorization $X=V^\prime V$, where $V$ has $\lceil\sqrt{2n}\rceil+3$ rows and each column has unit length. For a feasible $X$ let $\delta_i=\sum_jG_{ij}X_{ij}$. We use the bounds
$$
\langle G,X\rangle=\sum_i\delta_i\leq v(G)
\leq\sum_i\delta_i+n\max\{0,\lambda_{\max}(G-\operatorname{diag}(\delta))\}.
$$
The relative gaps are below $10^{-7}$. This bounds the relative error in the objective value and gives no corresponding bound on the error in the elements of the computed matrix.

\begin{table}[htb]
\centering
\begin{tabular*}{\textwidth}{@{\extracolsep{\fill}}rcccccc@{}}
\toprule
$n$ & Instances & $\|X^\ast-I_n\|_F/n$ & $\|X^\ast-I_n\|_F/n^{3/4}$ & $\lambda_{\max}(X^\ast)/n$ & $\operatorname{rank}(X^\ast)$ & Gap\\
\midrule
100 & 5 & 0.492 & 1.56 & 0.359 & 4--7 & $4.1\times10^{-8}$\\
200 & 5 & 0.442 & 1.66 & 0.306 & 7--8 & $1.3\times10^{-8}$\\
400 & 5 & 0.375 & 1.68 & 0.217 & 10--11 & $6.7\times10^{-8}$\\
800 & 2 & 0.324 & 1.73 & 0.169 & 13 & $1.5\times10^{-11}$\\
\bottomrule
\end{tabular*}
\caption{Computed solutions to the relaxation for a Gaussian objective. The two scaled distances and the scaled largest eigenvalue are averages over the instances. The rank column gives the range of the number of eigenvalues larger than $10^{-6}n$. The last column gives the largest relative gap between the upper bound and the attained objective value.}\label{tab:sdp}
\end{table}

As $n$ increases from $100$ to $800$, the average distance divided by $n$ decreases from $0.492$ to $0.324$, whereas the average distance divided by $n^{3/4}$ increases from $1.56$ to $1.73$. Dividing by $n^{4/5}$ gives about $1.25$ in all four dimensions. The upper bounds on the rank are $13$, $19$, $27$, and $39$, whereas $n^{2/5}$ is $6.3$, $8.3$, $11.0$, and $14.5$, respectively. The results are consistent with the predictions of \citet{Hastings:2000}, although 17 instances in four dimensions give little basis for distinguishing between nearby exponents.

% Section 7
\section{A Ray in GFT Coordinates Solves the Relaxation}\label{sec:gft}

In Section~\ref{sec:gaussian} we considered the ray from $I_n$ through a solution $X^\ast$ to the relaxation. In the coordinates of the generalized Fisher transformation (GFT) of \citet{ArchakovHansen:Correlation}, we can specify a ray that leads to a solution using only the coefficients of the objective.

For a positive definite correlation matrix $C$ the GFT is given by
$$
\gamma(C)=\operatorname{vecl}(\log C),
$$
where $\log C$ is the matrix logarithm. For $n=2$ we have $\gamma(C)=\tfrac{1}{2}\log\{(1+C_{12})/(1-C_{12})\}$, which is the usual Fisher transformation. For every $\gamma\in\mathbb{R}^d$ there is a unique positive definite correlation matrix $C(\gamma)$ with this transformation.

The origin corresponds to $I_n$. We consider the ray from the origin in the direction given by the objective. Let $S(X)=-\operatorname{tr}(X\log X)$ denote the von Neumann entropy, with the convention $0\log0=0$.

\begin{proposition}\label{prop:gft}
Let $G$ be a symmetric matrix with zero diagonal, $g=\operatorname{vecl}(G)$, and $X_t=C(tg)$ for $t>0$.\\
(i) $X_t$ is the unique maximizer of $\langle G,X\rangle+t^{-1}S(X)$ over $X\in\mathcal{E}_n$.\\
(ii) $\langle G,X_t\rangle$ is nondecreasing in $t$, and
$$
0\leq v(G)-\langle G,X_t\rangle\leq\frac{n\log n}{t}.
$$
(iii) As $t\rightarrow\infty$, $X_t$ converges to the matrix with the largest entropy among the solutions to $\max_{X\in\mathcal{E}_n}\langle G,X\rangle$.
\end{proposition}

The first-order conditions for the $d$ distinct off-diagonal elements of $X$ in part (i) are
$$
(\log X)_{ij}=tG_{ij},\qquad i<j,
$$
which are precisely the equations that define $C(tg)$. Thus we obtain the entire regularization path by inverting the GFT along a ray. For $G\neq0$ the path starts at $I_n$, is in the interior of $\mathcal{E}_n$ for every finite $t$, and converges to a point on the boundary as $t\rightarrow\infty$.

The entropy characterization of $C(\gamma)$ is given in \citet{Zwiernik:2025} and \citet{ArchakovHansen:Legendre}. The entropy-regularized problem with a diagonal constraint is studied by \citet{Lindsey:2026} and \citet{CaiLindsey:2025}, who consider the Max-Cut relaxation explicitly. The fixed-point update of the dual variable in \citet{Lindsey:2026} is the iteration of \citet{ArchakovHansen:Correlation} for the diagonal of $\log C$.

\paragraph{The five-variable example.}
Consider again the example in Section~\ref{sec:prelim} and let $G=I_5-\iota\iota^\prime$. By symmetry $X_t$ has a common correlation, $\rho_t$. Its eigenvalues are $1+4\rho_t$ and $1-\rho_t$, the latter with multiplicity four. Thus the off-diagonal elements of $\log X_t$ satisfy
$$
\frac{1}{5}\log\left(\frac{1+4\rho_t}{1-\rho_t}\right)=-t,
\qquad\text{so that}\qquad
\rho_t=\frac{e^{-5t}-1}{4+e^{-5t}}.
$$
The path reaches the boundary of $\mathcal{K}_5$ at $t=(\log 6)/5$, where $\rho_t=-1/5$ and $\langle G,X_t\rangle=-20\rho_t=4$, the maximum over $\mathcal{K}_5$. As $t\rightarrow\infty$, $\rho_t\rightarrow-1/4$ and the objective tends to $5$, the maximum over $\mathcal{E}_5$. Since $\langle G,X\rangle=5-\iota^\prime X\iota$, every $X\in\mathcal{E}_5$ with $X\iota=0$ solves the relaxation. Of these matrices the GFT ray selects the one with a common correlation.

\paragraph{Gaussian GFT coordinates.}
Theorem~\ref{thm:limit} concerns a uniform draw from $\mathcal{E}_n$. What happens if we generate a correlation matrix by drawing its GFT coordinates independently from a normal distribution?

\begin{corollary}\label{cor:gaussiangft}
Let $\gamma\sim N(0,\sigma^2 I_d)$, where $\sigma>0$ is fixed. There is a constant $c>0$ such that, for all sufficiently large $n$,
$$
\Pr(C(\gamma)\in\mathcal{K}_n)\leq e^{-cn}.
$$
\end{corollary}

The corollary follows from Proposition~\ref{prop:gft}(ii) and the results in Section~\ref{sec:gaussian}. With $g_n=\operatorname{vecl}(G_n)$ for the Gaussian objective, $C(\gamma)$ has the same distribution as $C(\sigma g_n)$, which is a point on the ray. At this point the objective is within $\sigma^{-1}n\log n$ of $v(G_n)$, whereas the maximum over $\mathcal{K}_n$ is below $v(G_n)$ by a term of order $n^{3/2}$. In fact, for any $a>1/\{2(1-P_\ast)\}$, the probability that $C(tg_n)$ belongs to $\mathcal{K}_n$ for some $t\geq a(\log n)/\sqrt{n}$ is exponentially small.

\paragraph{A numerical illustration.}
We computed the path for 12 Gaussian matrices $G$ with $n=20$. For a given $X\in\mathcal{E}_n$, let $Y\sim N(0,X)$ and $x=\operatorname{sign}(Y)$. By Section~\ref{sec:arcsine},
$$
\mathbb{E}[x^\prime Gx]=\langle G,\Phi(X)\rangle,
$$
so we can compute the expected objective after hyperplane rounding without simulation.

\begin{table}[htb]
\centering
\begin{tabular*}{\textwidth}{@{\extracolsep{\fill}}lcccc@{}}
\toprule
 & $X_1$ & $X_8$ & $X_{32}$ & $X^\ast$\\
\midrule
$\langle G,X\rangle/v(G)$ & 0.949 & 0.999 & 0.9999 & 1\\
$\langle G,\Phi(X)\rangle/\max_{x\in\{-1,1\}^n}x^\prime Gx$ & 0.730 & 0.830 & 0.840 & 0.844\\
\bottomrule
\end{tabular*}
\caption{Average objective values relative to the respective maxima for 12 Gaussian objectives with $n=20$. The first row gives the value relative to the maximum over $\mathcal{E}_n$. The second row gives the expected value after hyperplane rounding relative to the maximum over $\mathcal{K}_n$.}\label{tab:gft}
\end{table}

At $t=8$ the average of the first ratio in Table~\ref{tab:gft} is already $0.999$. The average after rounding is $0.830$, compared with $0.844$ at the solution to the relaxation. Remark~\ref{rem:objective} explains why the classical Max-Cut guarantee does not apply to these ratios. The number of fixed-point iterations increased approximately linearly in $t$, from about $100$ for $t=1$ to about $4{,}000$ for $t=32$, so the faster inversion methods in \citet{ArchakovHansen:Variational} are particularly relevant for large $t$.

% Conclusion
\section{Concluding Remarks}\label{sec:conclusion}

In the five-variable example in Section~\ref{sec:prelim}, the ten correlations in $C(-0.18)$ are jointly attainable as Kendall correlations, but no Gaussian copula can generate them. We have shown that, in high dimensions, this is the case for nearly all correlation matrices, as measured by volume.

A matrix that is attainable with a Gaussian copula is in fact much rarer than one that cannot be attained with any copula. More precisely, for $C$ uniformly distributed on $\mathcal{E}_n$, we have
$$
\Pr(C\in\Phi(\mathcal{E}_n))=o(1-R_n).
$$
This follows from Theorems~\ref{thm:arcsine} and~\ref{thm:metric}. The probability on the left decreases exponentially in $n^2$, whereas $1-R_n$ is bounded below by the probability of violating a triangle inequality, which decreases exponentially in $n$.

The qualification ``as measured by volume'' is important. Consider two ways of generating a random correlation matrix. If we compute the usual sample Pearson correlation matrix from $n+2$ independent observations on $n$ independent standard normal variables, we obtain a uniform draw from $\mathcal{E}_n$. With probability tending to one, the sample correlations are the population Kendall correlations of some distribution with continuous margins. If we draw the $d$ GFT coordinates independently from a normal distribution with mean zero and a fixed positive variance, the probability of joint attainability tends to zero at least exponentially fast, by Corollary~\ref{cor:gaussiangft}.

Two questions about $R_n$ remain. The first concerns the location of the minimum. We have established that $R_n$ is nonmonotone, and our computations give strong evidence that $R_{15}<R_{16}$. Our smallest estimate is $0.0006172$ for $n=15$, compared with $0.633$ for $n=40$ and $0.962$ for $n=52$. Why does the minimum appear to occur at $n=15$, and why is the subsequent increase so rapid?

The second question concerns the rate at which $1-R_n$ tends to zero. By Theorem~\ref{thm:limit} it decreases faster than any inverse power of $n$. Theorems~\ref{thm:metric} and~\ref{thm:hyper} show that, among the matrices that violate a hypermetric inequality, the fraction that violate a triangle inequality tends to one. Does the same hold among all correlation matrices outside $\mathcal{K}_n$, so that
$$
1-R_n\sim\frac{n^{5/2}}{\sqrt{2\pi}}\Bigl(\frac{16}{27}\Bigr)^{n/2}?
$$

The other matrix in our example, $C(-0.21)$, is unattainable as a Kendall correlation matrix, although every $4\times4$ principal submatrix is attainable. In our computations for $n=52$, $293$ of the $379$ draws outside the cut polytope satisfied all the triangle inequalities (Table~S.3 of the Supplement). Since $\mathcal{K}_3=\mathcal{M}_3$, the question about the rate has a simple statistical interpretation. Suppose we draw $C$ uniformly from $\mathcal{E}_n\setminus\mathcal{K}_n$. Can we then, with probability tending to one, find three variables whose correlations are jointly unattainable as Kendall correlations?

% Appendix
\appendix
\section{Appendix of Proofs}

We use the following inequality of \citet{Wendel:1948} for the Gamma function, $x(x+\tfrac{1}{2})^{-1/2}\leq\Gamma(x+\tfrac{1}{2})/\Gamma(x)\leq x^{1/2}$ for $x>0$. Since $B(\tfrac12,x)=\sqrt{\pi}\Gamma(x)/\Gamma(x+\tfrac12)$, it implies that
\begin{equation}
\sqrt{\pi/x}\leq B(\tfrac{1}{2},x)\leq\sqrt{\pi(x+\tfrac{1}{2})}/x,\label{eq:wendel}
\end{equation}
and, in particular, that $a_n=1/B(\tfrac12,\tfrac n2)\leq\sqrt{n/(2\pi)}$ and $a_n^2/n\rightarrow1/(2\pi)$.

\medskip
\noindent{}{\bf Proof of Lemma \ref{lem:uniform}.} The representation and parts (a), (c), (d), and (f) are in \citet{Hansen:CorrelationMatrix}; the density in part (b) is the density of the Gram matrix of $k$ independent uniform vectors on the unit sphere in $\mathbb{R}^{n+1}$. Independence along a forest also has a direct proof. Condition on all vectors except one that corresponds to a leaf of the forest. The inner product of the leaf vector with its parent has a conditional distribution that does not depend on the exposed vectors, by rotational invariance. Delete the leaf and repeat. For the bound in (b), consider the set of $H\in\mathcal{E}_k$ with $\max_{i<j}|H_{ij}|\leq1/(kn)$, which has volume $(2/(kn))^{k(k-1)/2}$. By Gershgorin's theorem the eigenvalues of such $H$ are at least $1-1/n$, so that $\det(H)^{(n-k)/2}\geq(1-1/n)^{kn/2}\geq2^{-k}$, and $Z_{k,n}\geq2^{-k}(2/(kn))^{k(k-1)/2}$. For (e), $\Pr(|C_{12}|>r)=2a_n\int_r^1(1-x^2)^{n/2-1}dx\leq2a_n(1-r^2)^{n/2-1}$, and the union bound over $d$ pairs with $2da_n\leq n^{5/2}$ gives the inequality. The second statement in (e) follows with $r^2=6\log n/n$.\hfill$\square$

\subsection{Proofs of the Results in Section \ref{sec:arcsine}}

\noindent{}{\bf Proof of Proposition \ref{prop:arcsinebounds}.} For the lower bound we use Jensen's inequality and $-\log(1-y)\geq y$, so that $\mathbb{E}[e^{J_n}]\geq\exp\{\tfrac{1}{2}\sum_{i<j}\mathbb{E}C_{ij}^2\}=\exp\{\tfrac{d}{2(n+1)}\}$. For the upper bound, let $k=\lceil n/2\rceil$. The edges of the complete graph on $n$ vertices can be partitioned into $k$ forests, $F_1,\ldots,F_k$. For even $n$ this is the classical decomposition into $n/2$ Hamiltonian paths, and for odd $n$ we delete one vertex from the decomposition for $n+1$. With $g_l=\prod_{\{i,j\}\in F_l}(1-C_{ij}^2)^{-1/2}$, the generalized H\"older inequality gives $\mathbb{E}[\prod_{l}g_l]\leq\prod_{l}(\mathbb{E}g_l^k)^{1/k}$. By Lemma~\ref{lem:uniform}(d), $\mathbb{E}g_l^k=\nu_n^{|F_l|}$, where
$$
\nu_n=\mathbb{E}(1-C_{12}^2)^{-k/2}=\frac{B(\tfrac{1}{2},\tfrac{n-k}{2})}{B(\tfrac{1}{2},\tfrac{n}{2})},
$$
because $C_{12}$ has density $a_n(1-x^2)^{n/2-1}$ and $n-k\geq1$. Hence $\mathbb{E}[e^{J_n}]\leq \nu_n^{d/k}$. We have $d/k\leq n-1$, and (\ref{eq:wendel}) gives $\nu_n\leq\sqrt{(n-k+1)n}/(n-k)$, which is at most two for even $n\geq2$ and odd $n\geq5$, while $\nu_3=2$.\hfill$\square$

\medskip
\noindent{}{\bf Proof of Theorem \ref{thm:arcsine}.} Let $h(x)=-\tfrac12\log(1-x^2)$, so that $J_n=\sum_{i<j}h(C_{ij})$.

\emph{Step 1: The limit distribution.} For $|x|\leq\tfrac12$ we have $h(x)=\tfrac12x^2+\tfrac14x^4+\rho(x)$ with $|\rho(x)|\leq x^6$. By Lemma~\ref{lem:uniform}, $\max_{i<j}|C_{ij}|\leq\tfrac12$ with probability tending to one, $\mathbb{E}\sum_{i<j}C_{ij}^6=O(n^{-1})$, and $\sum_{i<j}C_{ij}^4$ has mean $3d/((n+1)(n+3))\rightarrow\tfrac32$ and, by pairwise independence, a variance that is bounded by $d\mathbb{E}C_{12}^8=O(n^{-2})$. Hence
$$
J_n=\tfrac{1}{2}\sum_{i<j}C_{ij}^2+\tfrac{3}{8}+o_p(1).
$$
The matrix $C$ is distributed as the sample correlation matrix of $n$ independent Gaussian variables with $n+2$ observations, and the theorem of \citet{Schott:2005} gives $\sum_{i<j}C_{ij}^2-d/(n+1)\overset{d}{\rightarrow}N(0,1)$. The centering and the limit variance agree with the exact mean and variance, which are $d/(n+1)$ and $2nd/((n+1)^2(n+3))$ by Lemma~\ref{lem:uniform}(c) and (d). Since $d/(2(n+1))=n/4-\tfrac12+o(1)$, we obtain $J_n-n/4\overset{d}{\rightarrow}-\tfrac12+\tfrac38+\tfrac12Z$ with $Z\sim N(0,1)$, which is the first statement.

\emph{Step 2: An exponential moment.} Fix $t\in(1,2)$ and let $k$ and $F_1,\ldots,F_k$ be as in the proof of Proposition~\ref{prop:arcsinebounds}. For $n$ large we have $tk<n$, and the same argument gives
$$
\mathbb{E}[e^{tJ_n}]\leq\Bigl(\frac{B(\tfrac{1}{2},\tfrac{n-tk}{2})}{B(\tfrac{1}{2},\tfrac{n}{2})}\Bigr)^{d/k}\leq e^{A_tn},
$$
for a constant $A_t$, because the ratio of Beta functions converges to $(1-t/2)^{-1/2}$ by (\ref{eq:wendel}) and $d/k\leq n-1$.

\emph{Step 3: Concentration on a good set.} Let $\Gamma$ be an $(n+1)\times n$ matrix of independent standard normal variables with columns $\gamma_i$, and let $u_i=\gamma_i/\|\gamma_i\|$, so that $C=U^\prime U$ with $U=(u_1,\ldots,u_n)$. For constants $a>0$, $M<\infty$, and $r<1$ define the event
$$
\mathcal{G}=\{\min_i\|\gamma_i\|\geq a\sqrt{n},\ \|\Gamma\|\leq M\sqrt{n},\ \max_{i<j}|C_{ij}|\leq r\}.
$$
For any $b>0$ the constants can be chosen so that $\Pr(\mathcal{G}^c)\leq e^{-bn}$ for large $n$. This follows from the lower tail of the chi-squared distribution, $\Pr(\chi^2_{m}\leq xm)\leq(xe^{1-x})^{m/2}$ for $x<1$, from the bound $\Pr(\|\Gamma\|\geq\sqrt{n}+\sqrt{n+1}+x)\leq e^{-x^2/2}$, see \citet{DavidsonSzarek:2001}, and from Lemma~\ref{lem:uniform}(e). Consider two matrices $\Gamma$ and $\tilde{\Gamma}$ in $\mathcal{G}$, with corresponding $U,\tilde U$, $C,\tilde C$, and $J,\tilde J$. For $|x|,|y|\leq r$ we have $|h(x)-h(y)|\leq(1-r^2)^{-1}(|x|+|y|)|x-y|$, so that, by the Cauchy--Schwarz inequality,
$$
|J-\tilde J|\leq(1-r^2)^{-1}(\|C\|_F+\|\tilde C\|_F)\|C-\tilde C\|_F.
$$
On $\mathcal{G}$ we have $\|U\|\leq M/a$, hence $\|C\|_F^2\leq\|C\|\operatorname{tr}(C)\leq(M/a)^2n$, and $\|C-\tilde C\|_F\leq(\|U\|+\|\tilde U\|)\|U-\tilde U\|_F\leq(2M/a)\|U-\tilde U\|_F$. The normalization of a column satisfies $\|u_i-\tilde u_i\|\leq2\|\gamma_i-\tilde\gamma_i\|/(a\sqrt{n})$. Combining the bounds gives $|J-\tilde J|\leq L\|\Gamma-\tilde\Gamma\|_F$ with $L=8M^2a^{-3}(1-r^2)^{-1}$, which does not depend on $n$. Let $\bar J(\Gamma)=\inf_{\tilde\Gamma\in\mathcal{G}}\{J(\tilde\Gamma)+L\|\Gamma-\tilde\Gamma\|_F\}$, which is $L$-Lipschitz on $\mathbb{R}^{(n+1)\times n}$ and equals $J_n$ on $\mathcal{G}$. Gaussian concentration, see, e.g., \citet{Vershynin:2018}, gives $\Pr(|\bar J-\operatorname{med}(\bar J)|>x)\leq2e^{-x^2/(2L^2)}$. Since $\bar J=J_n$ on $\mathcal{G}$, $\Pr(\mathcal{G})\rightarrow1$, and $J_n-n/4$ is tight by Step~1, the sequence $\operatorname{med}(\bar J)-n/4$ is bounded. Hence $\sup_n\mathbb{E}[e^{s(\bar J-n/4)}]<\infty$ for every $s>0$.

\emph{Step 4: Uniform integrability.} Fix $1<s<t<2$. By Step~3, $\mathbb{E}[e^{s(J_n-n/4)}\mathbf{1}_{\mathcal{G}}]$ is bounded. By H\"older's inequality and Step~2,
$$
\mathbb{E}[e^{s(J_n-n/4)}\mathbf{1}_{\mathcal{G}^c}]\leq e^{-sn/4}(\mathbb{E}e^{tJ_n})^{s/t}\Pr(\mathcal{G}^c)^{1-s/t}\leq\exp\{n[-\tfrac{s}{4}+\tfrac{s}{t}A_t-(1-\tfrac{s}{t})b]\},
$$
which tends to zero when $b$ is chosen sufficiently large. Thus $e^{J_n-n/4}$ is bounded in $L^s$ for some $s>1$ and is uniformly integrable, so that $\mathbb{E}[e^{J_n-n/4}]\rightarrow\mathbb{E}[e^{-1/8+Z/2}]=1$.\hfill$\square$

\medskip
\noindent{}{\bf Proof of Proposition \ref{prop:ray}.} We have $I_n+s(C^\partial-I_n)\in\Phi(\mathcal{E}_n)$ if and only if the matrix $Z_s$ with unit diagonal and off-diagonal elements $\sin(\tfrac{\pi}{2}sC_{ij}^\partial)$ is positive semidefinite. Since $|\sin x-x|\leq|x|^3/6$ and $s\leq1$, the elements of $Z_s-I_n-\tfrac{\pi}{2}s(C^\partial-I_n)$ are bounded by $\tfrac{\pi^3}{48}|C_{ij}^\partial|^3$ in absolute value, so that
$$
\sup_{0\leq s\leq1}\|Z_s-I_n-\tfrac{\pi}{2}s(C^\partial-I_n)\|\leq\frac{\pi^3}{48}\Bigl(\sum_{i\neq j}(C_{ij}^\partial)^6\Bigr)^{1/2}=\frac{\pi^3}{48}(1-\lambda_{\min}(C))^{-3}\Bigl(\sum_{i\neq j}C_{ij}^6\Bigr)^{1/2}.
$$
Denote the right-hand side by $\varepsilon_n$. By Lemma~\ref{lem:uniform}(c) and (f), $\mathbb{E}\sum_{i\neq j}C_{ij}^6\leq15/n$ and $\lambda_{\min}(C)\overset{p}{\rightarrow}0$, so that $\varepsilon_n=O_p(n^{-1/2})$. The matrix $C^\partial-I_n$ has zero diagonal and smallest eigenvalue $-1$, so that $\lambda_{\min}(I_n+\tfrac{\pi}{2}s(C^\partial-I_n))=1-\tfrac{\pi}{2}s$, and Weyl's inequality gives $|\lambda_{\min}(Z_s)-(1-\tfrac{\pi}{2}s)|\leq\varepsilon_n$ for all $s\in[0,1]$. The two statements follow.\hfill$\square$

\medskip
\noindent{}{\bf Proof of Proposition \ref{prop:star}.} (i) For $t\in[0,1]$ let $f_t(x)=\sin(t\arcsin x)$, which solves $(1-x^2)f^{\prime\prime}-xf^\prime+t^2f=0$ with $f(0)=0$ and $f^\prime(0)=t$. It follows that $f_t(x)=\sum_{k\geq0}c_kx^{2k+1}$ for $|x|\leq1$, where $c_0=t$ and
$$
c_{k+1}=c_k\frac{(2k+1)^2-t^2}{(2k+2)(2k+3)}\geq0,
$$
and $\sum_{k\geq0}c_k=f_t(1)=\sin(\pi t/2)$ by monotone convergence. Let $f_t[X]$ denote the matrix with elements $f_t(X_{ij})$. If $X\in\mathcal{E}_n$, then the elementwise powers of $X$ are positive semidefinite by the Schur product theorem, see, e.g., \citet{HornJohnson:2013}, and so is $f_t[X]$, whose diagonal elements are $\sin(\pi t/2)$. Thus $Y=f_t[X]+\{1-\sin(\pi t/2)\}I_n\in\mathcal{E}_n$. The off-diagonal elements of $\Phi(Y)$ are $\tfrac{2}{\pi}\arcsin\{\sin(t\arcsin X_{ij})\}=t\Phi(X)_{ij}$, because $|t\arcsin X_{ij}|\leq\pi/2$, so that $\Phi(Y)=I_n+t(\Phi(X)-I_n)$. The set $\Phi(\mathcal{E}_n)$ is compact, and its intersection with a ray from $I_n$ is therefore a closed interval.

(ii) By part (i), $C\in\Phi(\mathcal{E}_n)$ if and only if $1-\lambda_{\min}(C)\leq q_\Phi(C)$, and $q_\Phi(C)$ depends on $C$ only through the direction of $C-I_n$. The argument in the proof of Proposition~\ref{prop:gauge} gives $\mathbb{E}[q_\Phi(C)^d]=\Pr(C\in\Phi(\mathcal{E}_n))$. Let $a=2/\pi$. Markov's inequality and Theorem~\ref{thm:arcsine} give
$$
\Pr\bigl\{q_\Phi(C)\geq a+\tfrac{c}{n}\bigr\}\leq\frac{\mathbb{E}[q_\Phi(C)^d]}{(a+c/n)^d}=\frac{e^{n/4}(1+o(1))}{(1+\tfrac{\pi c}{2n})^d},
$$
and $d\log(1+\tfrac{\pi c}{2n})=\pi cn/4+O(1)$. Finally, $\mathbb{E}[q_\Phi(C)]\leq(\mathbb{E}[q_\Phi(C)^d])^{1/d}=a\exp\{\tfrac{1}{2(n-1)}\}(1+o(n^{-2}))$, such that $n(\mathbb{E}[q_\Phi(C)]-a)\leq a/2+o(1)$.\hfill$\square$

\subsection{Proofs of the Results in Section \ref{sec:metric}}

The proofs use the following determinant bound.

\begin{lemma}\label{lem:det}
Let $H$ be a $k\times k$ positive semidefinite matrix, $k\geq2$, with $\operatorname{tr}(H)\leq k$ and $\iota^\prime H\iota\leq1$. Then $\det(H)\leq D_k$, where $D_k=k^{-1}(1+k^{-1})^{k-1}$. We have $D_2=3/4$, $D_3=16/27$, $D_4=125/256$, $D_k\leq D_5=1296/3125$ for all $k\geq5$, and $D_k<e/k$. More generally, if $\operatorname{tr}(H)\leq k$ and $v^\prime Hv\leq\tau$ for a unit vector $v$ and some $\tau\in[0,1]$, then $\det(H)\leq\tau\{(k-\tau)/(k-1)\}^{k-1}$.
\end{lemma}

\noindent{}{\bf Proof.} We prove the general statement, and the first statement is the case $v=\iota/\sqrt{k}$ and $\tau=1/k$. Express $H$ in an orthonormal basis whose first vector is $v$, and let $\tau_0=v^\prime Hv\leq\tau$ be the first diagonal element. Fischer's inequality, see, e.g., \citet{HornJohnson:2013}, and the inequality of arithmetic and geometric means applied to the eigenvalues of the remaining diagonal block give
$$
\det(H)\leq \tau_0\Bigl(\frac{\operatorname{tr}(H)-\tau_0}{k-1}\Bigr)^{k-1}\leq \tau_0\Bigl(\frac{k-\tau_0}{k-1}\Bigr)^{k-1}\leq\tau\Bigl(\frac{k-\tau}{k-1}\Bigr)^{k-1},
$$
where the last inequality holds because the function $x\mapsto x\{(k-x)/(k-1)\}^{k-1}$ is increasing on $[0,1]$. Its value at $x=1/k$ is $D_k$. The remaining statements follow from $(1+k^{-1})^{k-1}<e$ and direct evaluation of $D_k$ for $k\leq6$.\hfill$\square$

\medskip
\noindent{}{\bf Proof of Theorem \ref{thm:metric}.} (i) Let $\rho=u_1^\prime u_2$ and $h(\rho)=\sqrt{(1+\rho)/2}$, so that $\|u_1+u_2\|=2h(\rho)$. Conditional on $(u_1,u_2)$, the projection $z$ of $u_3$ on the direction of $u_1+u_2$ has density $f_n$, and $\|u_1+u_2+u_3\|^2=4h(\rho)^2+4h(\rho)z+1$. The event $\|u_1+u_2+u_3\|<1$ is therefore $z<-h(\rho)$, and by symmetry
$$
p_n=\int_{-1}^{1}f_n(\rho)T_n(h(\rho))d\rho,\qquad T_n(x)=\int_x^1f_n(z)dz.
$$
With $U=h(\rho)^2\sim\operatorname{Beta}(\tfrac n2,\tfrac n2)$ and $V=z^2\sim\operatorname{Beta}(\tfrac12,\tfrac n2)$ this is $p_n=\tfrac12\Pr(V>U)$. For the asymptotic equivalent, integration by parts gives
$$
\int_x^1(1-z^2)^{n/2-1}dz=\frac{(1-x^2)^{n/2}}{nx}-\frac{1}{n}\int_x^1\frac{(1-z^2)^{n/2}}{z^2}dz,
$$
and the last integral is at most $x^{-2}(1-x^2)\int_x^1(1-z^2)^{n/2-1}dz$. Hence
$$
T_n(x)=\frac{a_n(1-x^2)^{n/2}}{nx}(1+O(n^{-1})),
$$
uniformly in $x\geq\tfrac13$. The part of the integral with $h(\rho)<\tfrac13$ has $1-\rho^2\leq\tfrac49$ and is bounded by $2a_n(\tfrac49)^{n/2-1}$, which is negligible because $\tfrac49<\tfrac{16}{27}$. On the remaining interval, $\rho\in[-\tfrac79,1]$, we obtain
$$
p_n=\frac{a_n^2}{n}\int_{-7/9}^{1}F(\rho)^{n/2}\frac{1+O(n^{-1})}{h(\rho)(1-\rho^2)}d\rho+O(a_n(\tfrac{4}{9})^{n/2}),\qquad F(\rho)=\tfrac{1}{2}(1+\rho)(1-\rho)^2.
$$
The function $F$ has a unique maximum on $[-1,1]$, which is at $\rho=-\tfrac13$, where $F$ equals $\tfrac{16}{27}$ and the second derivative of $\log F$ equals $-\tfrac{27}{8}$. Laplace's method and $a_n^2/n\rightarrow1/(2\pi)$ give
$$
p_n\sim\frac{1}{2\pi}\cdot\frac{9\sqrt{3}}{8}\cdot\sqrt{\frac{32\pi}{27n}}\Bigl(\frac{16}{27}\Bigr)^{n/2}=\frac{3}{2\sqrt{2\pi n}}\Bigl(\frac{16}{27}\Bigr)^{n/2}.
$$

(ii) Two of the four triangle inequalities for a triple cannot be violated simultaneously, because the sum of two violated inequalities implies that $|C_{ij}|>1$ for one pair. The four violation events are mapped to each other by sign changes, which preserve the uniform law by Lemma~\ref{lem:uniform}(a), so that each has probability $p_n$, and the first inequality is the union bound over triples. For the second inequality, the principal submatrix $C_3$ of the first three variables has density $\det(C_3)^{(n-3)/2}/Z_{3,n}$ on $\mathcal{E}_3$ with $Z_{3,n}=B(\tfrac12,\tfrac n2)^2B(\tfrac12,\tfrac{n-1}{2})$, see the section on triangle counts in the supplement of \citet{Hansen:CorrelationMatrix}, so that $1/Z_{3,n}\leq(n/(2\pi))^{3/2}$ by (\ref{eq:wendel}). On the event $C_{12}+C_{13}+C_{23}<-1$ we have $\iota^\prime C_3\iota<1$ and $\det(C_3)\leq16/27$ by Lemma~\ref{lem:det}. The region $\{H\in\mathcal{E}_3:H_{12}+H_{13}+H_{23}<-1\}$ is one of the four congruent parts of $\mathcal{E}_3\setminus\mathcal{K}_3$, and has volume $\tfrac14(\tfrac{\pi^2}{2}-\tfrac83)$, because $\operatorname{Vol}(\mathcal{E}_3)=\pi^2/2$ and $\mathcal{K}_3$ is a tetrahedron with volume $8/3$.

(iii) Let $A_e$, $e=1,\ldots,4\binom{n}{3}$, denote the violation events. By Bonferroni's inequalities it suffices to show that $\sum_{e<e^\prime}\Pr(A_e\cap A_{e^\prime})=o(\binom{n}{3}p_n)$. Two events for the same triple are disjoint. Two events for different triples involve $k\in\{4,5,6\}$ indices, and we consider the corresponding $k\times k$ submatrix $H$. If the triples are disjoint, Fischer's inequality and Lemma~\ref{lem:det} give $\det(H)\leq(16/27)^2$ on $A_e\cap A_{e^\prime}$. If the triples overlap, Fischer's inequality gives $\det(H)\leq16/27$ on the closure of $A_e$, and equality requires that the block of the first triple has all three signed correlations equal to $-1/3$, that the remaining diagonal block is the identity, and that all other elements are zero. At such a matrix the triangle inequality of the second triple holds strictly, because at most one of its three correlations is nonzero, and this one is $\pm1/3$. The closure of $A_e\cap A_{e^\prime}$ is compact, so that the supremum of $\det(H)$ over this set is strictly smaller than $16/27$. There are finitely many configurations of two triples and sign patterns, up to permutations, and we conclude that $\det(H)\leq\kappa$ on $A_e\cap A_{e^\prime}$ for a constant $\kappa<16/27$. By Lemma~\ref{lem:uniform}(b), $\Pr(A_e\cap A_{e^\prime})\leq\kappa^{(n-6)/2}2^{15}/Z_{k,n}$, which is bounded by a polynomial in $n$ times $\kappa^{n/2}$. There are at most $16\binom{n}{3}^2$ pairs, and the claim follows from part (i).\hfill$\square$

\medskip
\noindent{}{\bf Proof of Theorem \ref{thm:signed}.} The event $\mathcal{A}_n$ contains the event $C\notin\mathcal{M}_n$, because the signed-subset inequalities with $|S|=3$ are the triangle inequalities. It therefore suffices to show that the probability of violating a signed-subset inequality with $|S|\geq5$ is of smaller order than $(16/27)^{n/2}$. Absorbing the signs into the vectors, which does not change their joint distribution, a violation for a subset of size $k$ is the event $\|\sum_{i=1}^{k}u_i\|<1$ for $k$ independent uniform vectors.

\emph{Supports of size $5\leq k\leq49$.} Let $H$ be the Gram matrix of $u_1,\ldots,u_k$. On the event $\|\sum_{i=1}^ku_i\|<1$ we have $\iota^\prime H\iota<1$ and $\operatorname{tr}(H)=k$, so that $\det(H)\leq D_5$ by Lemma~\ref{lem:det}. By Lemma~\ref{lem:uniform}(b) the probability of the event is at most $D_5^{(n-k)/2}\operatorname{Vol}(\mathcal{E}_k)/Z_{k,n}$, which is bounded by a polynomial in $n$ times $D_5^{n/2}$, uniformly in $k\leq49$. The number of signed subsets of size at most 49 is bounded by a polynomial in $n$, and $D_5<16/27$.

\emph{Supports of size $k\geq51$.} Let $K=50$, let $w=\sum_{i=K+1}^{k}u_i$, and let $\eta=w/\|w\|$, or any fixed unit vector if $w=0$. Let $P$ denote the orthogonal projection on the orthogonal complement of $\eta$. If $\|w+\sum_{i=1}^{K}u_i\|<1$, then $\|P\sum_{i=1}^{K}u_i\|<1$. Let $H$ be the Gram matrix of $Pu_1,\ldots,Pu_K$. Then $H$ is positive semidefinite with $\operatorname{tr}(H)\leq K$ and $\iota^\prime H\iota=\|P\sum_{i=1}^{K}u_i\|^2$. Moreover, $H$ is the Schur complement of the first diagonal element in the Gram matrix $\hat H$ of $(\eta,u_1,\ldots,u_K)$, so that $\det(\hat H)=\det(H)$. Conditional on $w$, the vectors $u_1,\ldots,u_K$ are independent and uniform, and by rotational invariance $\hat H$ has the distribution of the Gram matrix of $K+1$ independent uniform vectors. By Lemma~\ref{lem:det} and Lemma~\ref{lem:uniform}(b),
$$
\Pr\Bigl(\Bigl\|\sum_{i=1}^{k}u_i\Bigr\|<1\mid w\Bigr)\leq\Pr(\det(\hat H)\leq D_K)\leq D_K^{(n-K-1)/2}\frac{\operatorname{Vol}(\mathcal{E}_{K+1})}{Z_{K+1,n}},
$$
which is bounded by a polynomial in $n$ times $D_{50}^{n/2}$, uniformly in $w$ and $k$. The number of vectors $b\in\{-1,0,1\}^n$ is $3^n$, and the union bound gives a probability that is bounded by a polynomial in $n$ times $(9D_{50})^{n/2}$, where $9D_{50}<9e/50<16/27$.\hfill$\square$

\medskip
\noindent{}{\bf Proof of Theorem \ref{thm:hyper}.} The triangle inequalities are hypermetric inequalities, such that $\Pr(C\notin\mathcal{H}_n)\geq\Pr(C\notin\mathcal{M}_n)$. By Theorem~\ref{thm:metric}(iii) it therefore suffices to show that the probability of violating a hypermetric inequality that is not a triangle inequality is bounded by a polynomial in $n$ times $\theta^{n/2}$ for some $\theta<16/27$. Let $K=50$. We use that $b^\prime Cb=\|\sum_ib_iu_i\|^2$.

\emph{Vectors with at most $K-1$ nonzero elements.} Let $b\in\mathbb{Z}^n$ be a vector whose elements have an odd sum, let $S$ be the set of indices of its nonzero elements, and let $k=|S|$. If $k=1$ then $b^\prime Cb=b_i^2\geq1$. Suppose that $2\leq k\leq K-1$ and that $b$ does not define a triangle inequality. Then $\|b\|^2\geq5$. To see this, note that if all nonzero elements are $\pm1$, then $k$ is odd, and $k\geq5$ because $k=3$ gives a triangle inequality. Otherwise one element is at least two in absolute value, and $\|b\|^2\geq4+(k-1)\geq5$. Let $A$ be the submatrix of $C$ that corresponds to $S$. If $b^\prime Cb<1$, then the unit vector $v=b_S/\|b\|$ satisfies $v^\prime Av<1/5$, and Lemma~\ref{lem:det} gives
$$
\det(A)\leq\frac{1}{5}\Bigl(\frac{k-1/5}{k-1}\Bigr)^{k-1}<\frac{e}{5}.
$$
This event does not depend on $b$. By Lemma~\ref{lem:uniform}(b), the probability of this event is at most $(e/5)^{(n-k)/2}\operatorname{Vol}(\mathcal{E}_k)/Z_{k,n}$, which is bounded by a polynomial in $n$ times $(e/5)^{n/2}$. The number of sets $S$ is bounded by a polynomial in $n$, and $e/5<16/27$.

\emph{Vectors with at least $K$ nonzero elements.}
Let $J=2^{n/4}$. By Lemma~\ref{lem:uniform}(f),
$$
\Pr(\lambda_{\min}(C)<J^{-2})\leq dJ^{-2}=d(1/2)^{n/2}.
$$
On the complementary event, $b^\prime Cb<1$ implies $\|b\|<J$.

Let $S$ be the set of $K=50$ indices with the largest $|b_i|$, breaking ties by the index, and let $j=\min_{i\in S}|b_i|$. Fix $S$, $j$, and the coefficients outside $S$, of which there are at most $(2j+1)^{n-K}$ choices. Conditional on the vectors $u_i$ for $i\notin S$, let $\eta$ be the unit vector in the direction of $\sum_{i\notin S}b_iu_i$, or any fixed unit vector if the sum is zero. Write $P=I_{n+1}-\eta\eta^\prime$, and let $H$ be the Gram matrix of the $Pu_i$ for $i\in S$. If a violation occurs for any choice of the remaining coefficients, then
$$
b_S^\prime Hb_S=\left\|P\sum_ib_iu_i\right\|^2<1,
\qquad\|b_S\|^2\geq Kj^2.
$$
Since $\operatorname{tr}(H)\leq K$, Lemma~\ref{lem:det} gives $\det(H)\leq e/(Kj^2)$. As in the proof of Theorem~\ref{thm:signed}, this determinant equals that of the Gram matrix of $\eta$ and the $K$ vectors $u_i$ for $i\in S$. Its conditional distribution is the same for all $\eta$. Thus Lemma~\ref{lem:uniform}(b) bounds the conditional probability by a polynomial in $n$ times $\{e/(Kj^2)\}^{(n-K-1)/2}$. The determinant event does not depend on the values of the coefficients in $S$.

Summing over the choices outside $S$ and over $1\leq j\leq J$ gives, apart from a polynomial in $n$, the bound
$$
\left(\frac{e}{K}\right)^{(n-K-1)/2}
\sum_{1\leq j\leq J}j(2+1/j)^{n-K}
\leq
\left(\frac{e}{K}\right)^{(n-K-1)/2}
\{6\cdot3^{n-K}+J^2(9/4)^{n-K}\},
$$
where we split the sum at $j=4$. There are only $\binom{n}{K}$ choices of $S$. Since $J^2=2^{n/2}$ and
$$
\max\left\{\frac{1}{2},\frac{9e}{50},\frac{81e}{400}\right\}<\frac{16}{27},
$$
the probability for these supports is of smaller order than $(16/27)^{n/2}$. This argument does not use the parity of the sum of the coefficients. Together with the bound for the smaller supports it completes the proof.\hfill$\square$

\medskip
\noindent{}{\bf Proof of Proposition \ref{prop:hyper}.} Let $\tilde{p}_n=\Pr(|C_{12}|>\tfrac12)=2T_n(\tfrac12)$, with $T_n$ as defined in the proof of Theorem~\ref{thm:metric}, and let $\mathcal{P}_n$ denote the event that $|C_{ij}|>\tfrac12$ for at least one pair. Since $(e_i\mp e_j)^\prime C(e_i\mp e_j)=2\mp2C_{ij}$, where $e_i$ is the $i$-th unit vector, $\mathcal{P}_n$ is the event that $b^\prime Cb<1$ for a vector with two nonzero elements that are both $\pm1$. The expression for $T_n$ in the proof of Theorem~\ref{thm:metric} gives $\tilde{p}_n=4a_n(3/4)^{n/2}n^{-1}(1+O(n^{-1}))$, and $a_n^2/n\rightarrow1/(2\pi)$ gives $d\tilde{p}_n\sim2n^{3/2}(3/4)^{n/2}/\sqrt{2\pi}$. The elements of $C$ are pairwise independent by Lemma~\ref{lem:uniform}(d), such that Bonferroni's inequalities give $d\tilde{p}_n-\binom{d}{2}\tilde{p}_n^2\leq\Pr(\mathcal{P}_n)\leq d\tilde{p}_n$, and $\Pr(\mathcal{P}_n)\sim d\tilde{p}_n$ because $d\tilde{p}_n\rightarrow0$.

It remains to show that the probability that $b^\prime Cb<1$ for some other nonzero integer vector is of smaller order than $(3/4)^{n/2}$. Let $K=50$. A vector with a single nonzero element has $b^\prime Cb=b_i^2\geq1$. Let $b$ be a vector with $k$ nonzero elements, $2\leq k\leq K-1$, that is not of the form above, and let $A$ be the corresponding submatrix of $C$. If $k=2$ then $\|b\|^2\geq5$, and a violation implies that $\det(A)<e/5$, as in the proof of Theorem~\ref{thm:hyper}. If $k\geq3$ then $\|b\|^2\geq k$, such that the unit vector $v=b_S/\|b\|$ satisfies $v^\prime Av<1/k$, and $\det(A)\leq D_k\leq16/27$ by Lemma~\ref{lem:det}. In both cases the event does not depend on $b$, and the probability is bounded by a polynomial in $n$ times $(16/27)^{n/2}$, by Lemma~\ref{lem:uniform}(b). For the vectors with at least $K$ nonzero elements, the bound in the proof of Theorem~\ref{thm:hyper} applies. Since $16/27<3/4$, this completes the proof.\hfill$\square$

\subsection{Proofs of the Results in Section \ref{sec:gauge}}

\noindent{}{\bf Proof of Proposition \ref{prop:gauge}.} Both $\mathcal{K}_n$ and $\mathcal{E}_n$ are convex and contain $I_n$ in their interior. Write $C-I_n=\varrho r(\theta)\theta$, where $\theta$ is the direction of $C-I_n$ in $\mathbb{R}^d$, $r(\theta)$ is the distance from $I_n$ to the boundary of $\mathcal{E}_n$ in this direction, and $\varrho\in(0,1]$. Then $\varrho=1-\lambda_{\min}(C)$. In polar coordinates the uniform density on $\mathcal{E}_n$ is proportional to $\varrho^{d-1}r(\theta)^d$, so that $\varrho$ and $\theta$ are independent and $\varrho$ has distribution function $x^d$. The variable $q(C)$ depends on $C$ only through $\theta$, and $C\in\mathcal{K}_n$ if and only if $\varrho\leq q(C)$. This proves (i), and (ii) follows from $\Pr(C\in\mathcal{K}_n\mid\theta)=q(C)^d$. The inequalities in (iii) follow from $q\leq1$ by splitting the expectation on the event $q(C)\geq1-\varepsilon$. For (iv), the lower bound in (iii) gives one direction. For the other direction, if $R_n=e^{-o(d)}$ then $\psi_n(\varepsilon)\geq R_n-(1-\varepsilon)^d=e^{-o(d)}$. For (v), $q^d\leq1$, so that $\mathbb{E}[q^d]\rightarrow1$ if and only if $q^d\overset{p}{\rightarrow}1$, which is equivalent to $d\log q\overset{p}{\rightarrow}0$ and to $d(1-q)\overset{p}{\rightarrow}0$. For (vi), let $W=q(C)^d$ and $M_n=\sup_{0<u\leq1}u\Pr(W\geq u)$. Markov's inequality gives $M_n\leq R_n$, and
$$
R_n=\int_0^1\Pr(W\geq u)du\leq\int_0^1\min(1,M_n/u)du=M_n\{1+\log(1/M_n)\}.
$$
Since $R_n=\mathbb{E}[W]\leq R_n/2+\Pr(W\geq R_n/2)$, we have $\Pr(W\geq R_n/2)\geq R_n/2$ and hence $M_n\geq R_n^2/4$, so that $\log(1/M_n)=O(d)$ by (\ref{eq:ADD}). Thus $\log R_n=\log M_n+O(\log d)$, and the substitution $u=t^d$ gives $\log M_n=\sup_{0<t\leq1}\{d\log t+\log\Pr(q(C)\geq t)\}$.\hfill$\square$

\medskip
\noindent{}{\bf Proof of Proposition \ref{prop:rays}.} (i) Let $\mathcal{D}$ denote the event in (i). For a vector $b\in\{-1,0,1\}^n$ with $k$ nonzero elements we have $b^\prime C^\partial b=k+(b^\prime Cb-k)/(1-\lambda_{\min}(C))$, so that $b^\prime C^\partial b\leq1$ if and only if
$$
b^\prime Cb\leq1+(k-1)\lambda_{\min}(C).
$$
The matrix $C^\partial$ depends on $C$ only through the direction of $C-I_n$, and $\mathcal{D}$ is therefore independent of $\lambda_{\min}(C)$ by Proposition~\ref{prop:gauge}(i). Let $\mathcal{G}=\{\lambda_{\min}(C)\leq n^{-3/2}\}$, for which $\Pr(\mathcal{G})=1-(1-n^{-3/2})^d\rightarrow1$ by Lemma~\ref{lem:uniform}(f). Then $\Pr(\mathcal{D})=\Pr(\mathcal{D}\cap\mathcal{G})/\Pr(\mathcal{G})$, and on $\mathcal{D}\cap\mathcal{G}$ we have $b^\prime Cb\leq1+\delta_n$ for some $b$ of the stated form, where $\delta_n=n^{-1/2}$. The probability of the latter event is bounded as in the proof of Theorem~\ref{thm:signed}. With $\iota^\prime H\iota\leq1+\delta_n$ in place of $\iota^\prime H\iota<1$, Lemma~\ref{lem:det} with $\tau=(1+\delta_n)/k$ gives $\det(H)\leq(1+\delta_n)D_k$, and $D_k\leq16/27$ for $k\geq3$. For supports of size $3\leq k\leq49$ the probability is bounded by a polynomial in $n$ times $\{(1+\delta_n)16/27\}^{n/2}$, and for supports of size $k\geq51$ it is bounded by a polynomial in $n$ times $\{9(1+\delta_n)D_{50}\}^{n/2}$. Both bounds vanish at an exponential rate, because $(1+\delta_n)^{n/2}\leq e^{\sqrt{n}/2}$.

(ii) The set $\mathcal{H}_n$ is convex, and $I_n$ is an interior point, because $b^\prime Xb\geq\lambda_{\min}(X)\|b\|^2\geq1$ for all integer vectors with $\|b\|^2\geq2$ if $\lambda_{\min}(X)\geq1/2$, whereas $b^\prime Xb=1$ if $\|b\|=1$. The proof of Proposition~\ref{prop:gauge} therefore applies with $\mathcal{H}_n$ in place of $\mathcal{K}_n$, and it gives $\mathbb{E}[q_{\mathcal{H}}(C)^d]=\Pr(C\in\mathcal{H}_n)$, which is at least $1-e^{-cn}$ by Theorem~\ref{thm:hyper}. On the event $d(1-q_{\mathcal{H}}(C))\geq x$ we have $q_{\mathcal{H}}(C)^d\leq(1-x/d)^d\leq e^{-x}$, and Markov's inequality applied to $1-q_{\mathcal{H}}(C)^d$ gives the second statement.\hfill$\square$

\medskip
\noindent{}{\bf Outline of the proofs of Theorems \ref{thm:open} and \ref{thm:limit}.} The complete proofs are in Sections~S.3 and~S.4 of the Supplement. The two proofs use the same measure. Let $m=n+1$, and let $U=(u_1,\ldots,u_n)$ have independent columns that are uniformly distributed on the unit sphere in $\mathbb{R}^m$. Then $C=U^\prime U$ is uniformly distributed on $\mathcal{E}_n$, because the density of the Gram matrix is proportional to $(\det C)^{(m-n-1)/2}$. For $g\in\mathbb{R}^m$ with $U^\prime g=x\in\{-1,1\}^n$, orthogonal projection gives $x^\prime C^{-1}x\leq\|g\|^2$. The proofs use a nonnegative measure $\mu_U$ on such vectors with $\|g\|^2\leq m+2\sqrt{m}$. It is the Gaussian measure on $\mathbb{R}^m$ times a radial weight, $w$, times point masses at $u_i^\prime g=\pm1$, where each point mass is normalized by its average over a uniform column.

The moments of $\mu_U$ are computed by expanding the product of the normalized point masses in the number of centered factors. Distinct subsets of columns are orthogonal in mean square over $U$, and the contribution of the subsets of size $j$ is governed by a kernel $k(g,h)$, the normalized average of the point masses at two Gaussian vectors with overlap $r=g^\prime h/(\|g\|\|h\|)$. Near $r=0$ we have $|k-1|=O(r^4+m^{-2})$, and away from zero $\sqrt{1-r^2}k\leq\exp\{5m^{-1/2}-(1-2m^{-1/2})r^2/8\}$ for $m\geq22$. These estimates bound the contribution of all subsets with more than a fixed number of columns in mean square.

For Theorem~\ref{thm:open} only the first moment is needed. Let $M_U=\int(gg^\prime-I_m)d\mu_U$, and let $S$ be the average of $xx^\prime$, $x=U^\prime g$, with respect to $\mu_U$ divided by its total mass. If the total mass is positive, then $S\in\mathcal{K}_n$, and $S-C$ is $U^\prime M_UU$ divided by the total mass. With a radial weight for which $\mathbb{E}[z(g)w(z(g))]=0$, where $z(g)=(\|g\|^2-m)/\sqrt{m}$, the subsets with at most one column contribute nothing to $M_U$. The bound for the subsets with two or more columns gives $\mathbb{E}\|M_U\|_F^2=O(m^{-1})$, and the largest singular value of $U$ is bounded with probability tending to one. Thus $\|S-C\|_F=O_p(n^{-1/2})$. If $A$ is symmetric with zero diagonal and $\|A\|_F\leq2/\pi$, then the matrix with unit diagonal and off-diagonal elements $\sin(\tfrac{\pi}{2}A_{ij})$ is in $\mathcal{E}_n$, and $I_n+A$ is its image under the arcsine map, such that $I_n+A\in\mathcal{K}_n$. It follows that, with probability at least $\tfrac{3}{4}$ for large $n$, $C-I_n\in(1+\varepsilon_n)(\mathcal{K}_n-I_n)$ with $\varepsilon_n=cn^{-1/2}$, and a comparison of volumes gives $\tfrac{3}{4}\operatorname{Vol}(\mathcal{E}_n)\leq(1+\varepsilon_n)^d\operatorname{Vol}(\mathcal{K}_n)$.

The proof of Theorem~\ref{thm:limit} uses the first, the second, and the eighth moment. The test matrices are symmetric $m\times m$ matrices $\bar{H}$ with $\|\bar{H}\|_F=1$ and $u_i^\prime\bar{H}u_i=\operatorname{tr}(\bar{H})/m$ for all $i$, such that $Q(g)=g^\prime\bar{H}g-\operatorname{tr}\bar{H}$ is equal to $g^\prime Hg+\beta z(g)$ with $\operatorname{tr}H=0$, $u_i^\prime Hu_i=0$, and $\|H\|_F^2+\beta^2=1$. If $C$ is not in $\operatorname{int}\mathcal{K}_n^\ast(C)$, then a hyperplane through $C$ yields a test matrix for which $Q\leq0$ on the support of $\mu_U$, and H\"{o}lder's inequality gives
$$
\left(\int Q^2d\mu_U\right)^7\leq\left(\int|Q|d\mu_U\right)^6\int Q^8d\mu_U\leq\|M_U\|_F^6\int Q^8d\mu_U.
$$
At a fixed length of $g$, the contribution to the second moment from one and two columns has an exact expression. It is equal to a main term that depends on $\bar{H}$ only through $\|H\|_F^2$ and $\beta^2$, and an error that tends to zero uniformly in $\bar{H}$. Hence the second moment is bounded from below by a positive constant. The eighth moment is of order $m^{5/2}$ at most, and $\|M_U\|_F^6$ is of order $m^{-3}$, up to small powers of $m$, such that the inequality cannot hold for large $m$.

It remains to show that the probability of an exception is $O(m^{-\alpha})$. We write $u_i=\xi_i/\|\xi_i\|$, where $\xi_1,\ldots,\xi_n$ are independent standard Gaussian vectors. The contribution of the subsets with at most $K$ columns is equal to polynomials of a bounded degree in the coordinates of $\xi_1,\ldots,\xi_n$, up to an error that is smaller than any fixed inverse power of $m$. A polynomial $P$ of degree $d$ in independent normal variables satisfies $\mathbb{E}P^{2r}\leq C_{d,r}(\mathbb{E}P^2)^r$, where the constant does not depend on the number of variables. The bounds for the second moments therefore imply that large values have a probability of $O(m^{-\alpha})$ for every $\alpha>0$. For the subsets with more than $K$ columns, Markov's inequality is sufficient if $K$ is large.\hfill$\square$

\medskip
\noindent{}{\bf Proof of Corollary \ref{cor:samplesize}.}
After centering the observations and choosing orthonormal coordinates in the subspace orthogonal to the vector of ones, we can write $\hat{C}_{n,T}=U^\prime U$, where the columns $u_1,\ldots,u_n$ of $U$ are independent and uniform on the unit sphere in $\mathbb{R}^{T-1}$.

Let $r=T-1$ and suppose that $2\leq r<n$. The range of every matrix in $\mathcal{K}_n$ contains a sign vector, since it is spanned by the sign vectors with positive weights in any representation of the matrix. The range of $\hat{C}_{n,T}$ is the range of $U^\prime$. For any given $x\in\{-1,1\}^n$, the first $r$ equations $u_i^\prime g=x_i$ determine $g\in\mathbb{R}^r$ uniquely almost surely. Conditional on the first $r$ columns, $g\neq0$ and $u_{r+1}^\prime g$ has a continuous distribution. Thus the next equation holds with probability zero. There are only finitely many choices of $x$, which proves the first statement.

For $T\geq n+2$ we can add independent variables to obtain a sample correlation matrix of dimension $T-2$. This matrix is uniform on $\mathcal{E}_{T-2}$ by Lemma~\ref{lem:uniform}, and each of its principal submatrices is a Kendall correlation matrix if the full matrix is one. Since the boundary of $\mathcal{K}_n$ has volume zero and the sample correlation matrix has a density, it follows that
$$
\Pr(\hat{C}_{n,T}\notin\operatorname{int}\mathcal{K}_n)
\leq1-R_{T-2}=O(n^{-\alpha})
$$
uniformly in $T\geq n+2$, by Theorem~\ref{thm:limit}.

It remains to consider $T=n+1$. Let $C$ be uniform on $\mathcal{E}_n$ and let $D=\det C$. The density of $\hat{C}_{n,n+1}$ relative to the uniform distribution is $D^{-1/2}/\mathbb{E}[D^{-1/2}]$, by the density of the Gram matrix of $n$ independent unit vectors in $\mathbb{R}^n$ \citep[Theorem~5.1.3]{Muirhead:1982}. By H\"older's inequality,
$$
\Pr(\hat{C}_{n,n+1}\notin\operatorname{int}\mathcal{K}_n)
\leq\frac{\{\mathbb{E}[D^{-3/4}]\}^{2/3}}{\mathbb{E}[D^{-1/2}]}(1-R_n)^{1/3}.
$$
To bound the ratio, write $D=B_2V$, where $V=\prod_{j=3}^nB_j$ and the $B_j$ are independent with $B_j\sim\operatorname{Beta}(j/2,(n+1-j)/2)$. This follows by successively projecting the columns in Lemma~\ref{lem:uniform} on the orthogonal complement of the preceding columns and multiplying the squared lengths of the projections.

Let $a=(n+1)/2$. For $n\geq3$ the density of $B_2$ is bounded by $a$. Splitting the integral at $1/a$ gives $\mathbb{E}[B_2^{-3/4}]\leq5a^{3/4}$, and Jensen's inequality gives $\mathbb{E}[B_2^{-1/2}]\geq\sqrt{a}$. For the other factors,
$$
\frac{\{\mathbb{E}[V^{-3/4}]\}^{2/3}}{\mathbb{E}[V^{-1/2}]}
\leq\{\mathbb{E}[V^{-1}]\mathbb{E}[V]\}^{1/2}
=\left\{\prod_{j=3}^n\frac{(n-1)j}{(n+1)(j-2)}\right\}^{1/2}
\leq\sqrt{\frac{n(n-1)}{2}}.
$$
Thus the ratio for $D$ is at most $5^{2/3}\sqrt{n(n-1)/2}$. The result follows from Theorem~\ref{thm:limit} with $3(\alpha+1)$ in place of $\alpha$.\hfill$\square$

\subsection{Proofs of the Results in Section \ref{sec:gaussian}}

\noindent{}{\bf Proof of Lemma \ref{lem:scales}.} (i) Let $A=X-I_n$, which is symmetric with zero diagonal, and let $-\mu$ be its smallest eigenvalue. Since $\operatorname{tr}(A)=0$, the remaining $n-1$ eigenvalues sum to $\mu$, so that $\|A\|_F^2\geq\mu^2+\mu^2/(n-1)$. Hence $\|A\|_F<\sqrt{n/(n-1)}$ implies $\mu<1$ and $X\succ0$. Equality requires $A=\tfrac{\mu}{n-1}(I_n-nvv^\prime)$ for a unit vector $v$, and the zero diagonal requires $v_i^2=1/n$ for all $i$. (ii) We have $\|X-I_n\|_F^2=\sum_{i\neq j}X_{ij}^2\leq n(n-1)$ because $|X_{ij}|\leq1$, with equality if and only if all off-diagonal elements are $\pm1$, and a correlation matrix with this property has rank one.\hfill$\square$

\medskip
\noindent{}{\bf Proof of Theorem \ref{thm:gaussian}.} The function $v$ is the support function of a compact convex set, in the coordinates $\operatorname{vecl}(G)$. It is convex and therefore differentiable almost everywhere, and the maximizer is unique where $v$ is differentiable. A unique maximizer is an extreme point of $\mathcal{E}_n$, and the rank $r$ of an extreme point satisfies $r(r+1)/2\leq n$ by \citet{GronePierceWatkins:1990}. For $X\in\mathcal{E}_n$ with rank $r$ we have $\operatorname{tr}(X^2)\geq n^2/r$ and $\|X-I_n\|_F^2=\operatorname{tr}(X^2)-n$. With $r<\sqrt{2n}$ this gives $\|X_n^\ast-I_n\|_F^2\geq n^{3/2}/\sqrt2-n$, which is the lower bound.

For the upper bound, let $W=n^{-1/2}(G_n+\Lambda)$, where $\Lambda$ is diagonal with independent $N(0,2)$ elements that are independent of $G_n$. The diagonal is fixed on $\mathcal{E}_n$, so that $X_n^\ast$ also maximizes $\langle W,X\rangle$. The matrix $W$ has the normalization of Theorem~5 in \citet{MontanariSen:2016}, and part (a) of their theorem states that $\langle W,X_n^\ast\rangle/n\overset{p}{\rightarrow}2$. We also have $\lambda_{\max}(W)\overset{p}{\rightarrow}2$. For $K\geq1$ let $\mathcal{T}_K$ be the set of unit vectors $u\in\mathbb{R}^n$ with $\max_i|u_i|\leq K/\sqrt{n}$. For unit vectors $u$ and $v$,
$$
\mathbb{E}(u^\prime Wu-v^\prime Wv)^2=\tfrac{4}{n}[1-(u^\prime v)^2]\leq\tfrac{8}{n}(1-u^\prime v)=\mathbb{E}(\tfrac{2}{\sqrt{n}}\xi^\prime u-\tfrac{2}{\sqrt{n}}\xi^\prime v)^2,
$$
where $\xi\sim N(0,I_n)$. The Sudakov--Fernique inequality, see, e.g., \citet{Vershynin:2018}, gives $\mathbb{E}\sup_{u\in\mathcal{T}_K}u^\prime Wu\leq2n^{-1/2}\mathbb{E}\sup_{u\in\mathcal{T}_K}\xi^\prime u$. With $z=\xi/\|\xi\|$, and because the distance from $z$ to $\mathcal{T}_K$ is at least the distance from $z$ to the cube with side $2K/\sqrt{n}$,
$$
\sup_{u\in\mathcal{T}_K}z^\prime u=1-\tfrac{1}{2}\inf_{u\in\mathcal{T}_K}\|z-u\|^2\leq1-\tfrac{1}{2}\sum_{i=1}^n(|z_i|-K/\sqrt{n})_+^2.
$$
The sum converges in probability to $\beta_K=\mathbb{E}(|\zeta|-K)_+^2>0$, $\zeta\sim N(0,1)$, by the law of large numbers, and $\|\xi\|/\sqrt{n}\rightarrow1$ in $L^2$, so that the limit superior of $\mathbb{E}\sup_{u\in\mathcal{T}_K}u^\prime Wu$ is at most $2-\beta_K$. The supremum is a Lipschitz function of the underlying standard normal variables with constant $\sqrt{2/n}$, and Gaussian concentration gives $\sup_{u\in\mathcal{T}_K}u^\prime Wu\leq2-\tfrac12\beta_K$ with probability tending to one.

Now fix $\varepsilon>0$ and suppose that $X_n^\ast$ has an eigenvalue $\lambda\geq\varepsilon n$ with unit eigenvector $u$. Since $\lambda u_i^2\leq X_{ii}^\ast=1$, we have $u\in\mathcal{T}_K$ with $K=\varepsilon^{-1/2}$. The spectral decomposition expresses $\langle W,X_n^\ast\rangle/n$ as a convex combination of quadratic forms in the eigenvectors, with weight $\lambda/n\geq\varepsilon$ on $u^\prime Wu$, so that
$$
\langle W,X_n^\ast\rangle/n\leq\varepsilon\sup_{u\in\mathcal{T}_K}u^\prime Wu+(1-\varepsilon)\lambda_{\max}(W)\leq2-\tfrac{1}{2}\varepsilon\beta_K+o_p(1).
$$
This contradicts $\langle W,X_n^\ast\rangle/n\overset{p}{\rightarrow}2$. Hence $\Pr(\lambda_{\max}(X_n^\ast)\geq\varepsilon n)\rightarrow0$ for every $\varepsilon>0$, and $\|X_n^\ast-I_n\|_F^2\leq\operatorname{tr}((X_n^\ast)^2)\leq n\lambda_{\max}(X_n^\ast)$ gives the upper bound. The last statement follows from the triangle inequality and Lemma~\ref{lem:scales}(ii).\hfill$\square$

\subsection{Proofs of the Results in Section \ref{sec:gft}}

\noindent{}{\bf Proof of Proposition \ref{prop:gft}.} (i) The objective is strictly concave on $\mathcal{E}_n$, and its gradient on the positive definite matrices is $G-t^{-1}(\log X+I_n)$. A positive definite $X\in\mathcal{E}_n$ is therefore the maximizer if there is a diagonal matrix $\Delta$ such that $\log X=tG-\Delta$, which states that the off-diagonal elements of $\log X$ are those of $tG$. This is the defining property of $C(tg)$. (ii) Let $X^\ast$ be a solution to the relaxation. Optimality of $X_t$ gives $v(G)-\langle G,X_t\rangle\leq t^{-1}\{S(X_t)-S(X^\ast)\}$, and for $X\in\mathcal{E}_n$ the eigenvalues are nonnegative and sum to $n$, so that $-n\log n\leq S(X)\leq0$. For $s<t$, optimality of $X_t$ and of $X_s$ gives $a+b/t\geq0$ and $a+b/s\leq0$, with $a=\langle G,X_t\rangle-\langle G,X_s\rangle$ and $b=S(X_t)-S(X_s)$. Hence $b\leq0$ and $a\geq0$. (iii) Let $X^H$ be the maximizer of $S$ over the set of solutions, which is unique because $S$ is strictly concave. Optimality of $X_t$ gives $S(X_t)\geq S(X^H)+t\{v(G)-\langle G,X_t\rangle\}\geq S(X^H)$. By (ii), every limit point $\bar X$ of $X_t$ as $t\rightarrow\infty$ is a solution, and $S(\bar X)\geq S(X^H)$ by continuity of $S$ on $\mathcal{E}_n$. Hence $\bar X=X^H$.\hfill$\square$

\medskip
\noindent{}{\bf Proof of Corollary \ref{cor:gaussiangft}.} Let $g_n=\operatorname{vecl}(G_n)$ for the Gaussian objective in Section~\ref{sec:gaussian}, so that $g_n\sim N(0,I_d)$ and $C(\gamma)$ has the same distribution as $C(\sigma g_n)$. If $C(tg_n)\in\mathcal{K}_n$, Proposition~\ref{prop:gft}(ii) implies that
$$
D_n=\frac{v(G_n)-\max_{x\in\{-1,1\}^n}x^\prime G_nx}{n^{3/2}}
\leq\frac{v(G_n)-\langle G_n,C(tg_n)\rangle}{n^{3/2}}
\leq\frac{\log n}{t\sqrt{n}}.
$$
By the results in Section~\ref{sec:gaussian}, $D_n\overset{p}{\rightarrow}2(1-P_\ast)>0$, whereas the upper bound tends to zero for $t=\sigma$. This proves that the probability of obtaining a Kendall correlation matrix tends to zero.

To obtain the exponential bound, note that $\langle G_n,X\rangle=2g_n^\prime\operatorname{vecl}(X)$ and $\|\operatorname{vecl}(X)\|_2\leq\sqrt{d}$ for $X\in\mathcal{E}_n$. Thus each of the two maxima in the numerator of $D_n$ is a Lipschitz function of $g_n$ with constant $2\sqrt{d}$, and the Lipschitz constant for $D_n$ is at most $4\sqrt{d}/n^{3/2}=O(n^{-1/2})$. Since the median of $D_n$ tends to $2(1-P_\ast)$, Gaussian concentration \citep{Vershynin:2018} gives $\Pr(D_n\leq b)\leq e^{-c_b n}$ for any fixed $b<2(1-P_\ast)$ and all sufficiently large $n$, where $c_b>0$. For $t=\sigma$ the upper bound for $D_n$ is below $b$ for all sufficiently large $n$, which proves the corollary. If $C(tg_n)\in\mathcal{K}_n$ for some $t\geq a(\log n)/\sqrt{n}$, then $D_n\leq1/a$, and the statement for these values of $t$ follows with $b=1/a$.\hfill$\square$

\section*{Acknowledgments}
The larger computations were run on the Longleaf cluster. We thank the University of North Carolina at Chapel Hill and the Research Computing group for providing computational resources and support that have contributed to these research results.

\section*{Use of Generative AI}
Generative AI tools were used for the derivations and the numerical work. Key steps of the first proof of Theorem~\ref{thm:limit} were discovered by the AI system Astra 6.3, with some assistance from Fable 5.2. The present proofs of Theorems~\ref{thm:open} and~\ref{thm:limit} build on that proof and were discovered by the AI systems Opus 5.6 and Astra 6.3, and Opus 5.6 wrote the proofs in Lean. Theorem~\ref{thm:limit}, and the limit in Theorem~\ref{thm:open}, have been verified in the proof assistant Lean. The other proofs have been checked numerically where possible. The numerical results are computed in Julia.

\clearpage
% ---------------------------------------------------------------- Supplement
\setstretch{1}
\setcounter{section}{0}
\setcounter{table}{0}
\setcounter{figure}{0}
\setcounter{equation}{0}
\setcounter{footnote}{0}
\setcounter{lemma}{0}
\setcounter{proposition}{0}
\emergencystretch=1em
\renewcommand{\thesection}{S.\arabic{section}}
\def\theHsection{S.\arabic{section}}
\renewcommand{\thetable}{S.\arabic{table}}
\def\theHtable{S.\arabic{table}}
\renewcommand{\thefigure}{S.\arabic{figure}}
\def\theHfigure{S.\arabic{figure}}
\renewcommand{\theequation}{S.\arabic{equation}}
\def\theHequation{S.\arabic{equation}}
\renewcommand{\thelemma}{S.\arabic{lemma}}
\def\theHlemma{S.\arabic{lemma}}
\renewcommand{\theproposition}{S.\arabic{proposition}}
\def\theHproposition{S.\arabic{proposition}}
\begin{center}
{\LARGE Supplement to ``The Cut Polytope Inside the Elliptope''\par}
\end{center}
\vspace{1em}

\noindent Section~\ref{sec:solvers} reports an early comparison of methods for finding cuts in the linear program for the gauge. Section~\ref{sec:certify} describes how we check membership directly and reports the results in higher dimensions. Sections~\ref{sec:limitproof} and~\ref{sec:leanproof} give the proofs of Theorems 5 and 6 of the paper. Section~\ref{sec:tables} reports membership and supporting inequalities for the draws in Table~3 of the paper.

\section{Exact max-cut solvers for the pricing problem}\label{sec:solvers}

In our first computations, the bound job solved the linear program for the gauge by column generation, where a new cut was found by a local search. A draw was open when the search found no improving cut, the lower bound $s$ was below one, and the final dual solution was not a hypermetric inequality. For $n\leq40$ we settled the open draws with the certified gauge, which evaluated all $2^{n-1}$ cuts in each round of the column generation. For the open draws with $n=40$, the certified gauge needed between 7 and 16 rounds and between 2 and 27 hours per draw on a Mac Studio, and the enumeration was out of reach for $n\geq44$.

Each round of the column generation solves a max-cut problem: for the current dual solution $U$, find the largest value of $\sum_{i<j}U_{ij}x_ix_j$ over $x\in\{-1,1\}^n$. We tested whether an exact max-cut solver can replace the enumeration. We used three open draws with $n=40$ whose certified gauge is known, and solved the max-cut problem for the final dual solution of the bound job, scaled such that $\sum_{i<j}U_{ij}C_{ij}=1$. A maximum below one shows that $C\notin\mathcal{K}_n$. The results are in Table~\ref{tab:solvers}.

We first used SCIP 10.0, a general solver for mixed-integer nonlinear programs \citep{HojnyEtAl:2025}, through its Python interface PySCIPOpt 6.3.0, with one core of a laptop and a time limit of 15 minutes. None of the three problems was solved, and the proven upper bounds were between 1.9 and 4.2. For draw 25, SCIP found a cut with value 1.000184, which exceeds the value 0.999711 of the cuts in the final basis of the bound job. Thus the final dual solution of the bound job is not a valid inequality, and an exact method needs several rounds, as the certified gauge does.

We then used MADAM \citep{HrgaPovh:2021}, an exact solver for max-cut that bounds each node of the branch-and-bound tree by a semidefinite relaxation strengthened with triangle, pentagonal, and heptagonal inequalities. We ran it with three processes on a machine with two cores. MADAM solved a benchmark instance with 100 nodes from its repository in 54 seconds. For draw 25, its bound at the root node was 1.021, much tighter than the bound from SCIP, but the branch and bound did not finish within 10 minutes. MADAM requires integer weights, and the weights $-U_{ij}$ were multiplied by $10^4$ and rounded for this computation. With the finer rounding that a proof requires, a factor $10^8$, the computation stopped with a numerical error in the Cholesky factorization.

For the three draws, the solution of the linear program assigned positive weight to $d=780$ cuts. Each of these cuts attains the maximum for the optimal dual solution. The point where the ray leaves $\mathcal{K}_n$ is in the interior of $\mathcal{E}_n$, so the relaxation over $\mathcal{E}_n$ gives a strict upper bound. Neither solver settled the pricing problem within the time allowed. We subsequently used the search described in Section~\ref{sec:certify}.

\begin{table}[ht]
\centering
\small
\caption{Exact max-cut solvers for three open draws with $n=40$. The column ``Bound job'' gives the lower bound for the gauge from the bound job, and the columns under ``Certified gauge'' give its value, the number of rounds, and the computing time. The other columns are values of $\max_x\sum_{i<j}U_{ij}x_ix_j$ for the final dual solution $U$ of the bound job, scaled such that $\sum_{i<j}U_{ij}C_{ij}=1$: the best cut and the proven upper bound from SCIP after 15 minutes, and the bound at the root node from MADAM (draw 25 only).}
\label{tab:solvers}
\begin{tabular*}{\textwidth}{@{\extracolsep{\fill}}rcccccccc@{}}
\toprule
 & & \multicolumn{3}{c}{Certified gauge} & \multicolumn{3}{c}{SCIP} & MADAM\\
\cmidrule(lr){3-5}\cmidrule(lr){6-8}
Draw & Bound job & Value & Rounds & Hours & Best cut & Bound & Nodes & Root bound\\
\midrule
19 & 0.999972 & 0.999976 & 16 & 17.3 & 0.998843 & 4.207 & 29{,}666 & \\
25 & 0.999711 & 0.999713 & 10 & 2.0 & 1.000184 & 1.907 & 58{,}077 & 1.021\\
97 & 0.996451 & 0.996452 & 7 & 4.3 & 0.996451 & 1.926 & 69{,}821 & \\
\bottomrule
\end{tabular*}
\end{table}

\section{Fast exact certificates of membership}\label{sec:certify}

For the estimates in Table~3 of the paper we need the gauge ratio $q(C)$. For a direct estimate of $R_n$ by the sample proportion we need only decide whether $C\in\mathcal{K}_n$. We describe how we make this decision and compare the results with those of the earlier program on a set of $2{,}000$ draws for $n=40$. The gauge computations for Table~3 of the paper are described in Section 5.4 of the paper. The earlier program is the bound job of Section~\ref{sec:solvers}, which took about 4{,}500 seconds per draw for $n=40$ and about 61{,}000 seconds for $n=48$ on a Mac Studio, with the certified gauge for the draws that it left open. Every verdict of the final program, CutCertify.jl, comes with a certificate that is checked in exact rational arithmetic on the stored binary64 entries of $C$. The program is written in Julia, and the components that come from a reference implementation in Python and C++ reproduce its outputs, including the node counts of the integer searches.

\paragraph{A pruned search for the pricing problem.} Let $u$ be the current dual solution, normalized such that $\sum_{i<j}u_{ij}C_{ij}=1$, and let $U$ be the symmetric matrix with zero diagonal and off-diagonal elements $u_{ij}$. For $\nu\in\mathbb{R}^n$ and $\gamma>0$ such that $A=\operatorname{diag}(\nu)-\gamma U$ is positive definite, every sign vector satisfies $x^\prime Ax=\sum_i\nu_i-2\gamma\sum_{i<j}u_{ij}x_ix_j$. Thus the cuts with value at least $\tau$ are exactly the sign vectors in the ellipsoid $x^\prime Ax\leq\sum_i\nu_i-2\gamma\tau$, and we choose $(\nu,\gamma)$ to maximize $\log\det A-\sum_i\nu_i+2\gamma\tau$, which makes the ellipsoid as small as possible. The sign vectors in the ellipsoid are enumerated by a depth-first search on a triangular factor $A=G^\prime G$, with the variables ordered by their smallest conditional variance. A partial sign vector is discarded when the squares of the completed rows of $Gx$, plus a lower bound for the remaining rows, exceed the threshold. The lower bound uses $|(Gx)_i|\geq\max(0,2\max_j|G_{ij}|-\sum_j|G_{ij}|)$. In 194 random problems the search found the same cuts as complete enumeration. For the final dual solutions of the bound job it needed a median of $4.5\times10^6$ nodes and 0.16 seconds for $n=40$, and $1.0\times10^8$ nodes and 4.3 seconds for $n=48$, which is between $3\times10^4$ and $3\times10^5$ times faster than complete enumeration on one core. Applied to the bases saved by the bound job, the search settled the 69 open draws with $n=40$ for which a basis was available in 49 core minutes, against about 1{,}360 core hours for the certified gauge, with the same verdict for every draw.

\paragraph{Column generation from scratch.} The first version of the program needs no input from the bound job. It builds a pool of cuts with small values of $x^\prime X_t^{-1}x$, where $X_t=I+t(C-I)$ and $t$ is chosen by the entropy score, solves the linear program on a working set of the pool by a dense interior point method, adds stored cuts that violate the current dual solution, tests whether the dual solution is a hypermetric inequality, and prices with the pruned search. For $n=40$ it agreed with the known verdict for 1{,}996 of the 2{,}000 draws, in 1.84 core hours. The remaining four draws stopped with an error. In each of them the working set, the $3d$ cuts with the smallest energy in the pool, contained no point of the ray $\{I+s(C-I):s>0\}$ in its convex hull. The linear program on the working set was then infeasible, and the interior point method returned a dual solution with entries of order $10^5$, whereas $|u_{ij}|\leq1$ for every facet of $\mathcal{K}_n$ at level one, because the unit ball of the $\ell_1$ norm lies in $\mathcal{K}_n$. Four changes were needed. First, the $2d$ points $\pm e_{ij}$, each the average of the cuts with $x_ix_j=\pm1$ and hence in $\mathcal{K}_n$, enter the linear program when a dual element exceeds the largest value of a cut in the working set, or when the program is infeasible. Second, columns with positive weight are never removed from the working set. Without this rule the method cycled between two working sets at a signed-subset facet, where an enormous number of cuts are tied and the choice among them is arbitrary. Third, when a search stops at its cap on the number of cuts, the level is raised toward the best cut found and the search is repeated, such that the cuts added are the most violated ones. Fourth, the verdict inside relies only on a primal bound. If $\lambda\geq0$ sums to one and $r=sa-V\lambda$, where the columns of $V$ are the cuts and points used and $a$ contains the off-diagonal elements of $C$, then $sa/(1+\|r\|_1)\in\mathcal{K}_n$, because $V\lambda\in\mathcal{K}_n$ and $r/\|r\|_1$ lies in the unit ball of the $\ell_1$ norm. This bound is valid for any iterate of the solver. The dual value of an unconverged iterate is not, and for one draw with gauge 0.99667 it reached 1.00406.

\paragraph{The energy of a representation.} One draw remained open after these changes. The reason is an identity for the mean energy of a representation. If $\sum_k\lambda_kx_kx_k^\prime=I+s(C-I)$ with $\lambda_k\geq0$ summing to one, then
$$
\sum_k\lambda_kx_k^\prime C^{-1}x_k=\operatorname{tr}\{C^{-1}(I+s(C-I))\}=n-(s-1)\{\operatorname{tr}(C^{-1})-n\}.
$$
Since $\operatorname{tr}(C^{-1})\geq n$, every representation of a point with $s\leq1$ has mean energy at least $n$, and a pool of cuts selected for their small energy can contain too few cuts with energy above $n$. For this draw every cut in the pool had energy at most $n$, and the method could not reach the ray. A working set that is drawn across the range of energies does not have this problem.

\paragraph{A screen for membership.} The screen proposes cuts directly. For a random order of the coordinates, let $L$ be the Cholesky factor of the permuted $C$. We enumerate the first ten signs and choose each later sign to minimize the square of the next element of $L^{-1}x$, and we keep the proposals with $x^\prime C^{-1}x<1.1n$. From the pool, a working set is drawn at random at the first stage and with about half of the cuts on each side of energy $n$ at later stages. For $T=I+s(C-I)$ with $s=1+2^{-h}$, $T=L_TL_T^\prime$ and $y_k=L_T^{-1}x_k$, we minimize $\sum_k[1+y_k^\prime Hy_k-\operatorname{tr}(H)]_+^2$ over symmetric $H$. A stationary point with positive weights $w_k=[1+y_k^\prime Hy_k-\operatorname{tr}(H)]_+$ satisfies $\sum_kw_ky_ky_k^\prime=(\sum_kw_k)I$, that is, the normalized weights represent $T$. The weights are refined by a Newton step, rounded to integers with a total of about $2^{53}$, and checked exactly with the primal bound above. The exponent $h$ is chosen from $\lambda_{\min}(C)$, such that the certificate holds with some margin.

\paragraph{Certificates for exclusion.} If $b\in\mathbb{Z}^n$ and $b^\prime b$ is odd, then $b^\prime x$ is odd for every sign vector, such that $b^\prime Xb\geq1$ on $\mathcal{K}_n$. A bounded search on the Cholesky factor of $C+\alpha I$ looks for such a $b$ with $b^\prime Cb<1$, and the inequality is checked exactly. This covers the triangle, signed-subset, and small hypermetric inequalities. For other facets we use an integer quadratic form. From a dual solution $u$, the matrix $A$ of the pruned search is factored as $A_{pp}=L^\prime L$ with $L$ lower triangular and a permutation $p$, and $B$ is obtained by scaling $L$ and rounding to integers. A complete search in integer arithmetic that shows $\|Bx\|^2>\beta=\operatorname{tr}(BC_{pp}B^\prime)$ for every sign vector proves $C\notin\mathcal{K}_n$, because a representation $C=\sum_k\lambda_kx_kx_k^\prime$ would give $\beta=\sum_k\lambda_k\|Bx_k\|^2$. Here $\beta$ is computed exactly, and the search uses the same lower bounds as the pruned search, strengthened by parity.

\paragraph{Validation.} The final program applies the tests in the following order: a violated triangle inequality, an odd integer vector, the screen, and column generation with the four changes above, started from the pool of the entropy score. Inside, it relies on the primal bound, and outside on an odd integer vector or the integer quadratic form. Table~\ref{tab:certify} shows the results for the 2{,}000 draws with $n=40$. All draws were settled, and every verdict agrees with the bound job and the certified gauge. The total time was 0.81 core hours, with a median of 0.20 seconds per draw. The screen alone certified 1{,}198 of the 1{,}270 draws in $\mathcal{K}_n$. The 72 that it left open are close to the boundary, with a median gauge of about $1+5\times10^{-5}$ against about $1+9\times10^{-4}$ for all draws in $\mathcal{K}_n$, and it did not certify them when the number of proposals was increased tenfold. These draws, and the draws outside that do not violate an inequality with an odd integer vector, require the column generation. For $42\leq n\leq60$ we also compared the verdicts with those of the bound job, a separate program that solves the linear program for the gauge with a local search for new cuts. The bound job decided 3{,}081 draws, 2{,}726 in $\mathcal{K}_n$ and 355 outside, and every one of these verdicts agrees with the exact certificates. The bound job left 505 draws open. For these it reports $s<1$, but this value is only a lower bound on the gauge from a restricted set of cuts. The certificates place 122 of them in $\mathcal{K}_n$ and 383 outside.

\begin{table}[ht]
\centering
\small
\caption{Verdicts and computing times for the 2{,}000 draws with $n=40$, by the method that settled each draw. Times are in seconds on one core, and they exclude the compilation of the program, which took about 2.4 seconds in the first draw.}
\label{tab:certify}
\begin{tabular*}{\textwidth}{@{\extracolsep{\fill}}llrrr@{}}
\toprule
Verdict & Certificate & Draws & Median & Maximum\\
\midrule
Inside & Screen, exact primal bound & 1{,}198 & 0.18 & 0.82\\
Inside & Column generation, exact primal bound & 72 & 2.1 & 4.2\\
Outside & Triangle inequality & 175 & 0.00 & 0.02\\
Outside & Odd integer vector from the search & 102 & 0.00 & 0.01\\
Outside & Hypermetric inequality from column generation & 132 & 1.9 & 41.0\\
Outside & Integer quadratic form & 321 & 5.3 & 9.5\\
\midrule
All & & 2{,}000 & 0.20 & 41.0\\
\bottomrule
\end{tabular*}
\end{table}

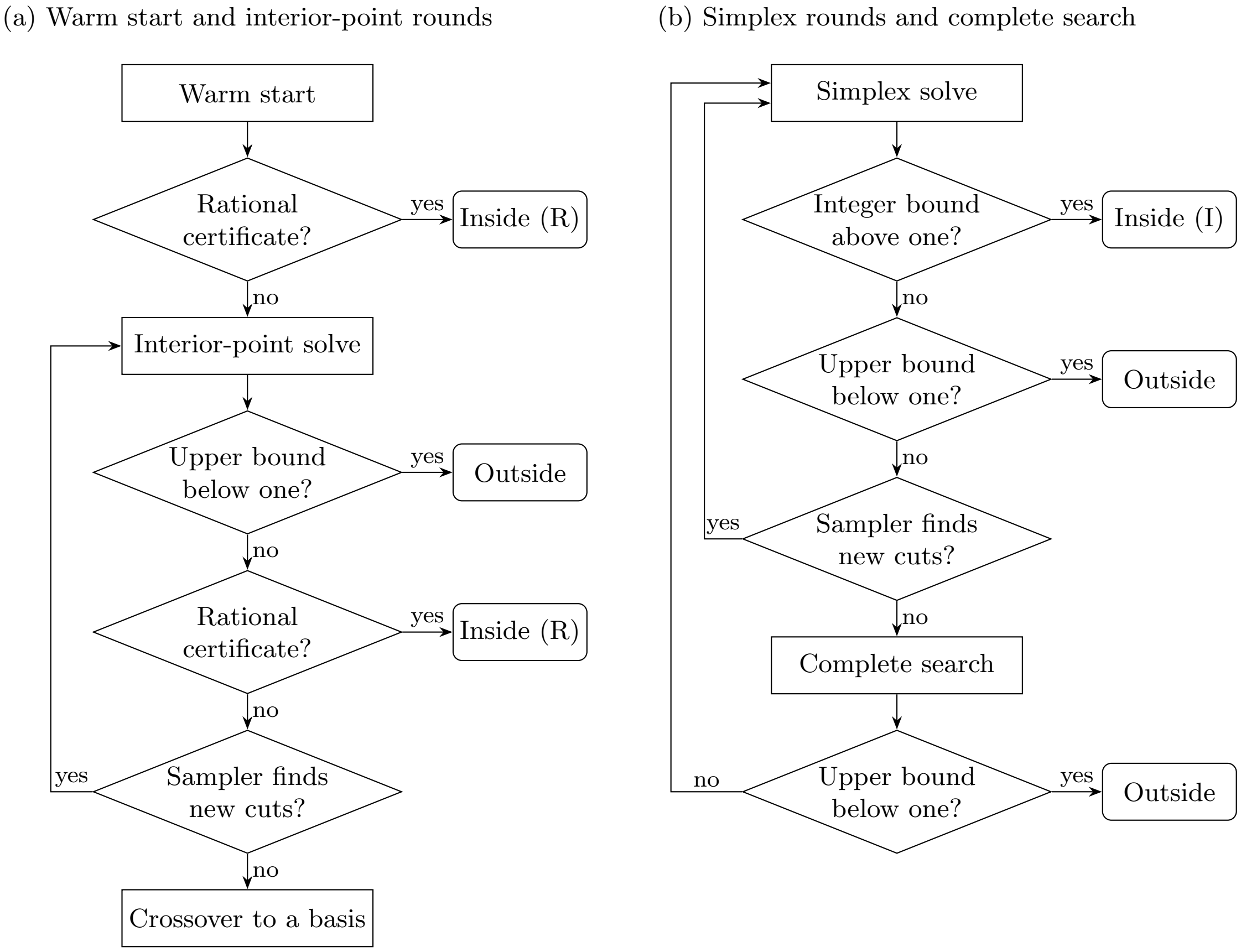
\begin{figure}[tbp]
\centering
\begin{tikzpicture}[
  node distance=0.42cm,
  stp/.style={draw, rectangle, minimum width=3.0cm, minimum height=0.68cm, align=center, font=\footnotesize, inner sep=2pt},
  tst/.style={draw, diamond, aspect=2.5, inner sep=0.5pt, align=center, font=\footnotesize, text width=2.05cm},
  res/.style={draw, rounded corners=3pt, minimum width=1.6cm, minimum height=0.68cm, align=center, font=\footnotesize, inner sep=2pt},
  arr/.style={-{Stealth[length=4.5pt]}},
  lab/.style={font=\scriptsize, inner sep=1.5pt}]
% panel (a)
\node[stp] (a1) {Warm start};
\node[tst, below=of a1] (a2) {Rational certificate?};
\node[stp, below=of a2] (a3) {Interior-point solve};
\node[tst, below=of a3] (a4) {Upper bound below one?};
\node[tst, below=of a4] (a5) {Rational certificate?};
\node[tst, below=of a5] (a6) {Sampler finds new cuts?};
\node[stp, below=of a6] (a7) {Crossover to a basis};
\node[res, right=0.6cm of a2] (ra2) {Inside (R)};
\node[res, right=0.6cm of a4] (ra4) {Outside};
\node[res, right=0.6cm of a5] (ra5) {Inside (R)};
\draw[arr] (a1) -- (a2);
\draw[arr] (a2) -- node[lab, right] {no} (a3);
\draw[arr] (a3) -- (a4);
\draw[arr] (a4) -- node[lab, right] {no} (a5);
\draw[arr] (a5) -- node[lab, right] {no} (a6);
\draw[arr] (a6) -- node[lab, right] {no} (a7);
\draw[arr] (a2) -- node[lab, above] {yes} (ra2);
\draw[arr] (a4) -- node[lab, above] {yes} (ra4);
\draw[arr] (a5) -- node[lab, above] {yes} (ra5);
\draw[arr] (a6.west) -- node[lab, above] {yes} ++(-0.5cm,0) |- (a3.west);
\node[font=\footnotesize, above=0.25cm of a1] {(a) Warm start and interior-point rounds};
% panel (b)
\node[stp, right=4.75cm of a1] (b1) {Simplex solve};
\node[tst, below=of b1] (b2) {Integer bound above one?};
\node[tst, below=of b2] (b3) {Upper bound below one?};
\node[tst, below=of b3] (b4) {Sampler finds new cuts?};
\node[stp, below=of b4] (b5) {Complete search};
\node[tst, below=of b5] (b6) {Upper bound below one?};
\node[res, right=0.6cm of b2] (rb2) {Inside (I)};
\node[res, right=0.6cm of b3] (rb3) {Outside};
\node[res, right=0.6cm of b6] (rb6) {Outside};
\draw[arr] (b1) -- (b2);
\draw[arr] (b2) -- node[lab, right] {no} (b3);
\draw[arr] (b3) -- node[lab, right] {no} (b4);
\draw[arr] (b4) -- node[lab, right] {no} (b5);
\draw[arr] (b5) -- (b6);
\draw[arr] (b2) -- node[lab, above] {yes} (rb2);
\draw[arr] (b3) -- node[lab, above] {yes} (rb3);
\draw[arr] (b6) -- node[lab, above] {yes} (rb6);
\draw[arr] (b4.west) -- node[lab, above] {yes} ++(-0.45cm,0) |- ([yshift=-0.12cm]b1.west);
\draw[arr] (b6.west) -- node[lab, above] {no} ++(-0.85cm,0) |- ([yshift=0.12cm]b1.west);
\node[font=\footnotesize, above=0.25cm of b1] {(b) Simplex rounds and complete search};
\end{tikzpicture}
\caption{The program for the draws that are close to the boundary. Rectangles are steps, diamonds are tests, and rounded boxes are verdicts. (a) The warm start collects cuts with a least-squares fit, and each interior-point round solves the linear program for the gauge on the current cuts. (b) The crossover gives a basis of $d$ cuts, and each simplex round solves the linear program accurately. The sampler follows a limited number of paths of the pruned search, and the complete search is the search with the integer quadratic form. The verdict Inside~(R) has rational weights that are checked with the exact primal bound, and Inside~(I) has the lower bound of the simplex solution, computed in integer arithmetic. The verdict Outside requires an upper bound for the gauge below one, from a hypermetric inequality or from a complete search. In the interior-point rounds the program also reports a draw inside when the lower bound of the linear program, computed in floating point, exceeds $1+10^{-11}$, and this exit is not shown.}\label{fig:flow}
\end{figure}

\paragraph{Draws close to the boundary.} For $n\geq60$ some draws are left open by the tests above, because the gauge is very close to one. These draws are settled by a second program, whose steps are shown in Figure~\ref{fig:flow}. It solves the linear program for the gauge by column generation, first with an interior-point method and then with a simplex method, and it tests for a verdict after every solve. The lower bound of the interior-point rounds is computed in floating point, as was the lower bound of the simplex rounds in earlier versions of the program, and the program reports a draw inside when this bound exceeds $1+10^{-11}$. Such a verdict is not an exact certificate. The 25 draws whose verdict inside rested on a floating-point bound were run again with a version in which the verdict inside requires rational weights or the integer bound of the simplex solution. All 25 draws are inside, 3 with rational weights and 22 with the integer bound. The tests above left 540 of the $2{,}210{,}000$ draws with $n\geq60$ open, and the second program and its earlier versions settled all of them. Of these draws, 259 are in $\mathcal{K}_n$. The verdict rests on rational weights for 235 draws and on the integer bound for 24 draws. The other 281 draws are outside $\mathcal{K}_n$. For 30 of them a stored certificate gives an upper bound for the gauge below one, which we confirmed in rational arithmetic. This check takes the list of cuts from the complete search as given. For the other 251 draws the verdict is from earlier versions of the program, which stored no certificate, such that these verdicts were not checked again in rational arithmetic. The first of these versions evaluated the complete search in floating point with an allowance for rounding errors.

\paragraph{A comparison with an approximation.} We also determined whether uniform draws are in $\mathcal{K}_n$ in higher dimensions, with $40{,}000$ draws for $n=60$ and $100{,}000$ draws for each $n$ from 64 to 84. We compare the number of draws outside $\mathcal{K}_n$ with the approximation
$$
1-R_n\approx4\binom{n}{3}p_n+\Pr\left(n\log2+\tfrac{1}{2}\log\det C-\log d<h_n+\frac{3.26}{n}\right),
$$
where $h_n=\log2+\log\mathbb{E}[(\det C)^{1/2}]-d\log(1-n^{-1})-1$ and $C$ is uniformly distributed on $\mathcal{E}_n$. The first term is the upper bound for the probability of a violated triangle inequality in Theorem 2(ii) of the paper, where $p_n$ is defined. The second term is for the draws that do not violate a triangle inequality. It is based on a heuristic argument, in which the vectors $C^{-1/2}x$, for the sign vectors $x$, are approximated by Gaussian vectors. The constant $3.26$ is estimated by a logistic regression with the draws for $n=42$, 44, 45, 48, 52, and 56. The approximation was proposed by the AI system Astra 6.3 before the computations for $n\geq60$ were completed, but preliminary results were available for several of these dimensions.

For the 13 dimensions $n=60$, 64, 67 to 74, 76, 80, and 84, the approximation predicts about 823 draws outside $\mathcal{K}_n$ in total. The certificates show that the number is 831.
We do not claim that the approximation is valid for larger $n$. Theorem 6 of the paper gives $1-R_n=O(n^{-\alpha})$ for every $\alpha>0$, and the triangle inequalities give a lower bound of order $n^{5/2}(16/27)^{n/2}$. Whether violations of triangle inequalities account for asymptotically all of $1-R_n$ is an open question.

\paragraph{The two terms in the approximation.}
The second term in the approximation is asymptotically smaller than the first. This is a property of the approximation. Whether it also holds for the probability of being outside $\mathcal{K}_n$ while satisfying all the triangle inequalities remains open.

To see this, let $D=\det C$. The second term is $\Pr(D<\delta_n)$, where
$$
\delta_n=4^{1-n}d^2\{\mathbb{E}[D^{1/2}]\}^2(1-1/n)^{-2d}\exp(-2+6.52/n).
$$
Write $D=B_2V$, where $V=\prod_{j=3}^nB_j$ and the $B_j$ are independent with $B_j\sim\operatorname{Beta}(j/2,(n+1-j)/2)$, as follows by successive orthogonal projections in Lemma~1 of the paper. The Beta moments give
$$
\mathbb{E}[D^{1/2}]=\Gamma\left(\frac{n+1}{2}\right)
\left\{\frac{\Gamma((n+1)/2)}{\Gamma((n+2)/2)}\right\}^{n-1}.
$$
By Stirling's formula, $\{\mathbb{E}[D^{1/2}]\}^2\sim\pi n e^{-n-1/2}$ and $\delta_n\sim\pi e^{-3}n^5 4^{-n}$. Let $b=(n-1)/2$. Since $B_2\sim\operatorname{Beta}(1,b)$, for $n\geq3$ we have
$$
\Pr(D<\delta_n)=\mathbb{E}\{1-(1-\delta_n/V)_+^b\}
\leq b\delta_n\mathbb{E}[V^{-1}]
=\frac{(n-1)^{n-1}}{2(n-2)!}\delta_n.
$$
This bound is of order $n^{11/2}(e/4)^n$, and $e/4<\sqrt{16/27}$.

In fact, the upper bound is asymptotically exact. For $y\geq0$ and $b\geq1$,
$$
0\leq by-\{1-(1-y)_+^b\}\leq\min\{by,(by)^2/2\}\leq(by)^{5/4},
$$
where we use $(1-y)_+^b\leq e^{-by}$. The error divided by the upper bound is therefore at most
$$
(b\delta_n)^{1/4}\frac{\mathbb{E}[V^{-5/4}]}{\mathbb{E}[V^{-1}]}.
$$
For fixed $s\in\{1,5/4\}$, the Beta moments give
$$
\log\mathbb{E}[V^{-s}]
=s\sum_{j=3}^n\log\left(\frac{n+1}{j}\right)+O(\log n)
=sn+O(\log n),
$$
by $\log\Gamma(x-s)-\log\Gamma(x)=-s\log x+O(1/x)$. Thus the relative error tends to zero and
$$
\Pr(D<\delta_n)\sim\sqrt{\frac{\pi}{8}}e^{-4}n^{11/2}\left(\frac{e}{4}\right)^n.
$$

\paragraph{A function that is fitted to the volume ratio.} We have also fitted a function to the values of $R_n$. It is given by
$$
\exp(-\tau_n-\kappa_n),\qquad\tau_n=\frac{c_n}{1+\tfrac{1}{4}(n-5)e^{-0.148n}},\qquad\kappa_n=\frac{0.0806(n-4)^{2.114}}{\{1+e^{(n-21)/10.12}\}^3},
$$
where
$$
c_n=\frac{n^{3/2}(n-1)(n-2)}{\sqrt{2\pi}(n+\tfrac{3}{2})}\Bigl(\frac{16}{27}\Bigr)^{n/2},
$$
and $\kappa_n=0$ for $n\leq4$. The factor $\exp(-\tau_n)$ approximates the share of $\mathcal{E}_n$ that satisfies all triangle inequalities, and the factor $\exp(-\kappa_n)$ approximates the share of these matrices that are in $\mathcal{K}_n$. The second factor is one for $n\leq4$, where the triangle inequalities define $\mathcal{K}_n$. The form of the function is chosen to fit the values, and it is not derived. However, $c_n$ is asymptotically equivalent to the probability that a triangle inequality is violated; see Theorem 2(iii) of the paper. The constants in $\tau_n$ are fitted to simulated frequencies of this event for $5\leq n\leq40$, and those in $\kappa_n$ are fitted to the exact values, the estimates in Tables 2 and 3 of the paper, and the draws for $n\geq56$.

\begin{figure}[ht]
\centering
\includegraphics[width=\textwidth]{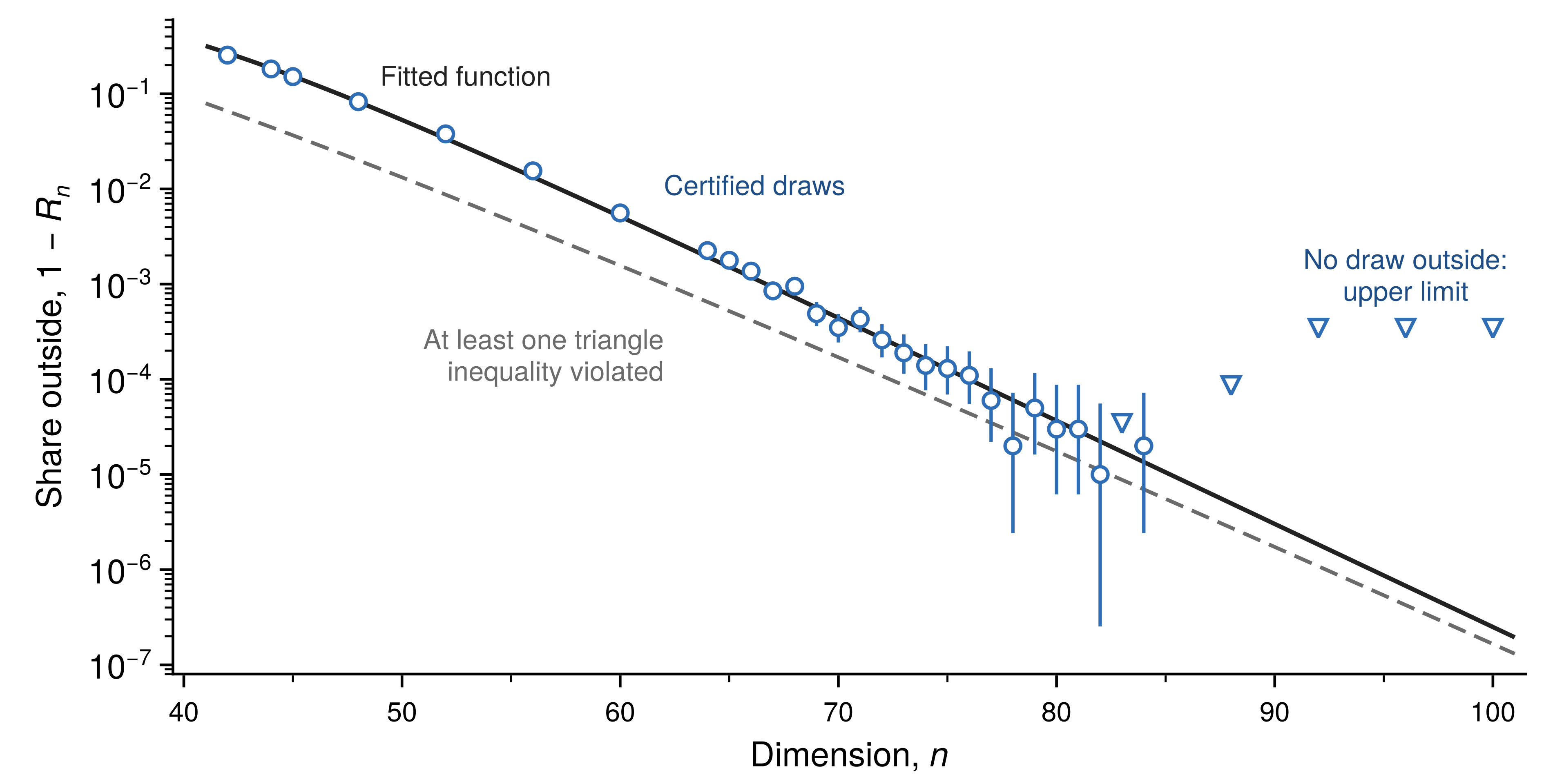}
\caption{The share of $\mathcal{E}_n$ that is not in $\mathcal{K}_n$, $1-R_n$, for $42\leq n\leq100$ on a logarithmic scale. The circles are the shares of the uniform draws that are not in $\mathcal{K}_n$, with Clopper--Pearson 95 percent confidence intervals. The triangles are the upper limits of these intervals for the dimensions where no draw is outside $\mathcal{K}_n$. The solid line is one minus the fitted function, $1-\exp(-\tau_n-\kappa_n)$, and the dashed line is $1-\exp(-\tau_n)$, which approximates the share of $\mathcal{E}_n$ that violates at least one triangle inequality.}\label{fig:outside}
\end{figure}

For $n\leq20$ the function differs by less than two percent from the exact values and the estimates in Table 2 of the paper. For $24\leq n\leq32$ the differences are less than two standard errors of the estimates, and for $36\leq n\leq60$ they are at most 2.3 percent. The function is less accurate for $1-R_n$, which is shown in Figure~\ref{fig:outside}. For the eight dimensions with $52\leq n\leq68$, it gives about 12 percent fewer draws outside $\mathcal{K}_n$ than the 1{,}478 that we found. For the 13 dimensions in the comparison above it gives about 779 draws, such that the approximation above is more accurate in these dimensions.

\section{Proof of Theorem 5}\label{sec:limitproof}

This section contains the proof of Theorem 5 of the paper, and the measure, the kernel bounds, and the bound for subsets with many columns that are also used in the proof of Theorem 6 in Section~\ref{sec:leanproof}. The measure, the expansion over subsets of columns, and the kernel bounds are from a proof that $R_n\rightarrow1$ whose key steps were discovered by the AI system Astra 6.3, with some assistance from Fable 5.2. The proof of Theorem 5, and the proofs of Lemmas~\ref{lem:gap} and~\ref{lem:first} and Proposition~\ref{prop:interchange}, were discovered by the AI system Opus 5.6 in a later review.

Throughout, $m=n+1$, $d=n(n-1)/2$, and interiors and volumes use the $d$ off-diagonal coordinates. We use $\|\cdot\|$ to denote the length of a vector and the operator norm of a matrix, and $C$ is always the correlation matrix. Constants, such as $c$ in a bound, do not depend on $n$, and they can be different in every formula. The bounds are asymptotic, and their constants are not calibrated for the dimensions of the computations in the paper.

\subsection{The measure}\label{sec:measure}

Let $U=(u_1,\ldots,u_n)$ have independent columns that are uniformly distributed on the unit sphere $S^{m-1}$, and let $C=U^\prime U$. The density of $C$ is proportional to $(\det C)^{(m-n-1)/2}$, which is constant because $m=n+1$, such that $C$ is uniformly distributed on $\mathcal{E}_n$; see Lemma~1 of the paper, \citet[theorem~5.1.3]{Muirhead:1982}, and \citet{Hansen:CorrelationMatrix}. The columns are linearly independent almost surely.

Let $\gamma_m$ be the standard Gaussian measure on $\mathbb{R}^m$, let $\phi$ be the standard normal density, and define
$$
z(g)=\frac{\|g\|^2-m}{\sqrt{m}},\qquad f(y)=\frac{\delta_1(y)+\delta_{-1}(y)}{2\phi(1)},\qquad b_m(z(g))=\mathbb{E}_uf(u^\prime g),
$$
where $u$ is uniformly distributed on $S^{m-1}$, and $\delta_{\pm1}$ denote integration against point masses. For fixed $g$, the expectation is the density of $u^\prime g$ at one divided by $\phi(1)$, and it depends on $g$ only through $\|g\|$.

Let $w$ be a nonnegative, bounded, and measurable function that is zero outside $[-2,2]$. It may depend on $m$, provided that it is bounded uniformly in $m$. Define
\begin{equation}
\mu_U(dg)=w(z(g))\prod_{i=1}^n\frac{f(u_i^\prime g)}{b_m(z(g))}\gamma_m(dg).\label{eq:measure}
\end{equation}
The ratios are needed only on the support of $w$, where $b_m$ is positive for large $m$. For a full-rank $m\times j$ matrix $V$ with Gram matrix $R=V^\prime V$ we use the convention
\begin{equation}
\int a(g)\prod_{i=1}^jf(v_i^\prime g)\gamma_m(dg)=2^{-j}\sum_{e\in\{-1,1\}^j}\frac{\phi_R(e)}{\phi(1)^j}\mathbb{E}\{a(g)\mid V^\prime g=e\},\label{eq:fiber}
\end{equation}
where $\phi_R$ is the centered Gaussian density with covariance $R$. Densities and conditional distributions are evaluated at prescribed values, and we always use their continuous versions. Given $V^\prime g=e$, the vector $g$ is distributed as $VR^{-1}e+(I_m-VR^{-1}V^\prime)\xi$ with $\xi$ standard Gaussian, and the projections of a uniform unit vector have the densities in Section~\ref{sec:kernel2}. Functions with the factor $w(z(g))$ are zero where this factor is zero. This follows by orthogonal decomposition, and the conditional Gaussian distribution is supported on the indicated affine space. In (\ref{eq:measure}) these spaces are lines, and the squared norm on such a line is $x^\prime C^{-1}x+v^2$ with $v\sim N(0,1)$. Thus the measure puts its mass on the cuts in the definition of $\mathcal{K}_n^\ast(C)$. Its total mass need not be one.

Write $Y(g)=gg^\prime-I_m$ and $d_i(g)=f(u_i^\prime g)/b_m(z(g))-1$. For integers $p\geq0$, with $Y^{\otimes0}=1$, define the tensors
$$
T_{p,j}=\sum_{J\subseteq[n],|J|=j}\int Y(g)^{\otimes p}w(z(g))\prod_{i\in J}d_i(g)\gamma_m(dg).
$$
For a symmetric $m\times m$ matrix $H$, the contraction of $\sum_{j=0}^nT_{p,j}$ with $H^{\otimes p}$ is $\int(g^\prime Hg-\operatorname{tr}H)^p\mu_U(dg)$. Distinct subsets are orthogonal in mean square over $U$, because a column that is present in only one of two subsets contributes a centered factor. Section~\ref{sec:charts} justifies these integrations with singular constraints. The proofs have two parts. In Section~\ref{sec:large} we bound the sum of the tensors with $j>K$ in Frobenius norm, where $K$ is a cutoff, and the tensors with smaller $j$ are treated separately.

\subsection{The geometry of the columns}\label{sec:good}

Let $L=\log m$. We say that $U$ satisfies condition (G) if $\operatorname{rank}U=n$, $\|U\|\leq16$, and $\max_{i\neq l}|u_i^\prime u_l|\leq L/\sqrt{m}$. Section~\ref{sec:charts} shows that the probability that condition (G) does not hold is smaller than any fixed inverse power of $m$.

\subsection{The kernel for two vectors}\label{sec:kernel2}

Let $g$ and $h$ be independent standard Gaussian vectors in $\mathbb{R}^m$, let $z=z(g)$ and $z^\prime=z(h)$, and let $r=g^\prime h/(\|g\|\|h\|)$. Throughout, $|z|,|z^\prime|\leq2$. Define
$$
k(g,h)=\frac{\mathbb{E}_uf(u^\prime g)f(u^\prime h)}{b_m(z)b_m(z^\prime)}.
$$
We need two bounds, a fourth-order bound near $r=0$ and a strict gap away from zero.

\emph{Small overlaps.} For $q=1,2$, the density at $e\in\{-1,1\}^q$ of the projections of a uniform unit vector on columns with Gram matrix $mS_q$ is
$$
p_{m,q}(e,S_q)=\frac{\Gamma(m/2)(1-a/m)_+^{(m-q-2)/2}}{\Gamma((m-q)/2)(\pi m)^{q/2}\sqrt{\det S_q}},\qquad a=e^\prime S_q^{-1}e,
$$
where $S_1$ is a diagonal element of $S=m^{-1}(g,h)^\prime(g,h)$ and $S_2=S$. Expansion of the gamma ratio and the power gives, uniformly near the identity,
$$
\frac{p_{m,q}(e,S_q)}{\phi_{S_q}(e)}=1+\frac{P_q(a)}{m}+O(m^{-2}),\qquad P_q(a)=-\frac{q(q+2)}{4}+\frac{q+2}{2}a-\frac{a^2}{4}.
$$
In particular $b_m(z)=1+O(m^{-1})$ uniformly. Let $\delta=|r|+m^{-1/2}$. The Gaussian sign average for two coordinates differs from the product of the two sign averages for one coordinate by $O(\delta^4)$, because every term in the covariance expansion that involves both coordinates has at least four covariance factors. To see this, let $S_2=I_2+E$. The Gaussian density is obtained from the standard density by the operator $\exp(\tfrac{1}{2}\sum_{a,b}E_{ab}\partial_a\partial_b)$, such that each term is a product of elements of $E$ times the averages over the signs of $\operatorname{He}_{j_1}(e_1)$ and $\operatorname{He}_{j_2}(e_2)$, where $\operatorname{He}_j$ is the probabilists' Hermite polynomial of degree $j$ and $j_1+j_2$ is twice the number of factors. The averages are zero for odd $j_i$, and $\operatorname{He}_2(1)=\operatorname{He}_2(-1)=0$, such that $j_1,j_2\geq4$ in every term that involves both coordinates. The terms of order $1/m$ in the difference of the spherical averages are $O(\delta^2/m)$. To see this, note that $P_q(q)=q/2$, $P_q^\prime(q)=1$, and for $S_q=I+B$ the uniform sign average of $a-q$ is $-\operatorname{tr}B+O(\|B\|^2)$, whereas the Gaussian density averaged over the signs has no linear term. Thus the constant and linear parts cancel against the product of the marginals, and there are a radius $r_1>0$ and a constant $c_0$ such that
\begin{equation}
|k-1|\leq c_0(r^4+m^{-2}),\qquad|r|\leq r_1.\label{eq:small}
\end{equation}
The same constant is valid for every radius $r_0\leq r_1$. Thus $r_0$ can be chosen after $c_0$, as we do in Section~\ref{sec:large}.

\emph{Overlaps away from zero.} For every fixed $r_0\in(0,1]$ there is an $\eta>0$ such that, for all large $m$,
\begin{equation}
\sqrt{1-r^2}k(g,h)\leq1-\eta,\qquad r_0\leq|r|<1.\label{eq:large}
\end{equation}
To show this, let $v=|r|$, $a=1/\|g\|$, $b=1/\|h\|$, and
$$
d_{\mp}=\frac{a^2+b^2\mp2vab}{1-v^2},\qquad D_m=\frac{\Gamma((m-1)/2)^2}{\Gamma((m-2)/2)\Gamma(m/2)}.
$$
The density for two coordinates divided by the two densities for one coordinate gives the exact expression
\begin{equation}
\sqrt{1-v^2}k=\frac{D_m\{(1-d_-)_+^{(m-4)/2}+(1-d_+)_+^{(m-4)/2}\}}{2[(1-a^2)(1-b^2)]^{(m-3)/2}}.\label{eq:exactkernel}
\end{equation}

\begin{lemma}\label{lem:gap}
For $m\geq22$, $|z|,|z^\prime|\leq2$, and $v=|r|<1$,
$$
\sqrt{1-v^2}k(g,h)\leq\exp\left\{\frac{5}{\sqrt{m}}-\left(1-\frac{2}{\sqrt{m}}\right)\frac{v^2}{8}\right\}.
$$
In particular, (\ref{eq:large}) holds with $1-\eta=e^{-r_0^2/17}$ for $m\geq(80/r_0^2)^2$.
\end{lemma}

\noindent{}{\bf Proof of Lemma \ref{lem:gap}.} First, $D_m\leq1$ because $\log\Gamma$ is convex. Second, the identity
$$
d_\mp=\frac{(a+b)^2}{2(1\pm v)}+\frac{(a-b)^2}{2(1\mp v)}
$$
and $a,b\geq(m+2\sqrt{m})^{-1/2}$ give $d_\mp\geq2/\{(m+2\sqrt{m})(1\pm v)\}$. Let $\theta=1-2/\sqrt{m}$, which is equal to $(m-4)/(m+2\sqrt{m})$. Since $(1-x)_+^{(m-4)/2}\leq e^{-(m-4)x/2}$ for $x\geq0$, the expression in braces in (\ref{eq:exactkernel}) is at most $e^{-\theta/(1+v)}+e^{-\theta/(1-v)}$. Third, $a^2$ and $b^2$ are at most $(m-2\sqrt{m})^{-1}$, such that
$$
\{(1-a^2)(1-b^2)\}^{-(m-3)/2}\leq\exp\left(\frac{m-3}{m-2\sqrt{m}-1}\right)\leq e^{1+3/\sqrt{m}},
$$
where the last inequality is equivalent to $m-4\sqrt{m}-3\geq0$, which holds for $m\geq22$. Let
$$
F(v)=\tfrac{1}{2}e^{1-1/(1+v)}+\tfrac{1}{2}e^{1-1/(1-v)}.
$$
The function $x\mapsto x^\theta$ is concave, such that $\tfrac{1}{2}(x^\theta+y^\theta)\leq\{\tfrac{1}{2}(x+y)\}^\theta$ for $x,y\geq0$. With $x=e^{-1/(1+v)}$ and $y=e^{-1/(1-v)}$ we have $\tfrac{1}{2}(x+y)=e^{-1}F(v)$, and therefore
$$
\sqrt{1-v^2}k(g,h)\leq e^{1+3/\sqrt{m}}\{e^{-1}F(v)\}^\theta=e^{5/\sqrt{m}}F(v)^\theta.
$$

It remains to show that $F(v)\leq e^{-v^2/8}$. For $y>0$ let $\psi(y)=\log y-1+1/y=\int_1^y(t-1)t^{-2}dt$, such that $e^{1-1/y}=ye^{-\psi(y)}$. For $0\leq v<1$ we have
$$
\psi(1+v)=\int_0^v\frac{t}{(1+t)^2}dt\geq\frac{v^2}{8}\qquad\text{and}\qquad\psi(1-v)=\int_0^v\frac{t}{(1-t)^2}dt\geq\frac{v^2}{2}.
$$
Hence
$$
F(v)=\tfrac{1}{2}(1+v)e^{-\psi(1+v)}+\tfrac{1}{2}(1-v)e^{-\psi(1-v)}\leq\tfrac{1}{2}\{(1+v)+(1-v)\}e^{-v^2/8}=e^{-v^2/8}.
$$
Finally, if $\sqrt{m}\geq80/r_0^2$ and $v\geq r_0$, then $5/\sqrt{m}\leq v^2/16$ and $2/\sqrt{m}\leq1/40$, and the exponent in the lemma is at most $v^2/16-(39/40)v^2/8<-v^2/17$.\hfill$\square$

\medskip
The dimension from which (\ref{eq:large}) holds depends on $r_0$. For instance, at $m=41$, $z=-2$, $z^\prime=2$, and $v=0.05$, (\ref{eq:exactkernel}) equals $1.000278686$.

\emph{Integrability at both ends.} When $k>0$, flip the second vector such that the angle is acute. The difference of the absolute projections on a feasible unit column gives $|\|g\|^{-1}-\|h\|^{-1}|\leq\sqrt{2(1-v)}$. Differentiation of $(m+z\sqrt{m})^{-1/2}$ on the window gives
$$
|z-z^\prime|\leq2\sqrt{2}m(1+2/\sqrt{m})^{3/2}\sqrt{1-v}\leq5m\sqrt{1-v}.
$$
The density of $z$ is bounded by $1/\sqrt{4\pi(1-2/m)}<0.3$ for $m\geq41$, by evaluating the chi-square density at its mode and applying Stirling's lower bound. The two radii therefore supply a factor of at most $\min(1,3m\sqrt{1-v})$. On one end its integral against $(1-v^2)^{-1}dv$ is at most $2+2\log(3m)$, by splitting at $1-v=1/(9m^2)$. This argument also gives finiteness without a strict gap for each fixed $m\geq41$, because the right-hand side of (\ref{eq:exactkernel}) is bounded for fixed $m$.

\subsection{Subsets with many columns}\label{sec:large}

Given $g$ and $h$, a shared centered column contributes $k-1$, and a column that occurs only once contributes zero. This follows from Proposition~\ref{prop:interchange}, applied to the terms that are obtained when the products of the $d_i$ are expanded. The computation is made with tensors, such that the bounds apply to all test matrices in Section~\ref{sec:leanproof} simultaneously.

The order of the steps matters. Since $m=n+1$, a term in which all $n$ columns have constraints on both vectors has the factor $(1-r^2)^{(m-3)/2}(1-r^2)^{-n/2}=(1-r^2)^{-1}$, such that a bound that only uses $r$ is not integrable. The integral is finite because $k(g,h)=0$ unless the lengths of the two vectors almost agree, which is the bound for the two ends in Section~\ref{sec:kernel2}. Each expanded term is therefore absolutely integrable, and the terms can be combined afterwards. Proposition~\ref{prop:interchange} is stated for nonnegative functions. The function $L(g,h)^p$ below changes sign when $p$ is odd, and in this case the proposition is applied to its positive part and to its negative part.

For all fixed integers $K\geq0$ and $p\geq0$,
\begin{equation}
\mathbb{E}_U\left\|\sum_{j>K}T_{p,j}\right\|_F^2=O(m^{p-K-1}).\label{eq:tail}
\end{equation}
The proof only uses that the weight $w$ is measurable, bounded, and zero outside $[-2,2]$, and the constant depends on $w$ only through its upper bound. In the double integral for the squared norm only identical subsets remain, and each common index contributes $k-1$. Therefore the left-hand side of (\ref{eq:tail}) is
$$
\mathbb{E}_{g,h}\left[w(z)w(z^\prime)L(g,h)^p\sum_{j>K}\binom{n}{j}(k-1)^j\right],\qquad L(g,h)=(g^\prime h)^2-\|g\|^2-\|h\|^2+m.
$$
On the window, $|L|\leq cm(1+mr^2)$, and the conditional density of $r$ given the radii is $c_m(1-r^2)^{(m-3)/2}$ with $c_m=O(\sqrt{m})$.

For $|r|\leq r_0$, bound the absolute binomial tail by $(n|k-1|)^{K+1}\exp(n|k-1|)$. With $y=\sqrt{m}r$, (\ref{eq:small}) gives $n|k-1|\leq c_0(1+y^4)/m$. Choose $r_0\leq r_1$ such that $c_0r_0^2<1/8$. The integral over the angle is then bounded by a constant times
$$
m^{p-K-1}\int_{\mathbb{R}}(1+y^2)^p(1+y^4)^{K+1}e^{-y^2/4}dy.
$$
For $|r|\geq r_0$, write the binomial tail as $k^n-\sum_{j=0}^K\binom{n}{j}(k-1)^j$. The terms of fixed degree have exponentially small integrals by (\ref{eq:large}) and the density of the angle. The density times $k^n$ is at most $c\sqrt{m}(1-\eta)^n(1-r^2)^{-1}\mathbf{1}\{k>0\}$, since $m=n+1$. The integral of the singular factor together with the feasibility indicator is at most $4+4\log(3m)$, by the bound for the two ends in Section~\ref{sec:kernel2}. This is exponentially negligible after multiplication by the polynomial bound for $L(g,h)^p$ and the bounded radial weights, which proves (\ref{eq:tail}).

\subsection{The first moment and the proof of Theorem 5}\label{sec:open}

The subsets with at most one column can be evaluated exactly for the first moment. In this section $w$ is any nonnegative, bounded, and measurable function that is zero outside $[-2,2]$, and $\mu_U$ and $T_{p,j}$ are defined with this weight.

\begin{lemma}\label{lem:first}
Let $m\geq6$, $n=m-1$, and $\kappa=m^{-1/2}\mathbb{E}[z(g)w(z(g))]$ with $g\sim\gamma_m$. For all unit vectors $u_1,\ldots,u_n$,
$$
T_{0,1}=0\qquad\text{and}\qquad T_{1,0}+T_{1,1}=2\kappa I_m-\frac{\kappa m}{m-1}UU^\prime.
$$
\end{lemma}

\noindent{}{\bf Proof of Lemma \ref{lem:first}.} By rotational invariance, the integral of $w(z(g))f(u^\prime g)/b_m(z(g))$ with respect to $\gamma_m$ does not depend on the unit vector $u$. It is therefore equal to its average over $u$, which is $\mathbb{E}w(z(g))$, and this gives $T_{0,1}=0$. By the same invariance there are scalars $\alpha$ and $\beta$ such that
$$
\int Y(g)w(z(g))\frac{f(u^\prime g)}{b_m(z(g))}\gamma_m(dg)=\alpha uu^\prime+\beta I_m
$$
for every unit vector $u$. The average over $u$ is $T_{1,0}=\kappa I_m$, such that $\alpha/m+\beta=\kappa$. The quadratic form in $u$ is zero, because $(u^\prime g)^2=1$ on the support, such that $\alpha+\beta=0$. Hence $\beta=-\alpha=\kappa m/(m-1)$, and summation of $\alpha u_iu_i^\prime+(\beta-\kappa)I_m$ over the $n=m-1$ columns gives the result.\hfill$\square$

\medskip
\noindent{}{\bf Proof of Theorem 5.} Let $w=w_m$ be constant on $[-2,0]$ and constant on $(0,2]$, with the two constants determined by $\mathbb{E}w_m(z(g))=1$ and $\mathbb{E}[z(g)w_m(z(g))]=0$. The two constants converge to positive numbers, because $z(g)$ converges in distribution to $N(0,2)$, such that $w_m$ is nonnegative and bounded uniformly in $m$ for large $m$. Since $\kappa=0$, Lemma~\ref{lem:first} gives
$$
M_U=\int Y(g)\mu_U(dg)=\sum_{j\geq2}T_{1,j}\qquad\text{and}\qquad\mu_U(\mathbb{R}^m)=1+\sum_{j\geq2}T_{0,j},
$$
and (\ref{eq:tail}) with $K=1$ gives $\mathbb{E}\|M_U\|_F^2=O(m^{-1})$ and $\mathbb{E}\{\mu_U(\mathbb{R}^m)-1\}^2=O(m^{-2})$.

On the support of $\mu_U$ the vector $x=U^\prime g$ is a sign vector, and $xx^\prime-C=U^\prime Y(g)U$. If $\mu_U(\mathbb{R}^m)>0$, the matrix $S=\int xx^\prime\mu_U(dg)/\mu_U(\mathbb{R}^m)$ is therefore in $\mathcal{K}_n$. If $\mu_U(\mathbb{R}^m)=0$, which has a probability that tends to zero, we set $S=I_n$. In the first case,
$$
\|S-C\|_F=\frac{\|U^\prime M_UU\|_F}{\mu_U(\mathbb{R}^m)}\leq\frac{\|U\|^2\|M_U\|_F}{\mu_U(\mathbb{R}^m)}.
$$
Since $\|U\|\leq16$ with probability tending to one, by Section~\ref{sec:charts}, we have $\|S-C\|_F=O_p(n^{-1/2})$, which is the first statement. In particular, there is a constant $c_1$ such that $\|S-C\|_F\leq c_1n^{-1/2}$ with probability at least $\tfrac{3}{4}$ for all large $n$.

Next, $I_n+A\in\mathcal{K}_n$ for every symmetric $A$ with zero diagonal and $\|A\|_F\leq2/\pi$. To see this, let $X$ be the matrix with unit diagonal and $X_{ij}=\sin(\tfrac{\pi}{2}A_{ij})$ for $i\neq j$. Then $\|X-I_n\|_F\leq\tfrac{\pi}{2}\|A\|_F\leq1$, such that $X\in\mathcal{E}_n$, and $I_n+A$ is the image of $X$ under the arcsine map, which is in $\mathcal{K}_n$; see Section 3 of the paper.

Let $\mathcal{K}_n^\circ=\{X-I_n:X\in\mathcal{K}_n\}$, which is convex and contains zero. If $\|S-C\|_F\leq c_1n^{-1/2}$, then with $\varepsilon_n=\tfrac{\pi}{2}c_1n^{-1/2}$ we have
$$
C-I_n=(S-I_n)+(C-S)\in\mathcal{K}_n^\circ+\varepsilon_n\mathcal{K}_n^\circ=(1+\varepsilon_n)\mathcal{K}_n^\circ.
$$
The probability of this is at least $\tfrac{3}{4}$ for all large $n$. Since $C$ is uniformly distributed on $\mathcal{E}_n$, the volume of $(1+\varepsilon_n)\mathcal{K}_n^\circ$ is at least $\tfrac{3}{4}\operatorname{Vol}(\mathcal{E}_n)$. This volume is $(1+\varepsilon_n)^d\operatorname{Vol}(\mathcal{K}_n)$, which proves the second statement with $c=\tfrac{\pi}{2}c_1$. The third statement follows by taking logarithms.\hfill$\square$

\medskip
\emph{Verification in Lean.} The limit in the third statement of Theorem 5 has been verified in Lean 4 with Mathlib, with a weaker rate. The theorem in Lean states that, for all $n\geq10^8$,
$$
\operatorname{Vol}(\mathcal{K}_n)\geq\tfrac{3}{4}(1+6\cdot10^5n^{-1/4})^{-d}\operatorname{Vol}(\mathcal{E}_n),
$$
and that $d^{-1}\log(1/R_n)\rightarrow0$. The proof in Lean has the same structure as the proof above, with four differences. It uses the fourth moment of $C-I_n$ in place of the bound for $\|U\|$, which gives the rate $n^{-1/4}$ in place of $n^{-1/2}$, it uses the ball of radius $1/8$ in place of $2/\pi$, it uses a different weight $w_m$ that also satisfies $\mathbb{E}[z(g)w_m(z(g))]=0$, and it derives a bound of the form (\ref{eq:small}) from the exact expression (\ref{eq:exactkernel}) and not from an expansion in Hermite polynomials. No external result is assumed, and the statements only use the definitions of $\mathcal{E}_n$, $\mathcal{K}_n$, and the Lebesgue measure. The first statement of Theorem 5 and the rate $n^{-1/2}$ have not been verified in Lean. The verification of Theorem 6 is described in Section~\ref{sec:leanstatus}.

The bound $\|S-C\|_F=O_p(n^{-1/2})$ alone does not give membership. To see the difference in scales, let $v$ be a unit eigenvector for $\lambda=\lambda_{\min}(C)$ and let $A$ be $vv^\prime$ with the diagonal set to zero. The Frobenius distance within the unit-diagonal affine space from $C$ to the hyperplane $v^\prime Xv=0$ is $\lambda/\|A\|_F$. We have
$$
\|A\|_F^2=1-\sum_i v_i^4\geq1-\max_i v_i^2
\geq(1-\lambda)/\|C\|,
$$
where the last inequality follows from $1=C_{ii}\leq\lambda v_i^2+\|C\|(1-v_i^2)$. Since $\|C\|=O_p(1)$ and $\lambda=O_p(n^{-2})$, the radius of any ball about $C$ contained in $\mathcal{E}_n$, and hence of any such ball contained in $\mathcal{K}_n$, is at most $O_p(n^{-2})$. The proof of Theorem 6 therefore also uses higher moments.

\subsection{Technical details}\label{sec:charts}

\emph{Condition (G).} The projection density for one coordinate in Section~\ref{sec:kernel2} gives $\Pr(\sqrt{m}|u_i^\prime u_l|>t)\leq ce^{-t^2/c}$ for $i\neq l$ and $t\geq0$, and by a union bound the bound on the inner products in condition (G) holds except on an event of probability at most $cm^2e^{-L^2/c}$. For the operator norm, write $U$ as a standard Gaussian matrix $X$ with normalized columns. The smallest column length before normalization exceeds $\sqrt{m}/2$ except with exponentially small probability, by a chi-square bound. With $1/4$-nets of both unit spheres, of sizes at most $9^m$ and $9^n$, the largest bilinear form on the two nets is at least $\|X\|/2$, so that $\Pr(\|X\|>8\sqrt{m})\leq2\cdot9^{m+n}e^{-8m}$. Together with full column rank almost surely, these bounds give the probability bound for condition (G).

\emph{Interchange of the integrations at prescribed signs.} Let $U$ have $n\leq m-1$ independent columns that are uniformly distributed on $S^{m-1}$, and let $I_1,I_2\subseteq[n]$. We write $U_1$ and $U_2$ for the matrices with the columns in $I_1$ and $I_2$, and $C_1=U_1^\prime U_1$ and $C_2=U_2^\prime U_2$. Let $p_g$ be the density of $u^\prime g$ and let $p_{g,h}$ be the density of $(u^\prime g,u^\prime h)$ for a uniform unit vector $u$. For a measurable $F(g,h)\geq0$ and vectors of levels $s\in\mathbb{R}^{I_1}$ and $\tilde{s}\in\mathbb{R}^{I_2}$ we define
\begin{align*}
\Psi_1(s,\tilde{s})&=\mathbb{E}_U\left[\phi_{C_1}(s)\phi_{C_2}(\tilde{s})\mathbb{E}\{F(g,h)\mid U,U_1^\prime g=s,U_2^\prime h=\tilde{s}\}\right],\\
\Psi_2(s,\tilde{s})&=\iint F(g,h)\prod_{i\in I_1\cap I_2}p_{g,h}(s_i,\tilde{s}_i)\prod_{i\in I_1\setminus I_2}p_g(s_i)\prod_{i\in I_2\setminus I_1}p_h(\tilde{s}_i)\gamma_m(dg)\gamma_m(dh).
\end{align*}

\begin{proposition}\label{prop:interchange}
Let $m\geq5$. If all elements of $s$ and $\tilde{s}$ are $1$ or $-1$, then $\Psi_1(s,\tilde{s})=\Psi_2(s,\tilde{s})$.
\end{proposition}

The average over the signs $s$ and $\tilde{s}$, with the constants from $f$ and the convention (\ref{eq:fiber}), gives the interchange that is used in Section~\ref{sec:large}. This identity, with the average over the signs, has also been verified in Lean, with a proof that adds one column at a time. The proposition is the stronger statement for each pair of sign vectors.

\medskip
\noindent{}{\bf Proof of Proposition \ref{prop:interchange}.} Let $O$ be the open set of pairs $(g,h)$ that are linearly independent. For fixed levels that are signs, both sides are integrals of $F$ with respect to a measure on $\mathbb{R}^m\times\mathbb{R}^m$. The complement of $O$ has measure zero for $\Psi_2$. It has measure zero for $\Psi_1$, because $U$ has rank $n$ almost surely, and given $U$ the vector $h$ has a Gaussian density on an affine space of dimension at least one. If $I_2$ is not empty, this space does not contain zero and has at most one point in common with the line through $g$, and if $I_2$ is empty, the space is $\mathbb{R}^m$. It is therefore sufficient to consider a continuous $F$ with compact support in $O$, provided that both sides are finite for such functions, which we show below.

For every bounded and measurable $\chi\geq0$, Tonelli's theorem shows that $\iint\chi\Psi_1dsd\tilde{s}$ and $\iint\chi\Psi_2dsd\tilde{s}$ are both equal to $\mathbb{E}[F(g,h)\chi(U_1^\prime g,U_2^\prime h)]$. Hence $\Psi_1=\Psi_2$ almost everywhere, and it is sufficient to show that both functions are finite and continuous on the set $\mathcal{N}$ where all levels have absolute value in $(\tfrac{1}{2},2)$. For $\Psi_2$ this follows by bounded convergence, because on the support of $F$ the densities $p_g$, $p_h$, and $p_{g,h}$ are bounded and continuous in the levels. For $p_{g,h}$ this requires $m\geq5$, since the exponent in the density is $(m-4)/2$.

For $\Psi_1$ the integrand is continuous in the levels for every $U$ of rank $n$. Let $M$ be such that $F(g,h)=0$ if $\|g\|^2>M$ or $\|h\|^2>M$. Then the integrand is at most a constant times
$$
X=(\det C_1)^{-1/2}(\det C_2)^{-1/2}\mathbf{1}\{s^\prime C_1^{-1}s\leq M,\tilde{s}^\prime C_2^{-1}\tilde{s}\leq M\},
$$
and by uniform integrability it is sufficient to show that $\mathbb{E}_UX^{5/4}$ is bounded on $\mathcal{N}$. The determinant of the Gram matrix of $k$ columns is the product of independent variables with the distributions $\operatorname{Beta}((m-l)/2,l/2)$, $1\leq l\leq k-1$, and the reciprocal of such a variable has a finite moment of order $a$ if $a<(m-l)/2$. There are three cases.

First, if $I_1$ and $I_2$ have at most $m-2$ elements each, all first parameters are at least $3/2$, and the Cauchy--Schwarz inequality gives the bound, because $5/4<3/2$.

Second, let $n=m-1$ and let exactly one of the sets, say $I_1$, be equal to $[n]$. We may assume that $n\notin I_2$. Let $\Delta_0$ be the determinant of the Gram matrix of the first $n-1$ columns, and let $\delta$ be the squared length of the projection of $u_n$ on the orthogonal complement of these columns. Then $\det C_1=\delta\Delta_0$ and $\det C_2\geq\Delta_0$, such that $X^{5/4}\leq\delta^{-5/8}\Delta_0^{-5/4}$. The variables $\delta$ and $\Delta_0$ are independent, the first parameter for $\delta$ is one, and those for $\Delta_0$ are at least $3/2$, which gives the bound.

Third, let $n=m-1$ and $I_1=I_2=[n]$. Let $g_0$ be the vector in the span of $u_1,\ldots,u_{n-1}$ with $u_i^\prime g_0=s_i$ for $i<n$. Then $s^\prime C^{-1}s=\|g_0\|^2+(s_n-u_n^\prime g_0)^2/\delta$, such that
$$
X\leq\frac{1}{\delta\Delta_0}\mathbf{1}\left\{\tfrac{1}{2}\leq\|g_0\|\leq\sqrt{M},\quad|s_n-u_n^\prime g_0|\leq\sqrt{M\delta}\right\},
$$
where the lower bound for $\|g_0\|$ follows from $|s_1|>\tfrac{1}{2}$. Given $\delta$ and the first $n-1$ columns, $u_n^\prime g_0$ is distributed as $\sqrt{1-\delta}\|g_0\|\omega$, where $\omega$ is a coordinate of a uniform unit vector in $\mathbb{R}^{m-2}$. The density of $\omega$ is bounded for $m\geq5$. For $\delta\leq\tfrac{1}{2}$ the conditional probability of the event is therefore at most a constant times $\sqrt{\delta}$, uniformly on $\mathcal{N}$. Thus $\mathbb{E}_UX^{5/4}$ is at most a constant times $\{1+\mathbb{E}\delta^{-3/4}\}\mathbb{E}\Delta_0^{-5/4}$, which is finite.\hfill$\square$

\medskip
On the window all polynomial multipliers for fixed $m$ are bounded. Each unsigned term after integration over the columns contains only powers $k^l$ with $l\leq n$ and bounded factors, and $k^l\leq1+k^n$, so the bound for the two ends in Section~\ref{sec:kernel2} gives absolute integrability. Hence the finite signed expansions and the identity for the mean square are legitimate.

\section{Proof of Theorem 6}\label{sec:leanproof}

This section contains the proof of Theorem 6 of the paper. It uses the measure, the kernel, the bound (\ref{eq:tail}), and the first moment from Section~\ref{sec:limitproof}. All statements in Theorem 6 have been verified in Lean; see Section~\ref{sec:leanstatus}.

The proof uses three moments. The first moment is of order $m^{-1/2}$, the second moment is bounded from below by a positive constant, and the eighth moment is at most of order $m^{5/2}$, up to small powers of $m$. The main step is a bound for the second moment that is uniform in the test matrix. It is obtained from an exact calculation for one and two columns at a fixed length of $g$. The probability of an exception is smaller than any fixed inverse power of $m$, because the elements of the relevant tensors are close to polynomials in independent normal variables, for which all moments are controlled by the second moment.

Key steps of the first proof of Theorem 6 were discovered by the AI system Astra 6.3, with some assistance from Fable 5.2. That proof used a Fourier representation of the subsets with few columns. The shorter proof in this section builds on the first proof. The argument with test matrices and three moments, and the argument with polynomials in normal variables, were discovered by the AI system Opus 5.6. The plan to obtain the rate from subsets with a fixed number of columns, without the Fourier representation, is by Astra 6.3.

\subsection{Test matrices and three moments}\label{sec:three}

Let $w=w_m$ be the weight in the proof of Theorem 5, for which $\mathbb{E}[z(g)w_m(z(g))]=0$ and $\mathbb{E}w_m(z(g))=1$. Let $\mu_U$, $T_{p,j}$, and $M_U=\int Y(g)\mu_U(dg)$ be defined with this weight.

We call a symmetric $m\times m$ matrix $\bar{H}$ a test matrix if $\|\bar{H}\|_F=1$ and
\begin{equation}
u_i^\prime\bar{H}u_i=\operatorname{tr}(\bar{H})/m,\qquad1\leq i\leq n,\label{eq:tracetest}
\end{equation}
For a test matrix let $\beta=\operatorname{tr}(\bar{H})/\sqrt{m}$, $H=\bar{H}-\beta I_m/\sqrt{m}$, and $Q(g)=g^\prime\bar{H}g-\operatorname{tr}\bar{H}$. Then
\begin{equation}
\operatorname{tr}H=0,\qquad u_i^\prime Hu_i=0,\qquad\|H\|_F^2+\beta^2=1,\qquad Q(g)=g^\prime Hg+\beta z(g).\label{eq:decomp}
\end{equation}
Suppose that $U$ has rank $n$ and that $C=U^\prime U$ is not in the interior of $\mathcal{K}_n^\ast(C)$. Then there is a nonzero symmetric matrix $A$ with zero diagonal such that $x^\prime Ax-\operatorname{tr}(AC)\leq0$ for all $x\in\{-1,1\}^n$ with $x^\prime C^{-1}x\leq m+2\sqrt{m}$. Let $\varkappa I_m+\sum_ic_iu_iu_i^\prime$ be the orthogonal projection of $UAU^\prime$ on the span of $I_m,u_1u_1^\prime,\ldots,u_nu_n^\prime$, and let $R=UAU^\prime-\sum_ic_iu_iu_i^\prime$. Since $R-\varkappa I_m$ is orthogonal to these matrices, $\operatorname{tr}R=\varkappa m$ and $u_i^\prime Ru_i=\varkappa$ for all $i$. We have $R\neq0$, because $U$ has rank $n$ and $A$ is not a diagonal matrix. Thus $\bar{H}=R/\|R\|_F$ is a test matrix. On the support of $\mu_U$ we have $(u_i^\prime g)^2=1$ and $x=U^\prime g$ satisfies $x^\prime C^{-1}x\leq\|g\|^2\leq m+2\sqrt{m}$, and therefore
$$
\|R\|_FQ(g)=g^\prime Rg-\operatorname{tr}R=x^\prime Ax-\operatorname{tr}(AC)\leq0.
$$
It follows that $\int|Q|d\mu_U=-\int Qd\mu_U=-\operatorname{tr}(\bar{H}M_U)\leq\|M_U\|_F$, and H\"{o}lder's inequality with the exponents $7/6$ and $7$ for $|Q|^{6/7}|Q|^{8/7}$ gives
\begin{equation}
\left(\int Q^2d\mu_U\right)^7\leq\left(\int|Q|d\mu_U\right)^6\int Q^8d\mu_U\leq\|M_U\|_F^6\int Q^8d\mu_U.\label{eq:holder}
\end{equation}
We show that, except on an event with a small probability, the last expression in (\ref{eq:holder}) is smaller than the first for all test matrices, which is a contradiction.

\subsection{One and two columns at a fixed length}\label{sec:fixedlength}

For $y\geq0$ and integers $\nu\geq1$ let $\eta_1(y,\nu)=y/\nu$ and $\eta_2(y,\nu)=y^2/\{\nu(\nu+2)\}$. Let $q_m$ be the density of $\|g\|^2$ for $g\sim\gamma_m$. Let $x>4$, and let $u$ and $v$ be unit vectors with $\rho=u^\prime v$ and $|\rho|\leq\tfrac{1}{2}$. For $s\in\{-1,1\}$ let
$$
\theta_s=\frac{1}{1+\rho s},\qquad\kappa_s=\frac{D_m}{\sqrt{1-\rho^2}}\left(1-\frac{2\theta_s}{x}\right)^{(m-4)/2}\left(1-\frac{1}{x}\right)^{-(m-3)},
$$
with $D_m$ from Section~\ref{sec:kernel2}. For a function $F$ on the sphere $\{g:\|g\|^2=x\}$, let $\mathbb{A}[F]$ be its average over the sphere, let $\mathbb{A}^u[F]$ be its average over the part of the sphere with $u^\prime g\in\{-1,1\}$, and let $\mathbb{A}^{u,v,s}[F]$ be its average over the part with $u^\prime g\in\{-1,1\}$ and $v^\prime g=su^\prime g$. These parts consist of two spheres of lower dimension, which have equal weights. For numbers $c_1$ and $c_{-1}$ let $\mathbb{K}[c_s]=\tfrac{1}{2}(\kappa_1c_1+\kappa_{-1}c_{-1})$, and let
$$
\mathbb{A}^{u,v}[F]=\mathbb{K}[\mathbb{A}^{u,v,s}[F]],\qquad k=\mathbb{K}[1],\qquad\ell=\mathbb{K}[s].
$$
By (\ref{eq:exactkernel}), $k$ is the kernel $k(g,h)$ for two vectors with $\|g\|^2=\|h\|^2=x$ and $g^\prime h=\rho x$.

\begin{lemma}\label{lem:length}
Let $m\geq16$, and let $F$ be a bounded and measurable function that is zero for $|z(g)|>2$. With the averages set to zero for $|x-m|>2\sqrt{m}$,
\begin{align*}
\int F(g)\gamma_m(dg)&=\int_0^\infty\mathbb{A}[F]q_m(x)dx,\\
\int F(g)\frac{f(u^\prime g)}{b_m(z(g))}\gamma_m(dg)&=\int_0^\infty\mathbb{A}^u[F]q_m(x)dx,\\
\int F(g)\frac{f(u^\prime g)f(v^\prime g)}{b_m(z(g))^2}\gamma_m(dg)&=\int_0^\infty\mathbb{A}^{u,v}[F]q_m(x)dx.
\end{align*}
\end{lemma}

\noindent{}{\bf Proof of Lemma \ref{lem:length}.} The first identity holds because $\|g\|$ and $g/\|g\|$ are independent. For the third identity, (\ref{eq:fiber}) shows that the left-hand side is a sum over $e\in\{-1,1\}^2$, where the term for $e$ has the weight $\tfrac{1}{4}(1-\rho^2)^{-1/2}e^{1-\theta_s}$ with $s=e_1e_2$, and $g=g_e+\zeta$. Here $g_e$ is in the span of $u$ and $v$ with $\|g_e\|^2=2\theta_s$, and $\zeta$ is standard Gaussian on the orthogonal complement. The density of $\|g\|^2$ is $q_{m-2}(x-2\theta_s)$, and it is sufficient to show that
$$
\frac{e^{1-\theta_s}q_{m-2}(x-2\theta_s)}{\sqrt{1-\rho^2}b_m(z)^2}=\kappa_sq_m(x),\qquad x=m+z\sqrt{m}.
$$
This follows from
\begin{align*}
\frac{q_{m-2}(x-2\theta_s)}{q_m(x)}&=\frac{m-2}{x}\left(1-\frac{2\theta_s}{x}\right)^{(m-4)/2}e^{\theta_s},\\
b_m(z)^2&=\frac{2e}{x}\left\{\frac{\Gamma(m/2)}{\Gamma((m-1)/2)}\right\}^2\left(1-\frac{1}{x}\right)^{m-3},
\end{align*}
and $\Gamma(m/2)=\tfrac{1}{2}(m-2)\Gamma((m-2)/2)$. For the second identity, the same argument with one column gives the integral of $\mathbb{A}^u[F]q_{m-1}(x-1)/b_m(z)$ over $x$. For functions $F$ of $\|g\|$, the average over $u$ shows that $q_{m-1}(x-1)/b_m(z)=q_m(x)$.\hfill$\square$

\medskip
The averages of quadratic forms follow from the moments of Gaussian vectors. Let $\mathcal{P}$ be a linear subspace of $\mathbb{R}^m$ with a complement of dimension $\nu$, let $\Pi$ be the orthogonal projection on $\mathcal{P}$, let $e\in\mathcal{P}$, and let $\upsilon$ be uniformly distributed on the unit sphere of the orthogonal complement of $\mathcal{P}$. For a symmetric matrix $H$, let $H_\perp=(I_m-\Pi)H(I_m-\Pi)$. For $g=e+\sqrt{y}\upsilon$, $\eta_1=\eta_1(y,\nu)$, and $\eta_2=\eta_2(y,\nu)$ we have
\begin{equation}
\begin{aligned}
\mathbb{E}[g^\prime Hg]&=e^\prime He+\eta_1\operatorname{tr}H_\perp,\\
\mathbb{E}[(g^\prime Hg)^2]&=(e^\prime He)^2+\eta_1\{2(e^\prime He)\operatorname{tr}H_\perp+4\|(I_m-\Pi)He\|^2\}+\eta_2\{(\operatorname{tr}H_\perp)^2+2\|H_\perp\|_F^2\}.
\end{aligned}\label{eq:sphereforms}
\end{equation}
To see this, write $g^\prime Hg=e^\prime He+2\sqrt{y}c^\prime\upsilon+y\upsilon^\prime H\upsilon$ with $c=(I_m-\Pi)He$. The terms that are odd in $\upsilon$ have mean zero, and the other moments follow from those of a standard Gaussian vector $\zeta$ on the complement, whose length is independent of $\zeta/\|\zeta\|$ with $\mathbb{E}\|\zeta\|^2=\nu$ and $\mathbb{E}\|\zeta\|^4=\nu(\nu+2)$.

Let $y_s=x-2\theta_s$ and $\Delta_x=\eta_1(x-1,m-1)-\eta_2(x-1,m-1)$, and define the following functions of $x$ and $\rho$, which do not depend on the test matrix,
\begin{align*}
f_0&=2\{\mathbb{K}[\eta_2(y_s,m-2)]-2\eta_2(x-1,m-1)+\eta_2(x,m)\}-2\eta_2(x,m)(k-1),\\
f_1&=\mathbb{K}[\eta_1(y_s,m-2)-\eta_2(y_s,m-2)]-(1+\rho^2)\Delta_x,\\
f_2&=\mathbb{K}[s\eta_1(y_s,m-2)-\rho\eta_2(y_s,m-2)]-2\rho\Delta_x,\\
f_3&=\mathbb{K}\left[4\theta_s^4+\frac{8\rho s\theta_s^2}{1-\rho^2}\eta_1(y_s,m-2)-\frac{4}{(1-\rho^2)^2}\eta_2(y_s,m-2)\right]-\frac{8\Delta_x}{1-\rho^2},\\
f_4&=\mathbb{K}\left[2s\theta_s^2+\frac{2\rho}{1-\rho^2}\eta_1(y_s,m-2)\right].
\end{align*}

\begin{lemma}\label{lem:exacttwo}
Let $H$ be a symmetric matrix with $\operatorname{tr}H=0$ and $u^\prime Hu=v^\prime Hv=0$, let $q(g)=g^\prime Hg$ and $h=u^\prime Hv$, and let $\mathbb{D}[F]=\mathbb{A}^{u,v}[F]-\mathbb{A}^u[F]-\mathbb{A}^v[F]+\mathbb{A}[F]$. There are numbers $\omega$ and $\varpi$ with $2|\varpi|\leq\omega\leq4(\|Hu\|^2+\|Hv\|^2)$ such that
\begin{align*}
\mathbb{A}[q]&=\mathbb{A}^u[q]=0,\qquad\mathbb{A}[q^2]=2\eta_2(x,m)\|H\|_F^2,\\
\mathbb{A}^u[q^2]&=2\eta_2(x-1,m-1)\|H\|_F^2+4\Delta_x\|Hu\|^2,\\
\mathbb{D}[1]&=k-1,\qquad\mathbb{D}[q]=hf_4,\\
\mathbb{D}[q^2]&=2\eta_2(x,m)\|H\|_F^2(k-1)+\|H\|_F^2f_0+4\omega f_1+8\varpi f_2+h^2f_3.
\end{align*}
\end{lemma}

\noindent{}{\bf Proof of Lemma \ref{lem:exacttwo}.} The results for $\mathbb{A}$ are (\ref{eq:sphereforms}) with $\mathcal{P}=\{0\}$. For $\mathbb{A}^u$, $\mathcal{P}$ is spanned by $u$, $\nu=m-1$, $y=x-1$, and $e=\pm u$. Then $e^\prime He=0$, $\operatorname{tr}H_\perp=0$, and $\|H_\perp\|_F^2=\|H\|_F^2-2\|Hu\|^2$, which gives the result.

For two columns, $\mathcal{P}$ is spanned by $u$ and $v$, $\nu=m-2$, and $y=y_s$. Let $u^\ast=(u-\rho v)/(1-\rho^2)$ and $v^\ast=(v-\rho u)/(1-\rho^2)$, such that $u^\prime u^\ast=v^\prime v^\ast=1$ and $u^\prime v^\ast=v^\prime u^\ast=0$, and let
$$
c_u=(I_m-\Pi)Hu^\ast,\qquad c_v=(I_m-\Pi)Hv^\ast,\qquad\omega=\|c_u\|^2+\|c_v\|^2,\qquad\varpi=c_u^\prime c_v.
$$
We have $2|\varpi|\leq\omega$ and
$$
(1-\rho^2)^2\omega\leq\|Hu-\rho Hv\|^2+\|Hv-\rho Hu\|^2\leq(1+|\rho|)^2(\|Hu\|^2+\|Hv\|^2),
$$
which gives the bound for $\omega$, because $1-|\rho|\geq\tfrac{1}{2}$. The point in $\mathcal{P}$ is $e=\pm(u^\ast+sv^\ast)=\pm\theta_s(u+sv)$. Hence $e^\prime He=2sh\theta_s^2$ and $\|(I_m-\Pi)He\|^2=\omega+2s\varpi$. Since $\Pi=u^\ast u^\prime+v^\ast v^\prime$, we have $\operatorname{tr}(\Pi H)=-2\rho h/(1-\rho^2)$, $(I_m-\Pi)H\Pi=c_uu^\prime+c_vv^\prime$, and $\Pi H\Pi=h(u^\ast v^{\ast\prime}+v^\ast u^{\ast\prime})$, such that
$$
\operatorname{tr}H_\perp=\frac{2\rho h}{1-\rho^2},\qquad\|H_\perp\|_F^2=\|H\|_F^2-2(\omega+2\rho\varpi)-\frac{2h^2(1+\rho^2)}{(1-\rho^2)^2}.
$$
With $\eta_1$ and $\eta_2$ evaluated at $(y_s,m-2)$, (\ref{eq:sphereforms}) gives $\mathbb{A}^{u,v,s}[q]=h\{2s\theta_s^2+2\rho\eta_1/(1-\rho^2)\}$ and
\begin{align*}
\mathbb{A}^{u,v,s}[q^2]&=2\eta_2\|H\|_F^2+4\omega(\eta_1-\eta_2)+8\varpi(s\eta_1-\rho\eta_2)\\
&\qquad+h^2\left\{4\theta_s^4+\frac{8\rho s\theta_s^2}{1-\rho^2}\eta_1-\frac{4}{(1-\rho^2)^2}\eta_2\right\}.
\end{align*}
The result now follows from the first part of the proof and the identity
$$
\|Hu\|^2+\|Hv\|^2=(1+\rho^2)\omega+4\rho\varpi+\frac{2h^2}{1-\rho^2},
$$
which holds because $(I_m-\Pi)Hu=c_u+\rho c_v$, $(I_m-\Pi)Hv=c_v+\rho c_u$, $\Pi Hu=hv^\ast$, and $\Pi Hv=hu^\ast$.\hfill$\square$

\subsection{Bounds for the five functions}\label{sec:five}

\begin{lemma}\label{lem:five}
There are constants $c$ and $r_1\in(0,\tfrac{1}{2}]$ such that, for all sufficiently large $m$, $|x-m|\leq2\sqrt{m}$, and $|\rho|\leq r_1$,
\begin{align*}
|f_0|&\leq c(m^{-5/2}+\rho^2m^{-3/2}+\rho^4m^{-1}),&|f_1|&\leq c(m^{-3/2}+\rho^2m^{-1/2}),\\
|f_2|+|f_4|&\leq c(|\rho|^3+|\rho|m^{-1}),&|f_3|&\leq c(\rho^2+m^{-1}).
\end{align*}
\end{lemma}

\noindent{}{\bf Proof of Lemma \ref{lem:five}.} Let $r_1\leq\tfrac{1}{2}$ be a radius for which (\ref{eq:small}) holds. In this proof, the constants in $O(\cdot)$ do not depend on $x$ and $\rho$. Let $\varepsilon=1/m$, $\delta=x-m$, and $\zeta=\delta/m$, such that $\zeta=O(\sqrt{\varepsilon})$, and let $\vartheta=k-1$, which is $O(\rho^4+\varepsilon^2)$ by (\ref{eq:small}).

\emph{The kernel with signs.} We first show that
\begin{equation}
\ell=\rho(1-\zeta)+O(|\rho|^3+|\rho|\varepsilon).\label{eq:signedkernel}
\end{equation}
Let $t=2\rho/\{x(1-\rho^2)-2\}$ and $P=(m-4)/2$. Since $\theta_s=(1-\rho s)/(1-\rho^2)$, the number $1-2\theta_s/x$ is equal to $1+ts$ times a factor that does not depend on $s$. Hence
$$
\frac{\ell}{k}=\frac{(1+t)^P-(1-t)^P}{(1+t)^P+(1-t)^P}=\tanh(P\operatorname{artanh}t).
$$
We have $t=O(|\rho|\varepsilon)$ and $Pt=\rho\{1-\zeta+O(\rho^2+\varepsilon)\}$, and (\ref{eq:signedkernel}) follows from $\operatorname{artanh}t=t+O(|t|^3)$, $\tanh a=a+O(|a|^3)$, and the bound for $\vartheta$.

\emph{Averages.} From $\theta_s=(1-\rho s)/(1-\rho^2)$ we obtain
\begin{align*}
\mathbb{K}[\theta_s]&=\frac{k-\rho\ell}{1-\rho^2},&\mathbb{K}[s\theta_s]&=\frac{\ell-\rho k}{1-\rho^2},\\
\mathbb{K}[\theta_s^2]&=\frac{(1+\rho^2)k-2\rho\ell}{(1-\rho^2)^2},&\mathbb{K}[s\theta_s^2]&=\frac{(1+\rho^2)\ell-2\rho k}{(1-\rho^2)^2}.
\end{align*}
With (\ref{eq:signedkernel}) this gives
\begin{align*}
\mathbb{K}[\theta_s]&=1+O(\rho^4+\rho^2\sqrt{\varepsilon}+\varepsilon^2),&\mathbb{K}[s\theta_s]&=O(|\rho|^3+|\rho|\sqrt{\varepsilon}),\\
\mathbb{K}[\theta_s^2]&=1+O(\rho^2+\varepsilon^2),&\mathbb{K}[s\theta_s^2]&=-\rho(1+\zeta)+O(|\rho|^3+|\rho|\varepsilon).
\end{align*}
We also have $\mathbb{K}[\theta_s^4]=1+O(\rho^2+\varepsilon^2)$, and
\begin{equation}
\begin{aligned}
\Delta_x&=\frac{(x-1)(2-\delta)}{m^2-1}=-\zeta+O(\varepsilon),\\
\mathbb{K}[\eta_1(y_s,m-2)]&=\frac{x k-2\mathbb{K}[\theta_s]}{m-2}=1+\zeta+O(\rho^4+\varepsilon),\\
\mathbb{K}[\eta_2(y_s,m-2)]&=\frac{x^2k-4x\mathbb{K}[\theta_s]+4\mathbb{K}[\theta_s^2]}{(m-2)m}=1+2\zeta+O(\rho^4+\varepsilon).
\end{aligned}\label{eq:etaaverages}
\end{equation}

\emph{The function $f_0$.} Let $\eta(j)=\eta_2(x-j,m-j)$ for $j\in\{0,1,2\}$. Since $1-\theta_s=\rho s\theta_s$,
$$
f_0=2\vartheta\{\eta(2)-\eta(0)\}+2\{\eta(2)-2\eta(1)+\eta(0)\}+\frac{8\{(x-2)\rho\mathbb{K}[s\theta_s]+\rho^2\mathbb{K}[\theta_s^2]\}}{(m-2)m},
$$
where
\begin{align*}
\eta(2)-\eta(0)&=\frac{4\delta^2}{m(m^2-4)}+\frac{4(\delta-1)}{m(m+2)}=O(\varepsilon^{3/2}),\\
\eta(2)-2\eta(1)+\eta(0)&=\frac{6\delta^2}{(m^2-1)(m^2-4)}+\frac{4(\delta-1)}{m(m+1)(m+2)}=O(\varepsilon^{5/2}).
\end{align*}
The last term of $f_0$ is $O(\rho^4\varepsilon+\rho^2\varepsilon^{3/2})$, and this gives the bound.

\emph{The function $f_1$.} From $y_s(m-y_s)=-x\delta+2(x+\delta)\theta_s-4\theta_s^2$, which is equal to $(x-2)(2-\delta)$ if $\theta_s=1$, we obtain
$$
f_1=(2-\delta)\left\{\frac{x-2}{(m-2)m}-\frac{x-1}{m^2-1}\right\}-\rho^2\Delta_x+\frac{-x\delta\vartheta+2(x+\delta)(\mathbb{K}[\theta_s]-1)-4(\mathbb{K}[\theta_s^2]-1)}{(m-2)m}.
$$
The expression in braces is $\{m(m+1)\}^{-1}+\delta(2m-1)\{(m-2)m(m^2-1)\}^{-1}=O(\varepsilon^2)$, such that the first term is $O(\varepsilon^{3/2})$. The second term is $O(\rho^2\sqrt{\varepsilon})$, and the third is $O(\rho^2\sqrt{\varepsilon}+\varepsilon^{5/2})$.

\emph{The function $f_2$.} We have $\mathbb{K}[s\eta_1(y_s,m-2)]=(x\ell-2\mathbb{K}[s\theta_s])/(m-2)=(1+\zeta)\ell+O(|\rho|\varepsilon)$, which is $\rho+O(|\rho|^3+|\rho|\varepsilon)$ by (\ref{eq:signedkernel}). With (\ref{eq:etaaverages}), $f_2=\rho-\rho(1+2\zeta)+2\rho\zeta+O(|\rho|^3+|\rho|\varepsilon)$, where the leading terms cancel.

\emph{The function $f_4$.} Similarly, $f_4=-2\rho(1+\zeta)+2\rho(1+\zeta)+O(|\rho|^3+|\rho|\varepsilon)$.

\emph{The function $f_3$.} The second term in the brackets has an average of $O(\rho^2+\varepsilon)$, because $\mathbb{K}[s\theta_s^2]=O(|\rho|)$ and $\mathbb{K}[s\theta_s^3]=O(1)$. Therefore $f_3=4-4(1+2\zeta)+8\zeta+O(\rho^2+\varepsilon)$, and the leading terms cancel.\hfill$\square$

\subsection{The second moment}\label{sec:second}

Let $U$ satisfy condition (G) in Section~\ref{sec:good}, with $L=\log m$. For a function $F$ on the sphere $\{g:\|g\|^2=x\}$, define $\mathbb{A}$, $\mathbb{A}^{u_i}$, and $\mathbb{A}^{u_i,u_l}$ as in Section~\ref{sec:fixedlength}, let $\mathbb{D}^{il}$ be the function $\mathbb{D}$ for the columns $u_i$ and $u_l$, and let
$$
\mathbb{S}_x[F]=\mathbb{A}[F]+\sum_{i=1}^n(\mathbb{A}^{u_i}[F]-\mathbb{A}[F])+\sum_{i<l}\mathbb{D}^{il}[F].
$$
By Lemma~\ref{lem:length} and the definition of $T_{p,j}$, $\sum_{j\leq2}\langle T_{p,j},\bar{H}^{\otimes p}\rangle=\int_0^\infty w(z)\mathbb{S}_x[Q^p]q_m(x)dx$ with $z=(x-m)/\sqrt{m}$.

\begin{proposition}\label{prop:uniform}
There is a constant $c$ such that, for all sufficiently large $m$, every $U$ that satisfies condition (G), every test matrix $\bar{H}$, and $|z|\leq2$,
$$
\left|\mathbb{S}_x[Q^2]-\mathbb{S}_x[1]\{2\eta_2(x,m)\|H\|_F^2+\beta^2z^2\}\right|\leq cL^3m^{-1/2}.
$$
\end{proposition}

\noindent{}{\bf Proof of Proposition \ref{prop:uniform}.} Let $q(g)=g^\prime Hg$ and $h_{il}=u_i^\prime Hu_l$, and let $f_{j,il}$, $\omega_{il}$, and $\varpi_{il}$ be the quantities in Section~\ref{sec:fixedlength} for the columns $u_i$ and $u_l$. On the sphere, $Q^2=q^2+2\beta zq+\beta^2z^2$, and $\mathbb{S}_x[1]=1+\sum_{i<l}\mathbb{D}^{il}[1]$. By Lemma~\ref{lem:exacttwo}, the difference on the left-hand side is
\begin{align*}
&2n\|H\|_F^2\{\eta_2(x-1,m-1)-\eta_2(x,m)\}+4\Delta_x\sum_{i=1}^n\|Hu_i\|^2+2\beta z\sum_{i<l}h_{il}f_{4,il}\\
&\qquad+\sum_{i<l}(\|H\|_F^2f_{0,il}+4\omega_{il}f_{1,il}+8\varpi_{il}f_{2,il}+h_{il}^2f_{3,il}).
\end{align*}
Since $\|U\|\leq16$ and $\|H\|_F\leq1$, we have $\sum_i\|Hu_i\|^2=\|HU\|_F^2\leq16^2$ and $\sum_{i,l}h_{il}^2=\|U^\prime HU\|_F^2\leq16^4$. Therefore
$$
\sum_{i<l}|h_{il}|=O(m),\qquad\sum_{i<l}|\varpi_{il}|\leq\sum_{i<l}\omega_{il}\leq4n\sum_{i=1}^n\|Hu_i\|^2=O(m).
$$
Since $|u_i^\prime u_l|\leq Lm^{-1/2}$ for $i\neq l$, Lemma~\ref{lem:five} gives, uniformly in $i<l$,
$$
f_{0,il}=O(L^2m^{-5/2}),\qquad f_{1,il},f_{2,il},f_{4,il}=O(L^3m^{-3/2}),\qquad f_{3,il}=O(L^2m^{-1}).
$$
For $f_{0,il}$ we use that $L^4m^{-3}=O(L^2m^{-5/2})$. There are fewer than $m^2$ pairs, and the sums over $i<l$ are therefore $O(L^3m^{-1/2})$. For the terms with one column, $\eta_2(x-1,m-1)-\eta_2(x,m)=O(m^{-3/2})$ and $\Delta_x=O(m^{-1/2})$, and these terms are $O(m^{-1/2})$.\hfill$\square$

\medskip
The proposition holds because $\operatorname{tr}H=0$ and $u_i^\prime Hu_i=0$. The main term depends on $\bar{H}$ only through $\|H\|_F^2$ and $\beta^2$, whose sum is one. For $\varphi\geq0$ bounded on $[-2,2]$, let $T_{0,j}^\varphi$ be $T_{0,j}$ with the weight $w(z)\varphi(z)$ in place of $w(z)$. Lemma~\ref{lem:first} gives $T_{0,1}^\varphi=0$, and therefore
\begin{equation}
\int_0^\infty w(z)\varphi_i(z)\mathbb{S}_x[1]q_m(x)dx=\mathbb{E}[w(z(g))\varphi_i(z(g))]+T_{0,2}^{\varphi_i},\qquad i=1,2,\label{eq:radialmeans}
\end{equation}
where $\varphi_1(z)=\eta_2(m+z\sqrt{m},m)$ and $\varphi_2(z)=z^2$. The expected value is $1+O(m^{-1/2})$ for $i=1$. For $i=2$ it converges to $\sigma_0^2=\mathbb{E}[Z^2\mid|Z|\leq2]>0$ with $Z\sim N(0,2)$, because $z(g)$ converges in distribution to $Z$ and the two constants in $w_m$ both converge to $1/\Pr(|Z|\leq2)$. We integrate the bound in Proposition~\ref{prop:uniform} with respect to $w(z)q_m(x)dx$, add the contraction of $\sum_{j>2}T_{2,j}$ with $\bar{H}\otimes\bar{H}$, and use that $2\|H\|_F^2+\sigma_0^2\beta^2\geq\min(2,\sigma_0^2)$. Thus, for every $U$ that satisfies condition (G) and every test matrix,
\begin{equation}
\int Q^2d\mu_U\geq\min(2,\sigma_0^2)-2|T_{0,2}^{\varphi_1}|-|T_{0,2}^{\varphi_2}|-\Bigl\|\sum_{j>2}T_{2,j}\Bigr\|_F-\varepsilon_m,\label{eq:secondlower}
\end{equation}
where $\varepsilon_m\rightarrow0$ does not depend on $U$ and $\bar{H}$.

\subsection{The eighth moment}\label{sec:eighth}

Let $U$ satisfy condition (G), and let $m$ be so large that $L/\sqrt{m}\leq\tfrac{1}{3}$. The contraction of $\sum_{j\leq2}T_{8,j}$ with $\bar{H}^{\otimes8}$ is a sum of at most $2m^2$ terms of the form
$$
\pm\int Q(g)^8w(z(g))\prod_{i\in I}\frac{f(u_i^\prime g)}{b_m(z(g))}\gamma_m(dg),\qquad|I|\leq2.
$$
These terms are bounded uniformly in $I$, $U$, and $\bar{H}$. To see this, note that $w$ and $1/b_m$ are bounded on the window, and that (\ref{eq:fiber}) is a sum of at most four terms with bounded weights, for which $g=g_e+\zeta$, where $\zeta$ is standard Gaussian on the orthogonal complement of the columns in $I$ and $\|g_e\|^2\leq3$. Let $\Pi$ be the projection on the span of these columns, and let $\bar{H}_\perp=(I_m-\Pi)\bar{H}(I_m-\Pi)$. Then
$$
Q(g_e+\zeta)=\{g_e^\prime\bar{H}g_e-\operatorname{tr}(\Pi\bar{H})\}+2g_e^\prime\bar{H}\zeta+\{\zeta^\prime\bar{H}\zeta-\operatorname{tr}\bar{H}_\perp\}.
$$
Since $\|\bar{H}\|_F=1$, the first term is bounded, the second is Gaussian with mean zero and a variance of at most $12$, and the third is $\sum_i\lambda_i(\zeta_i^2-1)$ for independent standard normal variables $\zeta_i$, where the $\lambda_i$ are the eigenvalues of $\bar{H}_\perp$ and $\sum_i\lambda_i^2\leq1$. The eighth moment of the third term is bounded, because $\mathbb{E}\exp\{\pm\tfrac{1}{4}\sum_i\lambda_i(\zeta_i^2-1)\}\leq e^{1/4}$. This follows from $(1-2a)^{-1/2}e^{-a}\leq e^{4a^2}$ for $|a|\leq\tfrac{1}{4}$. Hence there is a constant $c$ such that
\begin{equation}
\int Q^8d\mu_U\leq cm^2+\left\|\sum_{j>2}T_{8,j}\right\|_F,\label{eq:eighthbound}
\end{equation}
simultaneously for all test matrices.

\subsection{Polynomials in normal variables}\label{sec:poly}

It remains to show that the tensors $M_U$ and $\sum_{j>2}T_{p,j}$ are not much larger than their second moments suggest, except on an event whose probability is smaller than any fixed inverse power of $m$. This follows from a property of polynomials in independent normal variables. The constants in this property do not depend on the number of variables. The result is well known, and we include a short proof.

\begin{lemma}\label{lem:hyper}
For all integers $r\geq0$ and $s\geq1$ there is a constant $c_{r,s}$ such that the following holds for any number of independent standard normal variables and all polynomials $P,P_1,\ldots,P_N$ of degree at most $r$ in these variables.\\
(i) $\mathbb{E}P^{2s}\leq c_{r,s}(\mathbb{E}P^2)^s$.\\
(ii) If $\sum_a\mathbb{E}P_a^2\leq V$, then $\Pr(\sum_aP_a^2\geq\tau)\leq c_{r,s}(V/\tau)^s$ for $\tau>0$.\\
(iii) If $\Pr(\mathcal{G}^c)\leq1/(4c_{r,2})$ for an event $\mathcal{G}$, then $\mathbb{E}P^2\leq2\mathbb{E}[P^2\mathbf{1}_{\mathcal{G}}]$.
\end{lemma}

\noindent{}{\bf Proof of Lemma \ref{lem:hyper}.} (i) We first show that $\mathbb{E}P^4\leq B_r(\mathbb{E}P^2)^2$ by induction on $r$, where the case $r=0$ holds with $B_0=1$. Let $r\geq1$, let $y$ be a standard normal variable, and let $\mu_i=\mathbb{E}y^i$. The functions $y^i-\mu_i$, $1\leq i\leq r$, are linearly independent, such that there are positive constants $c_1$ and $c_2$ with
$$
\mathbb{E}\Bigl\{\sum_{i=1}^rp_i(y^i-\mu_i)\Bigr\}^2\geq c_1\sum_{i=1}^rp_i^2\qquad\text{and}\qquad\mathbb{E}\Bigl\{\sum_{i=1}^rp_i(y^i-\mu_i)\Bigr\}^4\leq c_2\sum_{i=1}^rp_i^4
$$
for all real numbers $p_1,\ldots,p_r$. Let $B_r=\max(1,16c_1^{-2}c_2B_{r-1})$. We use induction on the number of variables. The result is clear if there are no variables. Suppose that it holds for the variables $x=(x_1,\ldots,x_N)$, and let $P=\sum_{i=0}^rP_i(x)y^i$, where $P_i$ has degree at most $r-i$. Write $P=S+T$ with $S=\sum_{i=0}^r\mu_iP_i$ and $T=\sum_{i=1}^rP_i(y^i-\mu_i)$, such that $\mathbb{E}[T\mid x]=0$, and let $a=\mathbb{E}S^2$ and $b=\mathbb{E}T^2$. Then $\mathbb{E}P^2=a+b$, and since $\mathbb{E}[S^3T]=0$ and $4|ST^3|\leq2S^2T^2+2T^4$,
$$
\mathbb{E}P^4\leq\mathbb{E}S^4+8\mathbb{E}[S^2T^2]+3\mathbb{E}T^4.
$$
Let $W=c_2\sum_{i=1}^rP_i^4$, such that $\mathbb{E}[T^4\mid x]\leq W$. The degrees of $P_1,\ldots,P_r$ are at most $r-1$, and therefore
$$
\mathbb{E}W\leq c_2B_{r-1}\sum_{i=1}^r(\mathbb{E}P_i^2)^2\leq c_2B_{r-1}\Bigl(\sum_{i=1}^r\mathbb{E}P_i^2\Bigr)^2\leq c_1^{-2}c_2B_{r-1}b^2\leq\tfrac{1}{16}B_rb^2.
$$
We have $\mathbb{E}S^4\leq B_ra^2$ by the assumption for $N$ variables, and $\mathbb{E}[T^2\mid x]\leq W^{1/2}$ implies that $\mathbb{E}[S^2T^2]\leq(\mathbb{E}S^4)^{1/2}(\mathbb{E}W)^{1/2}\leq\tfrac{1}{4}B_rab$. Hence $\mathbb{E}P^4\leq B_r(a^2+2ab+\tfrac{3}{16}b^2)\leq B_r(a+b)^2$. This is part (i) for $s=2$. Applied to $P,P^2,P^4,\ldots$, it gives part (i) when $s$ is a power of two, and the other values of $s$ follow by Jensen's inequality.

(ii) By Minkowski's inequality and part (i), $\{\mathbb{E}(\sum_aP_a^2)^s\}^{1/s}\leq\sum_a(\mathbb{E}P_a^{2s})^{1/s}\leq c_{r,s}^{1/s}V$, and the result follows from Markov's inequality. (iii) The Cauchy--Schwarz inequality and part (i) give $\mathbb{E}[P^2\mathbf{1}_{\mathcal{G}^c}]\leq(\mathbb{E}P^4)^{1/2}\Pr(\mathcal{G}^c)^{1/2}\leq\tfrac{1}{2}\mathbb{E}P^2$.\hfill$\square$

\subsection{Approximation by polynomials}\label{sec:approx}

Let $\xi_1,\ldots,\xi_n$ be independent standard Gaussian vectors in $\mathbb{R}^m$, and let $u_i=\xi_i/\|\xi_i\|$, such that $U$ has the distribution in Section~\ref{sec:measure}. Let $\mathcal{G}_m$ be the event that
$$
|u_i^\prime u_l|\leq m^{-1/4}\quad\text{for }i\neq l,\qquad\text{and}\qquad\bigl|m^{-1}\|\xi_i\|^2-1\bigr|\leq m^{-1/4}\quad\text{for all }i.
$$
The probability of $\mathcal{G}_m^c$ is smaller than any fixed inverse power of $m$, by the bound for the inner products in Section~\ref{sec:charts} and a chi-square bound for $\|\xi_i\|^2$.

We consider families of functions $f_{m,a}$ of the $nm$ coordinates of $\xi_1,\ldots,\xi_n$, where $m\geq m_0$ and $a$ is in an index set that may depend on $m$. We say that a family is approximately polynomial if there is a constant $c$ with $|f_{m,a}|\leq cm^c$ on $\mathcal{G}_m$, and if for every $N$ there are constants $c$ and $r$ and polynomials $P_{m,a}$ of degree at most $r$ with $|f_{m,a}-P_{m,a}|\leq cm^{-N}$ on $\mathcal{G}_m$. The constants do not depend on $m$ and $a$. The index sets and the coefficients of the polynomials may depend on $m$, but they are not random. We use the following rules.

First, sums and products of two such families have the same property, and so do sums of at most $cm^c$ elements of a family, where the choice of the elements is not random. This follows because the error $m^{-N}$ can be chosen smaller than any fixed inverse power of $m$. Second, let $(f_{m,a})$ be approximately polynomial with $|f_{m,a}|\leq cm^{-1/4}$ on $\mathcal{G}_m$, and let the nonrandom functions $h_{m,a}$ have Taylor polynomials at zero of every order $J$, with coefficients that are bounded by $c_J$ and an error of at most $c_J|x|^J$ for $|x|\leq cm^{-1/4}$. Then the family $h_{m,a}(f_{m,a})$ is approximately polynomial. To see this for a given $N$, we first replace $h_{m,a}(f_{m,a})$ by the Taylor polynomial of an order $J>4N$ evaluated at $f_{m,a}$, where the error is $O(m^{-J/4})$, and then we apply the first rule to this polynomial in $f_{m,a}$.

\begin{lemma}\label{lem:approx}
Let $k\geq0$ and $q\geq0$ be fixed integers and let $c$ be a constant. Let $\psi$ be a nonrandom measurable function with $|\psi|\leq c$ on $[-2,2]$, let $V=(v_1,\ldots,v_k)$ consist of $k$ different columns of $U$, and let $t_1,\ldots,t_q\in[m]$, where the choice of the columns and of $t_1,\ldots,t_q$ is not random. Then the family of the functions
$$
\int\psi(z(g))w(z(g))\prod_{l=1}^qg_{t_l}\prod_{i=1}^k\frac{f(v_i^\prime g)}{b_m(z(g))}\gamma_m(dg)
$$
for all $m\geq m_0$ and all choices of $\psi$, $V$, and $t_1,\ldots,t_q$ is approximately polynomial.
\end{lemma}

\noindent{}{\bf Proof of Lemma \ref{lem:approx}.} The coordinates of $u_i$ are $m^{-1/2}\xi_{it}(1+x_i)^{-1/2}$ with $x_i=m^{-1}\|\xi_i\|^2-1$, and they are approximately polynomial by the two rules. The same is true for the elements of $G=V^\prime V$, which are sums of $m$ products, and for $\det G$. On $\mathcal{G}_m$ we have $\det G-1=O(m^{-1/4})$, and the second rule applies to $(\det G)^{-1/2}$ and $(\det G)^{-1}$. Therefore the elements of $G^{-1}$, of the projection $\Pi=I_m-VG^{-1}V^\prime$, and of $a_e=VG^{-1}e$, and also $\lambda_e=\|a_e\|^2=e^\prime G^{-1}e$, are approximately polynomial for every $e\in\{-1,1\}^k$, and $\lambda_e-k=O(m^{-1/4})$ on $\mathcal{G}_m$.

By (\ref{eq:fiber}), the integral is $2^{-k}e^{k/2}(\det G)^{-1/2}$ times the sum over $e$ of
$$
e^{-\lambda_e/2}\mathbb{E}\Bigl[\Psi(\|a_e+\Pi\zeta\|^2)\prod_{l=1}^q(a_e+\Pi\zeta)_{t_l}\Bigr],\qquad\Psi(x)=\psi(z)w(z)b_m(z)^{-k},\quad z=\frac{x-m}{\sqrt{m}},
$$
where $\zeta$ is standard Gaussian in $\mathbb{R}^m$, and $\|a_e+\Pi\zeta\|^2=\lambda_e+\|\Pi\zeta\|^2$. We expand the product over the subsets $I\subseteq[q]$. The length and the direction of $\Pi\zeta$ are independent, $\|\Pi\zeta\|^2$ has the density $q_{m-k}$, and $y^{j/2}q_{m-k}(y)=\mathbb{E}\|\Pi\zeta\|^jq_{m-k+j}(y)$. With $j=|I|$ this gives
$$
e^{-\lambda/2}\mathbb{E}\Bigl[\Psi(\lambda+\|\Pi\zeta\|^2)\prod_{l\in I}(\Pi\zeta)_{t_l}\Bigr]=h_j(\lambda-k)\mathbb{E}\Bigl[\prod_{l\in I}(\Pi\zeta)_{t_l}\Bigr],
$$
where $h_j(\delta)=e^{-(k+\delta)/2}\int\Psi(x)q_{m-k+j}(x-k-\delta)dx$, and both sides are zero if $j$ is odd. The last expected value is
$$
\sum_{b\in[m]^I}\prod_{l\in I}\Pi_{t_lb_l}\mathbb{E}\Bigl[\prod_{l\in I}\zeta_{b_l}\Bigr],
$$
which is approximately polynomial by the first rule, because the sum has at most $m^q$ terms. Finally, the definition of the chi-square density gives
$$
h_j(\delta)=e^{-k/2}\int\Psi(x)q_{m-k+j}(x-k)\left(1-\frac{\delta}{x-k}\right)^{(m-k+j)/2-1}dx.
$$
On the window, $\Psi$ is bounded and $(m-k+j)/(x-k)$ is bounded, such that the derivatives of the power with respect to $\delta$, of any fixed order, are bounded uniformly in $m$ and $x$ for $|\delta|\leq\tfrac{1}{2}$. Hence $h_j$ satisfies the condition in the second rule, and $h_j(\lambda_e-k)$ is approximately polynomial. The result follows from the first rule.\hfill$\square$

\medskip
The proof does not use the size of the terms, because a bound by any fixed power of $m$ is sufficient. The size of the sum is known from (\ref{eq:tail}).

\begin{proposition}\label{prop:highprob}
Let $p\geq0$ and $b\geq1$ be fixed integers, and let $\varepsilon>0$ and $\alpha>0$. Then
$$
\Pr\left\{\Bigl\|\sum_{j>b}T_{p,j}\Bigr\|_F^2>m^{p-b-1+\varepsilon}\right\}=O(m^{-\alpha}).
$$
The same result holds if $w$ is replaced by $w\varphi$, where $\varphi=\varphi_m$ is measurable and nonnegative, and bounded on $[-2,2]$ uniformly in $m$.
\end{proposition}

\noindent{}{\bf Proof of Proposition \ref{prop:highprob}.} Choose an integer $K\geq b+\alpha$, and write the tensor as $X+Z$ with $X=\sum_{b<j\leq K}T_{p,j}$ and $Z=\sum_{j>K}T_{p,j}$. By (\ref{eq:tail}) and Markov's inequality,
$$
\Pr\left\{\|Z\|_F^2>\tfrac{1}{4}m^{p-b-1+\varepsilon}\right\}=O(m^{p-K-1}m^{-(p-b-1+\varepsilon)})=O(m^{b-K-\varepsilon})=O(m^{-\alpha}).
$$
Let $\bar{V}=m^{p-b-1}$. By (\ref{eq:tail}) with the cutoffs $b$ and $K$, $\mathbb{E}\|X\|_F^2\leq c\bar{V}$. The elements of $X$, for all $m^{2p}$ positions, are approximately polynomial. To see this, expand the product of the $d_i(g)$ in each $T_{p,j}$ and the elements of $Y(g)^{\otimes p}$. Each element of $X$ is then a sum of at most $cm^K$ terms as in Lemma~\ref{lem:approx} with $k\leq K$ and $q\leq2p$, with coefficients $1$ or $-1$.

Let $N\geq(p+b+1)/2$, such that $m^{2p-2N}\leq\bar{V}$. Given $N$, there are a degree $r$ that does not depend on $m$ and polynomials $P_a$ of degree at most $r$ whose distances to the elements $X_a$ are at most $cm^{-N}$ on $\mathcal{G}_m$, where the event $\mathcal{G}_m$ is the same for all elements. For large $m$, Lemma~\ref{lem:hyper}(iii) applies to $\mathcal{G}_m$, and therefore
$$
\sum_a\mathbb{E}P_a^2\leq2\sum_a\mathbb{E}[P_a^2\mathbf{1}_{\mathcal{G}_m}]\leq4\mathbb{E}\|X\|_F^2+4c^2m^{2p-2N}\leq c_1\bar{V}.
$$
On $\mathcal{G}_m$ we also have $\|X\|_F^2\leq2\sum_aP_a^2+2c^2\bar{V}$. If $\|X\|_F^2>\tfrac{1}{4}m^\varepsilon\bar{V}$, then $\sum_aP_a^2\geq\tfrac{1}{16}m^\varepsilon\bar{V}$ for large $m$. By Lemma~\ref{lem:hyper}(ii), this has probability $O(m^{-\varepsilon s})$ for every $s$, and we take $s\geq\alpha/\varepsilon$. The probability of $\mathcal{G}_m^c$ is also $O(m^{-\alpha})$. The result follows, because $\|X+Z\|_F^2\leq2\|X\|_F^2+2\|Z\|_F^2$.\hfill$\square$

\subsection{Completion of the proof}\label{sec:completion}

\noindent{}{\bf Proof of Theorem 6.} We take $C=U^\prime U$, and let $\alpha>0$ and $\varepsilon=\tfrac{1}{16}$. By Lemma~\ref{lem:first} and the choice of $w$, $M_U=\sum_{j>1}T_{1,j}$. We apply Proposition~\ref{prop:highprob} with $(p,b)$ equal to $(1,1)$, $(2,2)$, and $(8,2)$, and with $(0,1)$ and $(0,2)$ for the weights $w\varphi_1$ and $w\varphi_2$. Outside an event of probability $O(m^{-\alpha})$, condition (G) holds and
\begin{align*}
\|M_U\|_F&\leq m^{-1/2+1/32},&\Bigl\|\sum_{j>2}T_{2,j}\Bigr\|_F&\leq m^{-1/2+1/32},\\
\Bigl\|\sum_{j>2}T_{8,j}\Bigr\|_F&\leq m^{5/2+1/32},&|T_{0,2}^{\varphi_i}|&\leq2m^{-1+1/32},\qquad i=1,2.
\end{align*}
Suppose that these bounds hold and that $C$ is not in the interior of $\mathcal{K}_n^\ast(C)$. Then (\ref{eq:holder}) holds for some $\bar{H}$. By (\ref{eq:secondlower}), the left-hand side is at least $\{\tfrac{1}{2}\min(2,\sigma_0^2)\}^7$ for all sufficiently large $m$, uniformly in $\bar{H}$. By (\ref{eq:eighthbound}), the right-hand side is at most
$$
m^{-3+6/32}(cm^2+m^{5/2+1/32})\leq(c+1)m^{-1/2+7/32},
$$
which tends to zero. This is impossible for all sufficiently large $m$. It follows that $\Pr\{C\notin\operatorname{int}\mathcal{K}_n^\ast(C)\}=O(m^{-\alpha})$, which is the first statement. The second statement follows from $0\leq1-R_n=\Pr(C\notin\mathcal{K}_n)\leq\Pr\{C\notin\operatorname{int}\mathcal{K}_n^\ast(C)\}$, and it implies that $R_n\rightarrow1$.\hfill$\square$

\medskip
The proof uses the eighth moment because the bound for the subsets with at most two columns in (\ref{eq:eighthbound}) does not use any cancellation between the terms. This bound is of order $m^2$, and for an even number $p$ the corresponding argument requires that $m^{-(p-2)/2}m^2$ tends to zero, which first holds for $p=8$.

\subsection{Remarks}\label{sec:remarks}

\emph{Weights on the cuts.} The proof gives more information than membership. 
Let $E_x=x^\prime C^{-1}x$ and $z_x(v)=(E_x+v^2-m)/\sqrt{m}$. By (\ref{eq:fiber}), the mass of $\mu_U$ at $U^\prime g=x$ is
$$
W_x=\frac{e^{(n-E_x)/2}}{2^n\sqrt{\det C}}\int_{\mathbb{R}}\frac{w(z_x(v))}{b_m(z_x(v))^n}\phi(v)dv,
$$
which is a Gaussian weight times an adjustment that depends only on the energy $E_x$. Let $M_x=xx^\prime-C$. Suppose that the bounds in the proof of Theorem 6 hold. For every linear functional $A$ on the off-diagonal space, the test matrix in Section~\ref{sec:three} and H\"{o}lder's inequality, $\int|Q|d\mu_U\geq(\int Q^2d\mu_U)^{7/6}(\int Q^8d\mu_U)^{-1/6}$, give $|\sum_xW_x\langle A,M_x\rangle|\leq\delta_m\sum_xW_x|\langle A,M_x\rangle|$ with $\delta_m=O(m^{-3/64})$. The right-hand side is the support function at $A$ of the convex set $\{\sum_xW_xh_xM_x:|h_x|\leq\delta_m\}$, so by separation this set contains $-\sum_xW_xM_x$. Hence there are coefficients with $|h_x|\leq\delta_m$ such that the weights $\lambda_x=W_x(1+h_x)/\sum_yW_y(1+h_y)$ are nonnegative, sum to one, and satisfy $\sum_x\lambda_xxx^\prime=C$. Let $\widetilde W_x=W_x/\sum_yW_y$. For $W_x>0$,
$$
\left|\frac{\lambda_x}{\widetilde W_x}-1\right|
\leq\frac{2\delta_m}{1-\delta_m}.
$$
Thus the normalized weights on the full support require only a vanishing relative adjustment. The screen in Section~\ref{sec:certify} uses a much smaller set of cuts, and its success rate is a separate numerical finding.

\emph{The ray.} For uniformly distributed $C$, the elliptope endpoint $s_E=1/(1-\lambda_{\min}(C))$ on the ray $I_n+t(C-I_n)$ satisfies $\Pr(s_E\geq t)=t^{-d}$ for $t\geq1$, and conditional on $C\in\mathcal{K}_n$ the same identity holds for the endpoint of the cut polytope. Theorem 6 controls the probability that the cut endpoint is below one. It allows a large number of distinct exit facets and difficult pricing problems, and it gives no information about the dimension where $R_n$ is smallest.

\subsection{Verification in Lean}\label{sec:leanstatus}

All statements in Theorem 6 have been verified in Lean 4 with Mathlib. The theorems in Lean state that for every real number $\alpha$ there is a constant $c$ such that, for all $n\geq1$,
$$
\frac{\operatorname{Vol}(\mathcal{I}_n)}{\operatorname{Vol}(\mathcal{E}_n)}\geq1-cn^{-\alpha}\qquad\text{and}\qquad\frac{\operatorname{Vol}(\mathcal{K}_n)}{\operatorname{Vol}(\mathcal{E}_n)}\geq1-cn^{-\alpha},
$$
where $\mathcal{I}_n$ is the set of nonsingular $C\in\mathcal{E}_n$ with $C\in\operatorname{int}\mathcal{K}_n^\ast(C)$. They also state that both ratios tend to one. The definitions of $\mathcal{E}_n$ and $\mathcal{K}_n$ are the same as in the verification of Theorem 5, no external result is assumed, and the proofs use only the three standard axioms of Lean. The proofs in Lean were written by the AI system Opus 5.6.

The proof in Lean has the same steps as the proof above, but it is not a line by line verification of the text. The main differences are the following. First, the constants in the bounds for one and two columns are explicit in Lean, for $n\geq10^8$, where we use $O(\cdot)$. This number is only a lower bound for the intermediate estimates, and it is not a dimension from which $R_n$ is close to one. Second, the bound for $\|U\|$ is replaced by a weaker bound from the fourth moment of $C-I_n$, and the bound for $|u_i^\prime u_l|$ is $m^{-7/16}$ in place of $Lm^{-1/2}$. Third, the results for two columns are stated in terms of $\|Hu\|^2+\|Hv\|^2$ and $(Hu)^\prime Hv$ in place of $\omega$ and $\varpi$, and after integration over the length of $g$. Fourth, the weight $w_m$ is a different function with $\mathbb{E}[z(g)w_m(z(g))]=0$. Its mean is not one, and lower bounds are used in place of the limits of the expected values in (\ref{eq:radialmeans}). Fifth, the inequality $y^2\leq\tfrac{1}{7}(6by+b^{-6}y^8)$ with $y=|Q|$ and $b=m^{7/16}$ is used in place of H\"{o}lder's inequality in (\ref{eq:holder}). Sixth, Proposition~\ref{prop:highprob} is proved only for the tensors that are used in the proof of Theorem 6, and for some of them with a larger threshold.

\section{Membership and supporting inequalities for the draws in Table 3}\label{sec:tables}

Table~\ref{tab:member} reports the number of draws in Table~3 of the paper that are in the cut polytope. A draw is in $\mathcal{K}_n$ if and only if $s_{\mathcal{K}}(C)\geq1$, and the share of such draws is an unbiased estimate of $R_n$ that can be compared with the estimate $\hat{R}_n$ in the paper.

\begin{table}[htb]
\centering
\begin{tabular*}{\textwidth}{@{\extracolsep{\fill}}rrrrrcc@{}}
\toprule
 & & \multicolumn{2}{c}{Not in $\mathcal{K}_n$} & & & \\
\cmidrule(lr){3-4}
$n$ & $N$ & Triangle & Other & In $\mathcal{K}_n$ & Share in $\mathcal{K}_n$ & No triangle violated\\
\midrule
16 & 100{,}000 & 97{,}472 & 2{,}458 & 70 & 0.0007 (0.0001) & 0.028\\
20 & 40{,}000 & 36{,}760 & 3{,}183 & 57 & 0.0014 (0.0002) & 0.018\\
24 & 10{,}000 & 7{,}837 & 2{,}096 & 67 & 0.0067 (0.0008) & 0.031\\
28 & 10{,}000 & 5{,}728 & 3{,}929 & 343 & 0.034 (0.002) & 0.080\\
32 & 10{,}000 & 3{,}589 & 4{,}940 & 1{,}471 & 0.147 (0.004) & 0.229\\
36 & 10{,}000 & 1{,}953 & 4{,}277 & 3{,}770 & 0.377 (0.005) & 0.469\\
40 & 10{,}000 & 946 & 2{,}743 & 6{,}311 & 0.631 (0.005) & 0.697\\
44 & 10{,}000 & 432 & 1{,}392 & 8{,}176 & 0.818 (0.004) & 0.855\\
45 & 10{,}000 & 356 & 1{,}159 & 8{,}485 & 0.849 (0.004) & 0.880\\
48 & 10{,}000 & 191 & 635 & 9{,}174 & 0.917 (0.003) & 0.935\\
52 & 10{,}000 & 86 & 293 & 9{,}621 & 0.962 (0.002) & 0.970\\
\bottomrule
\end{tabular*}
\caption{The number of uniform draws from $\mathcal{E}_n$ that are in the cut polytope, for the draws in Table~3 of the paper. The column labeled Triangle has the number of draws that violate at least one triangle inequality, and the column labeled Other has the number of draws that satisfy the triangle inequalities and have $s_{\mathcal{K}}(C)<1$. The share of the draws that are in $\mathcal{K}_n$ is reported with its standard error in parentheses, and the last column is the share of the draws that are in $\mathcal{K}_n$ among those that satisfy all triangle inequalities.\label{tab:member}}
\end{table}

Table~\ref{tab:exit} classifies the inequality that supports the cut polytope at the point where the ray leaves it. We distinguish four types: triangle inequalities, signed-subset inequalities with $|S|\geq5$, hypermetric inequalities with a coefficient of two or more in absolute value, and inequalities that are not hypermetric. The share of triangle inequalities decreases from $0.79$ for $n=16$ to $0.31$ for $n=32$ and $0.009$ for $n=52$. The share of the signed-subset inequalities is largest for $n=28$, where it is $0.41$, and the share of the third type is largest for $n=36$, where it is $0.26$. The coefficients of the inequalities of the third type tend to increase with the dimension, and the median of $\max_i|b_i|$ is 2 for $n\leq32$ and 10.5 for $n=52$. The inequalities of the fourth type are rare for $n\leq24$, and they define the point where the ray leaves the polytope for 39 percent of the draws for $n=36$, 70 percent for $n=40$, and 99 percent for $n=52$. Almost all of them involve all $n$ variables for $n\geq28$.

\begin{table}[htb]
\centering
\small
\setlength{\tabcolsep}{5pt}
\begin{tabular*}{\textwidth}{@{\extracolsep{\fill}}rrrrcrccrcr@{}}
\toprule
 & & & \multicolumn{2}{c}{Signed subset} & \multicolumn{3}{c}{Hypermetric} & \multicolumn{3}{c}{Other}\\
\cmidrule(lr){4-5}\cmidrule(lr){6-8}\cmidrule(lr){9-11}
$n$ & $N$ & Triangle & Draws & $|S|$ & Draws & Support & $\max_i|b_i|$ & Draws & Median & Not in $\mathcal{K}_n$\\
\midrule
16 & 100{,}000 & 78{,}929 & 20{,}672 & 5--13 & 367 & 6--15 & 2--3 & 32 &  & \\
20 & 40{,}000 & 27{,}741 & 11{,}817 & 5--15 & 435 & 6--18 & 2--5 & 7 &  & \\
24 & 10{,}000 & 5{,}809 & 3{,}810 & 5--17 & 376 & 6--22 & 2--7 & 5 &  & 4\\
28 & 10{,}000 & 4{,}465 & 4{,}124 & 5--21 & 1{,}286 & 6--28 & 2--13 & 125 & 1.40 & 81\\
32 & 10{,}000 & 3{,}110 & 3{,}244 & 5--25 & 2{,}548 & 8--32 & 2--27 & 1{,}098 & 0.77 & 563\\
36 & 10{,}000 & 1{,}857 & 1{,}579 & 5--25 & 2{,}644 & 8--36 & 2--54 & 3{,}920 & 0.38 & 1{,}448\\
40 & 10{,}000 & 946 & 513 & 5--27 & 1{,}500 & 8--40 & 2--74 & 7{,}041 & 0.16 & 1{,}660\\
44 & 10{,}000 & 444 & 105 & 5--25 & 542 & 14--44 & 2--182 & 8{,}909 & 0.055 & 1{,}135\\
45 & 10{,}000 & 366 & 68 & 5--21 & 357 & 12--45 & 2--142 & 9{,}209 & 0.042 & 1{,}004\\
48 & 10{,}000 & 193 & 23 & 5--23 & 137 & 16--48 & 2--113 & 9{,}647 & 0.018 & 584\\
52 & 10{,}000 & 88 & 6 & 5--7 & 32 & 27--52 & 2--289 & 9{,}874 & 0.0056 & 280\\
\bottomrule
\end{tabular*}
\caption{The type of the inequality that supports $\mathcal{K}_n$ at the point where the ray from $I_n$ through $C$ leaves the polytope, for the draws in Table~3 of the paper. The inequality is given by the dual solution of the linear program, and the classification is numerical. The signed-subset inequalities are those with $\max_i|b_i|=1$ and $|S|\geq5$, the column labeled Hypermetric has those with $\max_i|b_i|\geq2$, and the column labeled Other has the inequalities that are not of the hypermetric form. The support is the number of variables involved. The last two columns are the median of $d(1-q(C))$ and the number of draws that are not in $\mathcal{K}_n$, for the draws of the last type.\label{tab:exit}}
\end{table}

The classification of the last type was verified with a method that recognizes hypermetric inequalities without a limit on the coefficients. The method was applied to all $49{,}702$ draws that were first assigned to this type in the dimensions $n=32$, 36, 40, 44, 45, 48, and 52. Four of these draws, all for $n=40$, have a hypermetric inequality, with $\max_i|b_i|$ equal to 61, 62, 72, and 74, and Table~\ref{tab:exit} has them in the column labeled Hypermetric. For the other draws, the hypermetric inequalities that are closest to the dual vector give upper bounds for the gauge above the certified upper bound, with the exception of eight draws for $n\geq44$ for which this comparison could not be made. The difference is small in the highest dimensions. In a random sample of 250 of these draws for $n=52$, such a bound is within $10^{-6}$ of the gauge for 54 draws.

\end{document}